\documentclass[10pt,reqno]{amsart}
\usepackage[margin=0.8in]{geometry}
\usepackage{amsthm, amsmath,amsfonts,amssymb,euscript,graphics,color,slashed,bm}
\usepackage{graphicx}
\usepackage{hyperref}
\usepackage{mathrsfs}
\usepackage{comment}
\usepackage{import}
\usepackage{latexsym}
\usepackage[makeroom]{cancel}

\def\kk{k}

\def\ccite#1{~\cite{#1}}

\def\inte#1{
	\displaystyle\mathop{#1\kern0pt}^\circ }

\let\al=\alpha

\let\e=\varepsilon

\let\r=\rho

\let\f=\frac

\let\p=\psi

\let\wt=\widetilde

\def\cE{{\mathcal E}}

\def\cL{{\mathcal L}}

\def\cX{{\mathcal X}}

\def\virgp{\raise 2pt\hbox{,}}
\def\cdotpv{\raise 2pt\hbox{;}}

\def\eqdefa{\buildrel\hbox{\footnotesize def}\over =}

\def\C{\mathop{\mathbb C\kern 0pt}\nolimits}
\def\DD{\mathop{\mathbb D\kern 0pt}\nolimits}
\def\EE{\mathop{{\mathbb E \kern 0pt}}\nolimits}
\def\K{\mathop{\mathbb K\kern 0pt}\nolimits}
\def\N{\mathop{\mathbb N\kern 0pt}\nolimits}
\def\Q{\mathop{\mathbb Q\kern 0pt}\nolimits}
\def\R{\mathop{\mathbb R\kern 0pt}\nolimits}
\def\SS{\mathop{\mathbb S\kern 0pt}\nolimits}
\def\ZZ{\mathop{\mathbb Z\kern 0pt}\nolimits}
\def\TT{\mathop{\mathbb T\kern 0pt}\nolimits}
\def\P{\mathop{\mathbb P\kern 0pt}\nolimits}

\newcommand{\Z}{{\ZZ}}

\def\dive{\mathop{\rm div}\nolimits}
\def\curl{\mathop{\rm curl}\nolimits}

\def\na{\nabla}
\def\p{\partial}

\newcommand{\beq}{\begin{equation}}
	\newcommand{\eeq}{\end{equation}}
\newcommand{\ben}{\begin{eqnarray}}
	\newcommand{\een}{\end{eqnarray}}
\newcommand{\beno}{\begin{eqnarray*}}
	\newcommand{\eeno}{\end{eqnarray*}}

\newcommand{\vv}[1]{\boldsymbol{#1}}

\newtheorem*{Main Theorem}{Main Theorem}
\newtheorem{theorem}{Theorem}[section]
\newtheorem{lemma}[theorem]{Lemma}

\newtheorem{remark}[theorem]{Remark}

\numberwithin{equation}{section}

\begin{document}
\title[Periodic large-box approximations of Navier--Stokes flows]
{Quantitative Error Estimates for Periodic Large-Box Approximations of Incompressible Navier--Stokes Flows on $\R^3$}

\author[L.B. HE]{Ling-Bing He}
\address[L.B. He]{Department of Mathematical Sciences, Tsinghua University\\ Beijing, China}
\email{hlb@tsinghua.edu.cn}

\author[B. Li]{Buyang Li}
\address[B. Li]{Department of Applied Mathematics, The Hong Kong Polytechnic University\\  Hung Hom, Hong Kong}
\email{buyang.li@polyu.edu.hk}

\author[L. XU]{Li Xu}
\address[L. Xu]{School of Mathematical Sciences, Beihang University\\  100191 Beijing, China}
\email{xuliice@buaa.edu.cn}

\author[F. Yao]{Fangyan Yao}
\address[F. Yao]{Department of Applied Mathematics, The Hong Kong Polytechnic University\\  Hung Hom, Hong Kong}
\email{fangyan.yao@polyu.edu.hk}

\begin{abstract}
We establish quantitative error estimates for approximating strong solutions of the
three-dimensional incompressible Navier--Stokes equations on $\R^3$ by solutions on
expanding periodic boxes $Q_{2L}=[-2L,2L]^3$.  The initial velocity and vorticity
need not be compactly supported; their algebraic spatial localization is measured by
weighted $L^2$ assumptions with exponents $\gamma\in(\f32,\f52)$ for the velocity and
$\beta\in[\gamma,\gamma+1]$ for the vorticity.  By localizing the whole-space solution, estimating the
cutoff defects, and comparing the resulting vorticity--velocity system with the
periodic problem, we prove that, for all sufficiently large $L$, the periodic solution
exists on the prescribed interval $[0,T]$, and the
velocity error in $L^2$ decays as $L^{-\gamma}$ while the vorticity error in $H^1$ decays as $L^{-\beta}$. These convergence rates are shown to be uniformly sharp  over a constructed family of vector fields in the weighted data class, with matching lower bounds that hold at the initial time and, for sufficiently small initial data, persist at any fixed time $t\in(0,t_*]$. Building on these estimates, we also discuss a compatible numerical discretization strategy using a Fourier pseudospectral method in space and an exponential Runge–Kutta scheme in time. This strategy can be used to corroborate the theoretical predictions, illustrating the distinct algebraic decay rates for the velocity and vorticity; discretization errors are not included in the present analysis.  This work provides a quantitative periodic-setting extension, of Robinson's
qualitative large-box convergence and regularity-transfer theory, rigorously
controls the computational-domain error and thus gives a criterion for selecting
the box size.
\end{abstract}
	
\maketitle
	
\noindent\textbf{Keywords:} 
Incompressible Navier--Stokes equations; periodic large-box approximation;
quantitative error estimates; weighted energy estimates; vorticity equation.

\vspace{0.5cm}

\noindent\textbf{AMS subject classifications:} 35Q30, 76D05, 65M70, 35B40. 
\setcounter{tocdepth}{1}
	
\section{Introduction}

The purpose of this article is to study the large-box limit of the three-dimensional incompressible Navier-Stokes equations. The Cauchy problem of the incompressible Navier-Stokes equations on $\R^3$ is stated as follows:
\beq\label{eq:INS}
\left\{
\begin{aligned}
&\partial_t \vv u+\vv u\cdot\nabla \vv u-\Delta \vv u=-\nabla p,\quad t>0,\,\,x\in\R^3,\\
&\nabla\cdot \vv u=0,\\
&\vv u|_{t=0}=\vv u_0,
\end{aligned}
\right.
\eeq
where $\vv u=(u^1,u^2,u^3)$ and $p$ denote the velocity field and the scalar pressure, respectively. 
The incompressible Navier-Stokes equations form a cornerstone of fluid mechanics, governing the motion of viscous incompressible fluids. 

The Cauchy problem \eqref{eq:INS} was first addressed by Leray~\cite{Leray}, who established the global existence of finite-energy weak solutions for arbitrary initial data $\vv u_0\in L^2(\R^3)$. Nevertheless, the regularity and uniqueness of such weak solutions remain outstanding open questions in mathematical fluid mechanics, except under additional structural assumptions on the initial data. For instance, in the axisymmetric case without swirl, Ladyzhenskaya \cite{La} and, independently, Ukhovskii and Yudovich \cite{UY} proved the global existence, uniqueness, and regularity of weak solutions. In the axisymmetric case with small swirl, Liu and Zhang \cite{LZ} obtained global smooth solutions. For perturbations of this axisymmetric configuration,  Liu and Xu \cite{LX} established the global well-posedness of strong solutions. For initial data $\vv u_0$ in the critical space $H^{1/2}(\R^3)$, Fujita and Kato \cite{Fujita-Kato} constructed local-in-time unique solutions, which can be extended globally provided $\|\vv u_0\|_{H^{1/2}}$ is sufficiently small (see also \cite{Temam}). A similar result in the $L^3(\R^3)$ framework was obtained in \cite{Kato}. 

For the Cauchy problem \eqref{eq:INS} on the torus $\mathbb{T}^3=(\R/{2\pi\Z})^3$, Chemin and Gallagher \cite{Ch-Ga} showed that smooth solutions exist for a short time if the initial data $\vv u_0$ belongs to the critical space $H^{\f12}(\mathbb{T}^3)$, and global in time if $\|\vv u_0\|_{H^{\f12}}$ is small enough. They also constructed a type of solutions which are large in $\p BMO$ (the derivative space of \(BMO\)) under a nonlinear smallness condition on the initial data.

The study of decay rates for solutions to the Navier-Stokes equations was initiated by Schonbek~\cite{Schonbek2}, who introduced the Fourier splitting method to establish algebraic upper bounds on the energy decay of weak solutions in $L^2(\R^3)$. Specifically, it was shown that if $\vv u_0\in L^1(\R^3)\cap L^2(\R^3)$, then $\|\vv u(t)\|_{L^2} \le C(1+t)^{-3/4}$, with a general $L^p$-version for $1\le p<2$. Subsequently, Schonbek~\cite{Schonbek} refined this approach to obtain lower bounds for the energy decay under a frequency-localization condition on the Fourier transform of the initial data near the origin, thereby proving that the decay rate $(1+t)^{-3/4}$ is sharp for a large class of initial data (see also \cite{Wiegner}). These results serve as the analytical foundation for our weighted energy estimates in Theorem~\ref{thm:t1}. 

The long-time behavior and stability of global solutions to \eqref{eq:INS} have also been investigated from two complementary perspectives. On the one hand,  Ponce et al. \cite{Ponce} proved that if a global strong solution is known to exist, then any sufficiently small perturbation of its initial data remains globally regular; their stability estimate exhibits exponential-in-time growth, a structure analogous to the $e^{C_0T}$ factor appearing in our domain-truncation error bounds in Theorem~\ref{thm:t2}. On the other hand, Gallagher et al. \cite{GDP} established that any global solution of \eqref{eq:INS} decays to zero in  $\dot{H}^{\f12}(\R^3)$ as $t\rightarrow\infty$, without requiring proximity to a special solution. This asymptotic decay result, together with the classical $L^2$-decay rate $(1+t)^{-\f34}$, underlies the heuristic improvement of the time dependence discussed in Remark \ref{rmk:exponential facor}, where the exponential factor $e^{C_0T}$ is formally replaced by the milder growth $e^{C_0(1+T)^{\f14}}$. These stability and decay results provide both conceptual and technical context for our error estimates, reflecting the robustness of Navier–Stokes regularity under perturbations—whether in initial data, as in \cite{Ponce}, or in the spatial domain, as in the present work.

\medskip 

A related challenge arises in the numerical approximation of the Navier--Stokes
equations.  Although the Cauchy problem is posed on the unbounded domain $\R^3$,
computations necessarily use a finite domain, and periodic boxes are particularly
natural for Fourier methods.  One is therefore led to ask: {\em how accurately does
the solution on a finite periodic box approximate the whole-space solution, and how
does the error depend on the box size?}  This is the periodic large-box approximation
problem considered here.

The qualitative foundations of this problem were developed by
Robinson~\cite{Robinson}.  For suitable families of initial data, including the
principal cases of compactly supported velocity or compactly supported vorticity,
Robinson proved strong convergence, after an appropriate extension, of solutions on
expanding periodic boxes to a solution on $\R^3$.  He also showed that regularity of a
prescribed whole-space solution on a fixed time interval can be transferred to the
periodic problem once the box is sufficiently large.  These results give a rigorous
qualitative justification of the periodic large-box limit.  Their compactness-based
argument, however, is not designed to retain an explicit dependence of the
approximation error on the box size.

Quantitative regularity-transfer results have also been obtained for expanding
bounded domains with homogeneous Dirichlet boundary conditions.  O\.za\'nski
\cite{Ozanski} derived explicit estimates for a large ball in $\R^3$, and Li and Su
\cite{LiSu} obtained conditional higher-order velocity and pressure estimates in
dimensions $n\geq3$.  These results are important quantitative developments, but the
boundary condition, comparison construction, and analytical mechanisms differ from
the periodic approximation studied in this paper.  Our focus is the error caused by
replacing $\R^3$ with a finite periodic computational box, for algebraically localized
data that need not be compactly supported.

\medskip

The present work may thus be viewed as a quantitative extension of Robinson's
periodic large-box theory.  We ask not only whether convergence occurs, but also how
large the periodic box must be and how the approximation error depends on its size.
Under weighted localization assumptions on the initial velocity and vorticity, we
derive an $O(L^{-\gamma})$ error for the velocity in $L^2$ and an $O(L^{-\beta})$
error for the vorticity in $H^1$, up to the stated time-dependent factor. We also provide
an explicit sufficient lower bound on $L$ that guarantees existence of the periodic
solution on the same prescribed time interval as the whole-space solution. In addition to these estimates, we further prove that these convergence rates are uniformly sharp over a specifically constructed family of vector fields in  the weighted data class. 

Obtaining rates requires a proof architecture different from a qualitative compactness
argument.  We construct a localized whole-space comparison pair, identify the
consistency defects created by the cutoff, and estimate them by weighted energy
bounds.  A nonlinear stability estimate then controls the difference between this
localized comparison system and the periodic vorticity system.  The argument therefore
follows a consistency--stability principle: localization quantifies how accurately the
truncated whole-space fields satisfy the periodic equations, and stability controls the
propagation of the resulting defects on the interval $[0,T]$.

The result has a direct computational interpretation but a precise scope.  It controls
the computational-domain, or periodic-box, component of the error.  If
$\vv u_{L,N,\tau}$ denotes a fully discrete approximation, then schematically
\[
  \|\vv u-\vv u_{L,N,\tau}\|
  \leq \underbrace{\|\vv u-\vv u_p\|}_{\text{periodic-box error}}
      +\underbrace{\|\vv u_p-\vv u_{L,N,\tau}\|}_{\text{discretization error}}.
\]
The present analysis estimates the first term.  The second requires a separate study
of the Fourier resolution, the time step, aliasing, and the dependence of the
discretization constants on $L$.  Fourier spectral methods~\ccite{Guo} and exponential
time integrators~\cite{HO10,CoxMatthews02,Krogstad05} are discussed below as a
computational strategy, but a complete fully discrete error analysis is not claimed.  Nevertheless, numerical experiments based on this strategy can corroborate the theoretical predictions: they illustrate the distinct decay rates $L^{-\gamma}$ for the velocity and $L^{-\beta}$ for the vorticity, consistent with the convergence orders established in Theorem~\ref{thm:t2}.

\medskip

The four main features of our result are as follows:
\begin{itemize}
\item {\it The initial data need not be compactly supported.}  We propagate algebraic
localization through weighted energy estimates (Theorem~\ref{thm:t1}); the weights
$\langle x\rangle^\gamma$ and $\langle x\rangle^\beta$ give directly verifiable
control of the spatial tails and determine the box-size error bounds.
\item {\it We use a vorticity--velocity consistency--stability framework.}  The localized
whole-space fields satisfy a comparison system with explicitly identified cutoff
residuals (Lemma~\ref{lem:L1}), whereas the periodic target remains the standard
incompressible Navier--Stokes system in vorticity form.  This avoids introducing a
separate divergence correction for the truncated velocity while keeping every
localization defect visible in the estimates.
\item {\it We obtain distinct quantitative upper bounds for velocity and vorticity
(Theorem~\ref{thm:t2}).} For sufficiently large $L\geq 1$, the velocity error is bounded by
$C_0^we^{C\cE_{0,\!T}}\cdot e^{C_0T}L^{-\gamma}$ in $L^2$, while the vorticity error is bounded by
$C_0^we^{C\cE_{0,\!T}}\cdot e^{C_0T}L^{-\beta}$ in $H^1$,  where
$\gamma\in(\f32,\f52)$ and $\beta\in[\gamma,\gamma+1]$.  The periodic elliptic
recovery of the velocity contains an $L$-dependent low-frequency estimate, which
accounts for the possible loss of one algebraic order relative to the vorticity bound. 
\item {\it The sharpness of convergence rates.} The matching lower bounds in Section \ref{sec:sharpness} confirm the sharpness of both rates uniformly over a specifically constructed family of vector fields in the weighted data class. No uniform algebraic improvement beyond these rates is possible. The precise discussion of this sharpness is deferred to Section~\ref{sec:sharpness}.
\end{itemize}

\medskip

Motivated by the Biot-Savart formula, we define the  vorticity of  $\vv u$ as $\vv w:=\curl \vv u$.  The Cauchy problem \eqref{eq:INS} is then equivalently reformulated as the following vorticity equations
\beq\label{eq:vorticity}
\left\{
\begin{aligned}
&\partial_t \vv w+\vv u\cdot\nabla \vv w-\Delta \vv w=\vv w\cdot\nabla \vv u,\quad t>0,\,\,x\in\R^3,\\
&\vv u=(-\Delta)^{-1}\nabla\times \vv w,\\ 
&\vv w|_{t=0}=\curl \vv u_0=:\vv w_0.
\end{aligned}
\right.
\eeq

To bridge the full-space problem and its periodic approximation on large boxes, we introduce the localized quantities
\[
  \vv u^L=\varphi_L\vv u,
  \qquad
  \vv w^L=\varphi_L\vv w,
\]
where $\varphi_L(x)=\varphi\bigl(\f{x}{L}\bigr)$, and $\varphi\in C_c^\infty(\R^3)$ is a cutoff function satisfying
\beq\label{eq:cut-off} 
0\leq\varphi(x)\leq 1,\quad\text{and}\quad
\varphi(x)=\left\{\begin{aligned}
&1,\quad x\in Q_1:=[-1,1]^3,\\
&0,\quad x\notin Q_{2}:=[-2,2]^3,
\end{aligned}\right.
\eeq
with the derivative bounds 
$\|\nabla^j\varphi_L\|_{L^\infty}\lesssim L^{-j}$ and 
$\operatorname{supp}\nabla^j\varphi_L\subset \overline{Q_{2L}\setminus Q_L}$ for each $j\geq 1$.
These localized variables serve as an intermediate comparison object that will ultimately connect the two settings. However, a direct cutoff of the velocity is generally not divergence-free, and its curl is not simply the cutoff vorticity; indeed,
\[
  \dive\vv u^L=\vv u\cdot\na\varphi_L,
  \qquad
  \curl\vv u^L=\vv w^L+\na\varphi_L\times\vv u.
\]
Rather than suppressing these extra terms, we retain all such cutoff defects in the localized vorticity-velocity comparison system.  In particular, the localized pair satisfies
\[
  \p_t\vv w^L+\vv u^L\cdot\na\vv w^L-\Delta\vv w^L
  =\vv w^L\cdot\na\vv u^L+\vv f_L,
  \qquad
  -\Delta\vv u^L=\curl\vv w^L+\vv\r_L,
\]
where $\vv f_L$ and $\vv\r_L$ are supported in the cutoff region and are estimated explicitly in Lemma~\ref{lem:L1}.  This is precisely the comparison system that will mediate the passage from the full-space dynamics to the periodic one.

On the other end of this approximation, we introduce the periodic target system on the large box $Q_{2L}:=[-2L,2L]^3$ for $L\geq1$, which reads
\beq\label{eq:INS on Q 2L}
\left\{\begin{aligned}
&\p_t\vv w_p+\vv u_p\cdot\na\vv w_p-\Delta\vv w_p=\vv w_p\cdot\na\vv u_p,\quad t\in(0,T],\,\, x\in Q_{2L},\\
&-\Delta\vv u_p=\curl\vv w_p,\quad \int_{Q_{2L}}\vv u_p\,dx=\int_{\R^3}\vv u_0\,dx,\\
&\vv w_p|_{t=0}=\curl(\vv u_0\varphi_L),
\end{aligned}\right.
\eeq 
where $\vv u_0$ is given in \eqref{eq:INS}. Here, the periodic boundary conditions are imposed on $\vv u_p$ and $\vv w_p$. 

In contrast to the localized comparison system, the periodic target is genuinely incompressible: the Biot–Savart law together with the prescribed mean velocity enforces $\dive\vv u_p=0$, and the vorticity equation preserves the divergence-free condition $\dive\,\vv w_p=0$, provided it holds initially. Indeed, we assume that $\vv u_p\in H^2(Q_{2L}),\,\vv w_p\in H^1(Q_{2L})$ for all $t\in[0,T]$. Taking divergence of the periodic Biot–Savart relation gives $-\Delta(\dive\vv u_p)=0$. Since $\vv u_p$ is periodic, it follows  $\int_{Q_{2L}}\dive\vv u_p\,dx=0$. These facts imply that all Fourier coefficients of $\dive\vv u_p$ vanish, and hence $\dive\vv u_p=0$. With this in hand, applying the divergence to the vorticity  equation in \eqref{eq:INS on Q 2L} yields
\beno 
\p_t(\dive\vv w_p)+\vv u_p\cdot\na(\dive\vv w_p)-\Delta(\dive\vv w_p)=0,\quad\forall\,t\in(0,T].
\eeno
Taking $L^2$-inner product of this equation with $\dive\vv w_p$, and using both $\dive\vv u_p=0$ and the periodicity of $\vv w_p$, we obtain
\beno 
\f12\f{d}{dt}\|\dive\vv w_p\|_{L^2}^2+\|\na\dive\vv w_p\|_{L^2}^2=0,
\eeno
which together with the initial condition $\dive\vv w_p|_{t=0}=\dive\curl(\varphi_L\vv u_0)=0$ 
implies $\dive\vv w_p=0$ for all $t\in[0,T]$. Thus, unlike the localized comparison system with its explicit cutoff defects, the periodic system is fully incompressible, and it is precisely through estimating those defects that we pass from the full-space problem to the periodic one. 

\smallskip

The first main result is summarized in the theorem below.

\begin{theorem}[Quantitative periodic large-box error]\label{thm:t2}
Let $T>0$, $\gamma\in(\f32,\f52)$ and $ \beta\in[\gamma, \gamma+1]$. Suppose that
 $\vv u\in C([0,T];H^2(\R^3))$ is a strong solution to \eqref{eq:INS} with initial data $\vv u_0\in H^2(\R^3)$ satisfying
\beq\label{eq:ansatz 1}
\sup_{0\leq t\leq T}\|\vv u\|_{H^2}^2+\int_0^T\|\na \vv u\|_{H^2}^2dt\leq\cE_{0,\!T},
\eeq
where $\cE_{0,\!T}\geq 0$ depends on $\|\vv u_0\|_{H^2}^2$ and $T$.
Additionally, assume that $\vv u_0$  satisfies the weighted conditions
\beq\label{eq:ansatz 2}
\langle x\rangle^\gamma\vv u_0,\,\langle x\rangle^ \beta\vv w_0,\, \langle x\rangle^ \beta\na \vv w_0\in L^2(\R^3),
\eeq
where $\langle x\rangle:=(1+|x|^2)^{\f12}$. 
Then there exist constants $c_0^w\geq 1$ and $c_0>0$, such that for all $L\geq L_{0,T}^w:=c_0^we^{c\cE_{0,\!T}}\cdot e^{c_0T}$, \eqref{eq:INS on Q 2L} admits a unique solution $\vv w_p\in C([0,T];H^1(Q_{2L}))$ with $\na\vv w_p\in L^2([0,T];H^1(Q_{2L}))$ satisfying
\beq\label{eq:error estimate 1}
\sup_{0\leq t\leq T}\|\vv w-\vv w_p\|_{H^1(Q_{2L})}^2
+\int_0^T\|\na(\vv w-\vv w_p)\|_{H^1(Q_{2L})}^2dt
\leq C_0^we^{C\cE_{0,\!T}}\cdot e^{C_0T}L^{-2 \beta}.
\eeq
Moreover, there also holds
\beq\label{eq:error estimate 1a}
\sup_{0\leq t\leq T}\|\vv u-\vv u_p\|_{L^2(Q_{2L})}^2+\int_0^T\|\na(\vv u-\vv u_p)\|_{L^2(Q_{2L})}^2dt\leq C_0^we^{C\cE_{0,\!T}}\cdot e^{C_0T}L^{-2\gamma}.
\eeq
Here and in what follows, $c\geq 1$ and $C\geq 1$ denote generic universal constants. The constants $c_0\geq 1$ and $C_0\geq 1$ are of the form  $C(1+\|\vv u_0\|_{L^2}^2)$ for some $C\geq 1$, while  $c_0^w\geq1$ and $C_0^w\geq1$ depend on  $\|\langle x\rangle^\gamma\vv u_0\|_{L^2}^2,\,\|\langle x\rangle^ \beta\vv w_0\|_{L^2}$ and $\|\langle x\rangle^ \beta\na\vv w_0\|_{L^2}$. All constants $C$, $C_0$ and $C_0^w$  may vary from line to line. 
\end{theorem}
\begin{remark}
(1). The error estimates \eqref{eq:error estimate 1} and \eqref{eq:error estimate 1a} lead to
\beq\label{eq:large box limit}
\lim_{L\rightarrow\infty}\sup_{0\leq t\leq T}\bigl(\|\vv u-\vv u_p\|_{L^2(Q_{2L})}+\|\vv w-\vv w_p\|_{H^1(Q_{2L})}\bigr)=0,
\eeq
which rigorously justifies the large-box limit for the incompressible Navier--Stokes equations. 
From \eqref{eq:error estimate 1}, the $H^1$-norm convergence rate for the vorticity is $O(L^{-\beta})$; the rate $L^{-(\gamma+1)}$ is achieved when $\beta=\gamma+1$.

(2). The exponential factor $e^{C_0T}$ in the threshold $L_{0,T}^w$ and the estimates \eqref{eq:error estimate 1} and \eqref{eq:error estimate 1a} provides a convenient upper bound. Under stronger decay assumptions on the initial data, the time-dependence may be further refined. We elaborate on this point after proving Theorem \ref{thm:t1}.

(3). Additionally, if $\vv u_0\in H^k(\R^3)$ with $k\in\Z_{\geq 2}$, the $H^k$-regularity of the solution $\vv u$ to \eqref{eq:INS} is propagated throughout the lifespan $[0,T]$, and the uniform energy estimate \eqref{eq:ansatz 1} holds in $H^k(\R^3)$ (see \cite{Temam 1}). Moreover,  if $\langle x\rangle^\gamma\vv u_0,\,\langle x\rangle^ \beta\na^j \vv w_0\in L^2(\R^3),$ for $j=0,\cdots, k-1$, then the error estimates \eqref{eq:error estimate 1} and \eqref{eq:error estimate 1a} remain valid with $H^1(Q_{2L})$-norm replaced by $H^{k-1}(Q_{2L})$-norm. 
\end{remark}

\begin{remark}
(1). The a priori assumption \eqref{eq:ansatz 1} is standard in the analysis of the Navier–Stokes equations and is justified in the following settings. For arbitrary initial data  $\vv u_0\in H^s(\R^3)$ with $s\geq\f12$, the classical local existence theory (see \cite{Fujita-Kato}, \cite{Temam} and \cite{Temam 1}) guarantees the existence of a time $T>0$ such that \eqref{eq:ansatz 1} holds with the bound $\cE_{0,T}=\cE_0$ independent of $T$.
Moreover, if $\|\vv u_0\|_{H^s}$ is sufficiently small, the solution exists globally in time, and \eqref{eq:ansatz 1} remains valid for any $T>0$ with a uniform bound $\cE_{0}$ independent of $T$. For general initial data $\vv u_0\in H^s(\R^3)$ with $s\geq\f12$, however, the global existence of solutions to \eqref{eq:INS} remains a celebrated open problem. Nevertheless, \eqref{eq:ansatz 1} serves as a natural a priori estimate and is widely employed in the numerical analysis of the Navier–Stokes equations (see \cite{Heywood-Rannacher}). 

(2). Throughout this article, we treat $\cE_{0,T}$ as a given constant and do not track its explicit dependence on $T$. This is because the precise form of such dependence is problem-dependent and may vary according to the specific setting under consideration; we therefore refrain from pursuing it here.
\end{remark}

Before stating our second main result, we introduce a functional space $\cX_{\gamma,\beta}\subset\bigl(H^2(\R^3)\bigr)^3$ equipped with norm
\begin{equation}\label{eq:sharpness-data-norm}
 \|\vv v\|_{\cX_{\gamma,\beta}}
 :=\|\vv v\|_{H^2}
 +\|\langle x\rangle^\gamma \vv v\|_{L^2}
 +\|\langle x\rangle^\beta\curl\vv v\|_{L^2}
 +\|\langle x\rangle^\beta\nabla\curl\vv v\|_{L^2}.
\end{equation}
With this notation in place, for fixed $T>0$, the error estimates \eqref{eq:error estimate 1} and \eqref{eq:error estimate 1a} hold uniformly over bounded subset of $\cX_{\gamma,\beta}$. The theorem below strengthens this picture by establishing the sharpness of the algebraic rates.

\begin{theorem}[Uniform sharpness]\label{thm:optimal}
Under the assumptions of Theorem \ref{thm:t2}, there exists a family of vector fields in $\cX_{\gamma,\beta}$ such that, uniformly  over this family, neither the rate $L^{-\gamma}$ in \eqref{eq:error estimate 1a} nor the rate $L^{-\beta}$
in \eqref{eq:error estimate 1} can be  improved to  $L^{-\gamma-\sigma}$ or $L^{-\beta-\sigma}$ for any $\sigma>0$.
\end{theorem} 
\begin{remark}
(1). The sharpness assertion in Theorem \ref{thm:optimal} is understood in the uniform sense over the constructed family of vector fields. For one fixed datum $\vv u_0$ with bounded $\cX_{\gamma,\beta}$-norm, however, the rates may be faster, namely $o(L^{-\gamma})$ or $o(L^{-\beta})$ (see Remark \ref{rmk:fixed-datum-little-o}).

(2). The proof of the theorem proceeds by constructing this family of initial velocity fields in $\cX_{\gamma,\beta}$ and showing that the errors $\|\vv u-\vv u_p\|_{L^2}$ and $\|\vv w-\vv w_p\|_{H^1}$ admit uniform lower bounds of orders $L^{-\gamma}$ and $L^{-\beta}$, respectively. These lower bounds hold at the initial time and, for sufficiently small initial data, persist at any fixed time $t\in(0,t_*]$, for some sufficiently small $t_*\in(0,T]$. 
\end{remark}

\medskip
\noindent
{\bf Organization of the paper.}
Section~\ref{sec:prelim} collects notations, definitions, and technical lemmas used throughout the paper. 
In Section~\ref{sec:weighted}, we prove Theorem~\ref{thm:t1} on the propagation of weighted energy for solutions to the Navier--Stokes equations on $\R^3$.
Section~\ref{sec:largebox} is devoted to the large-box limit: we construct the approximate solutions (Lemma~\ref{lem:L1}) 
and prove the main approximation theorem (Theorem~\ref{thm:t2}). In Section \ref{sec:sharpness}, we prove that the two algebraic rates in Theorem ~\ref{thm:t2} are uniformly sharp; we then establish the corresponding lower bounds for small-data solutions at any fixed time $t\in (0,t_*]$.
A discussion of the numerical discretization strategy is presented in Section~\ref{sec:numerical}.

\section{Preliminaries}\label{sec:prelim}
\subsection{Notations and definitions}
The notation $f\lesssim g$ means that $f\leq ag$ for some universal constant $a>0$. Similarly,  $g\gtrsim f$ is equivalent to $f\lesssim g$, and  $f\sim g$ represents both $f\lesssim g$ and $g\lesssim f$ hold. 

Throughout the paper, $C\geq 1$ denotes a generic universal constant, whose value may change from line to line. Specific universal constants are denoted by $c,c_*,c_1,c_2,...$ or $C_*,C_1,C_2,...$. 

The notation $C_0\geq 1$ denotes a constant of the form  $C(1+\|\vv u_0\|_{L^2}^2)$ for some $C\geq 1$, which may also vary from line to line. Similarly, $C_0^w\geq 1$ denotes a  constant depending on $\|\langle x\rangle^\gamma\vv u_0\|_{L^2}^2,\,\|\langle x\rangle^ \beta\vv w_0\|_{L^2}$ and $\|\langle x\rangle^ \beta\na\vv w_0\|_{L^2}$, which may change from line to line as well. Specific constants of the form  $C(1+\|\vv u_0\|_{L^2}^2)$ are denoted by $c_0$ or $C_{01}, C_{02},...$. Specific constants depending on the same parameters as $C_0^w$ are denoted by $c_0^w$ or $C^w_{01}, C^w_{02},...$.

If $A,\,B$ are two operators, $[A,B]:=AB-BA$ denotes their commutator. For $k\in\Z_{\geq 1}$, we denote by  $\na^kf$ the collection of all partial derivatives $\p^\al f$ with $|\al|=k$ where $\al\in(\Z_{\geq 0})^3$.
	
Let $\Omega\subset\R^3$. When the domain is unambiguous,  we denote by $\|\cdot\|_{L^p}$ the standard $L^p(\Omega)$-norm for $1\leq p \leq \infty$. For $s\in\R$, $H^s(\Omega)$  denotes the classical  $L^2$-based inhomogeneous Sobolev space, equipped  with the norm $\|\cdot\|_{H^s}$.  The $L^2(\Omega)$-inner product of two functions $f$ and $g$ is defined by
\beno 
(f\,|\,g)\eqdefa\int_{\Omega}f\bar{g}dx.
\eeno

Let $Q_{aL}:=[-aL,aL]^3$ with $a>0$. For any periodic function $f$ on $Q_{aL}$,  we define its Fourier expansion  as 
\beno 
f(x)=\f{1}{(2aL)^3}\sum_{\vv k\in\Z^3}f^{(\vv k)}e^{i\vv k\cdot\f{\pi x}{aL}},
\eeno
where the Fourier coefficients $\{f^{(\vv k)}\}_{\vv k\in\Z^3}$ are defined by
\beno 
f^{(\vv k)}:=\int_{Q_{aL}}f(x)e^{-i\vv k\cdot\f{\pi x}{aL}}dx.
\eeno
Here the notation $f^{(\vv k)}$ is used on every $Q_{aL}$ whenever the domain is unambiguous.

\subsection{Technical lemmas} 
By the definition of Fourier expansions on the box $Q_{aL}$, we first obtain the following lemma.
\begin{lemma}[Fourier expansion]\label{lem:Fourier}
For any smooth $2aL$-periodic function $f$ on $Q_{aL}$, there hold
\beq\label{eq:Fourier norm}\begin{aligned}
\|f\|_{L^2(Q_{aL})}^2&=(2aL)^{-3}\sum_{\vv k\in\Z^3}|f^{(\vv k)}|^2,\\
\|\na^l f\|_{L^2(Q_{aL})}^2&\sim(2aL)^{-3}\sum_{\vv k\in\Z^3}\left|\f{\pi\vv k}{aL}\right|^{2l}\cdot|f^{(\vv k)}|^2,\quad\forall\, l\in\Z_{\geq 1}.
\end{aligned}\eeq
\end{lemma}

The second lemma concerns the Sobolev inequality in a periodic domain $Q_L=[-L,L]^3$.
\begin{lemma}[Sobolev embedding]\label{lem:Sobolev}
For any smooth $2L$-periodic function $f$ on $Q_L$ with $L\geq 1$, there hold
\beq\label{eq:sobolev}
\|f\|_{L^6(Q_L)}\lesssim L^{-1}\|f\|_{L^2(Q_L)}+\|\na f\|_{L^2(Q_L)},
\eeq
\beq\label{eq:sobolev in linfty}
\|f\|_{L^\infty(Q_L)}
\lesssim
\|\nabla f\|_{H^1(Q_L)}
+ L^{-3/2}\|f\|_{L^2(Q_L)}
\lesssim
\|f\|_{H^2(Q_L)}.
\eeq
Moreover, \eqref{eq:sobolev} and \eqref{eq:sobolev in linfty} remain valid on $Q_{aL}=[-aL,aL]^3$ for any $a > 0$.
\end{lemma}
\begin{proof}
Assume that $f$ is a $2L$-periodic function on $Q_L$. Defining 
\beno 
f_L(x):=f(Lx),\quad\forall\,x\in Q_1:=[-1,1]^3,
\eeno
we have for $1\leq p<\infty$,
\beno\begin{aligned}
&\|f_L\|_{L^p(Q_1)}=\Bigl(\int_{Q_1}|f(Lx)|^pdx\Bigr)^{\f{1}{p}}=L^{-\f{3}{p}}\|f\|_{L^p(Q_L)},\\
&\|\na f_L\|_{L^p(Q_1)}=L^{1-\f3p}\|\na f\|_{L^p(Q_L)}.
\end{aligned}
\eeno

The classical Sobolev inequality on $Q_1$ gives rise to
\beno
\|f_L\|_{L^6(Q_1)}\lesssim\|f_L\|_{H^1(Q_1)}\lesssim\|f_L\|_{L^2(Q_1)}+\|\na f_L\|_{L^2(Q_1)}.
\eeno
Then we obtain \eqref{eq:sobolev}. 

Using notation $\vv k=(k_1, k_2, k_3)\in\Z^3$, we have
\begin{align*}
\|f\|_{L^\infty(Q_L)}
\le \|f_L\|_{L^\infty(Q_1)} 
&\lesssim \sum_{1\le \max\{k_1,k_2,k_3\}\le R} | f_L^{(\vv k)}|
   + \sum_{\max\{k_1,k_2,k_3\}>R} |f_L^{(\vv k)}|
   + |f_L^{(0)}| \\
&\lesssim
R^{1/2}\|\nabla f_L\|_{L^2(Q_1)}
+ R^{-1/2}\|\nabla^2 f_L\|_{L^2(Q_1)}
+ \|f_L\|_{L^2(Q_1)}.
\end{align*}
Choosing $R= \|\nabla^2 f_L\|_{L^2(Q_1)} \|\nabla f_L\|_{L^2(Q_1)}^{-1}$, 
we obtain
\[
\|f\|_{L^\infty(Q_L)}
\lesssim
\|\nabla f_L\|_{L^2(Q_1)}^{1/2}\|\nabla^2 f_L\|_{L^2(Q_1)}^{1/2}
+\|f_L\|_{L^2(Q_1)}.
\]
Then we obtain \eqref{eq:sobolev in linfty}.
This completes the proof of the lemma.
\end{proof}

The last lemma is about the weighted div-curl lemma.
\begin{lemma}[div-curl]\label{lem:div-curl}
Let $\lambda(x)$ be a smooth positive function on $\R^3$. For all smooth vector field $\vv v\in H^1(\R^3)$ satisfying 
\beno 
\sqrt\lambda\na\vv v\in L^2(\R^3),\quad\f{|\na\lambda|}{\sqrt\lambda}\vv v\in L^2(\R^3),
\eeno 
we have
\beq\label{eq:div-curl}
\|\sqrt\lambda\na\vv v\|_{L^2}^2\leq2\|\sqrt\lambda\dive\vv v\|_{L^2}^2+2\|\sqrt\lambda\curl\vv v\|_{L^2}^2+9\bigl\|\f{|\na\lambda|}{\sqrt\lambda}\vv v\bigr\|_{L^2}^2.
\eeq
\end{lemma}
\begin{proof}
For any smooth vector field $\vv v$, we have
\beno 
-\Delta\vv v=\curl\curl\vv v-\na\dive\vv v.
\eeno
Multiplying this identity by $\lambda\vv v$ and then integrating over $\R^3$ yields 
\beno\begin{aligned}
\int_{\R^3}\lambda|\na\vv v|^2dx&=-\int_{\R^3}\sum_{j=1}^3\p_j\vv v\cdot\p_j\lambda\vv v\,dx+\int_{\R^3}\curl\vv v\cdot\curl(\lambda\vv v)dx+\int_{\R^3}\dive\vv v\cdot\dive(\lambda\vv v)dx\\
&\leq\int_{\R^3}\lambda|\curl\vv v|^2dx+\int_{\R^3}\lambda|\dive\vv v|^2dx+3\int_{\R^3}|\na\lambda|\cdot|\na\vv v|\cdot|\vv v|dx\\
&\overset{\text{H\"older}}{\leq}\int_{\R^3}\lambda|\curl\vv v|^2dx+\int_{\R^3}\lambda|\dive\vv v|^2dx+\f92\int_{\R^3}\f{|\na\lambda|^2}{\lambda}|\vv v|^2dx+\f12\int_{\R^3}\lambda|\na\vv v|^2dx,
\end{aligned}\eeno
which implies
\beno 
\|\sqrt\lambda\na\vv v\|_{L^2}^2\leq2\|\sqrt\lambda\dive\vv v\|_{L^2}^2+2\|\sqrt\lambda\curl\vv v\|_{L^2}^2+9\bigl\|\f{|\na\lambda|}{\sqrt\lambda}\vv v\bigr\|_{L^2}^2.
\eeno
This is exactly \eqref{eq:div-curl} which completes the proof of the lemma.
\end{proof}
\begin{remark}
In applications, we take $\lambda=\langle x\rangle^{2\beta}$, which  satisfies
\beno
|\na\lambda|\lesssim|\lambda|.
\eeno
Hence, \eqref{eq:div-curl} becomes 
\beno
\|\sqrt\lambda\na\vv v\|_{L^2}^2\lesssim\|\sqrt\lambda\dive\vv v\|_{L^2}^2+\|\sqrt\lambda\curl\vv v\|_{L^2}^2+\bigl\|\sqrt\lambda\vv v\bigr\|_{L^2}^2.
\eeno
In particular, for a smooth divergence-free vector field $\vv u$,  taking $\vv v=\p^\al\vv u$ with $\al\in(\Z_{\geq0})^3$, $|\al|\geq1$, we obtain
\beq\label{eq:div-curl 1}
\|\sqrt\lambda\na\p^\al\vv u\|_{L^2}^2\lesssim\|\sqrt\lambda\p^\al(\curl\vv u)\|_{L^2}^2+\bigl\|\sqrt\lambda\na\p^{|\al|-1}\vv u\bigr\|_{L^2}^2.
\eeq

For $m\in\Z_{\geq 1}$ , we may iterate \eqref{eq:div-curl 1} to derive 
\beq\label{eq:div-curl 2}
\|\sqrt\lambda\na\p^m\vv u\|_{L^2}^2\lesssim\sum_{l=1}^m\|\sqrt\lambda\p^l(\curl\vv u)\|_{L^2}^2+\bigl\|\sqrt\lambda\na\vv u\bigr\|_{L^2}^2.
\eeq
Using this estimate together with \eqref{eq:div-curl}, for $m\in\Z_{\geq 0}$, we obtain
\beq\label{eq:div-curl 3}
\|\sqrt\lambda\na\p^m\vv u\|_{L^2}^2\lesssim\sum_{l=0}^m\|\sqrt\lambda\p^l(\curl\vv u)\|_{L^2}^2+\Bigl\|\f{|\na\lambda|}{\sqrt\lambda}\vv u\Bigr\|_{L^2}^2.
\eeq
\end{remark}

\section{Weighted energy estimates for the whole-space solution}\label{sec:weighted}
To construct approximate solutions supported on a large box for \eqref{eq:INS} and \eqref{eq:vorticity}, we need the following theorem on the propagation of their weighted energy.
\begin{theorem}\label{thm:t1}
Under the assumptions of Theorem \ref{thm:t2}, it follows that
\beq\label{eq:propagation of weighted energy}
\begin{aligned}
&\sup_{0\leq t\leq T}\bigl(\|\langle x\rangle^\gamma\vv u\|_{L^2}^2+\|\langle x\rangle^\beta\na\vv u\|_{L^2}^2+\|\langle x\rangle^\beta\na^2\vv u\|_{L^2}^2\bigr)\\
&\qquad+\int_0^T\bigl(\|\langle x\rangle^\gamma\na\vv u\|_{L^2}^2+\|\langle x\rangle^\beta\na^2\vv u\|_{L^2}^2+\|\langle x\rangle^\beta\na^3\vv u\|_{L^2}^2\bigr)d\tau\\
&\leq C_0^we^{C\cE_{0,\!T}}\cdot e^{C_0T}.
\end{aligned}\eeq
\end{theorem}
\begin{proof}
We derive the estimates for $\langle x\rangle^\gamma\vv u,\,\langle x\rangle^\beta\na\vv u,\, \langle x\rangle^\beta\na^2 \vv u$ one by one.

{\bf Step 1. Estimate for $\langle x\rangle^\gamma\vv u$.} Taking the $L^2(\R^3)$-inner product of the first equation in \eqref{eq:INS} with $\langle x\rangle^{2\gamma}\vv u$ results 
\beq\label{eq:e1}
\f12\f{d}{dt}\|\langle x\rangle^\gamma\vv u\|_{L^2}^2
-\bigl(\Delta\vv u\,|\,\langle x\rangle^{2\gamma}\vv u\bigr)
=-\bigl(\na p\,|\,\langle x\rangle^{2\gamma}\vv u\bigr)
-\bigl(\vv u\cdot\na\vv u\,|\,\langle x\rangle^{2\gamma}\vv u\bigr).
\eeq

For the term $-\bigl(\Delta\vv u\,|\,\langle x\rangle^{2\gamma}\vv u\bigr)$, integration by parts yields
\beno\begin{aligned} 
-\bigl(\Delta\vv u\,|\,\langle x\rangle^{2\gamma}\vv u\bigr)
&=\bigl(\na\vv u\,|\,\langle x\rangle^{2\gamma}\na\vv u\bigr)
+\bigl(\na\vv u\,|\,\vv u\otimes\na\langle x\rangle^{2\gamma}\bigr)\\ 
&=\|\langle x\rangle^\gamma\na \vv u\|_{L^2}^2
+\gamma\int_{\R^3}\na(|\vv u|^2)\cdot\langle x\rangle^{2(\gamma-1)}x\,dx\\ 
&
=\|\langle x\rangle^\gamma\na \vv u\|_{L^2}^2
-\gamma\int_{\R^3}|\vv u|^2\na\cdot(\langle x\rangle^{2(\gamma-1)}x)dx,
\end{aligned}\eeno 
which along with $0\leq\gamma<\f52$ implies
\beq\label{eq:e1a}
-\bigl(\Delta\vv u\,|\,\langle x\rangle^{2\gamma}\vv u\bigr)
\geq \|\langle x\rangle^\gamma\na \vv u\|_{L^2}^2-15\|\langle x\rangle^{\gamma-1}\vv u\|_{L^2}^2.
\eeq

For the term $-\bigl(\vv u\cdot\na\vv u\,|\,\langle x\rangle^{2\gamma}\vv u\bigr)$, integration by parts together with $\dive\vv u=0$ gives rise to
\beno\begin{aligned}
-\bigl(\vv u\cdot\na\vv u\,|\,\langle x\rangle^{2\gamma}\vv u\bigr)&=\f12\int_{\R^3}\dive(\langle x\rangle^{2\gamma}\vv u)|\vv u|^2dx=\gamma\int_{\R^3}\langle x\rangle^{2\gamma-2}x\cdot\vv u|\vv u|^2dx,
\end{aligned}
\eeno 
which implies
\beq\label{eq:e1b}
\bigl|\bigl(\vv u\cdot\na\vv u\,|\,\langle x\rangle^{2\gamma}\vv u\bigr)\bigr|
\lesssim\|\vv u\|_{L^\infty}\|\langle x\rangle^\gamma\vv u\|_{L^2}\|\langle x\rangle^{\gamma-1}\vv u\|_{L^2}.
\eeq

Hence, by virtue of \eqref{eq:e1a} and \eqref{eq:e1b}, we deduce from \eqref{eq:e1}  that
\beq\label{eq:e2}\begin{aligned}
\f12\f{d}{dt}\|\langle x\rangle^\gamma\vv u\|_{L^2}^2
+\|\langle x\rangle^\gamma\na \vv u\|_{L^2}^2
&\leq 15\|\langle x\rangle^{\gamma-1}\vv u\|_{L^2}^2+\|\langle x\rangle^\gamma\na p\|_{L^2}\cdot\|\langle x\rangle^\gamma\vv u\|_{L^2}\\ 
&\qquad
+C\|\vv u\|_{L^\infty}\cdot\|\langle x\rangle^\gamma\vv u\|_{L^2}\cdot\|\langle x\rangle^{\gamma-1}\vv u\|_{L^2}.
\end{aligned}\eeq
It remains to estimate $\|\langle x\rangle^\gamma\na p\|_{L^2}$. 

By taking divergence on both sides of the first equation in \eqref{eq:INS}, we have
\beno
-\Delta p =\dive(\vv u\cdot\na\vv u)
= \sum_{j,k=1}^3 \p_j(u^k\p_ku^j)
\overset{\dive\vv u=0}{=}\sum_{j,k=1}^3\p_ku^j\p_ju^k,
\eeno
which implies
\beno\begin{aligned}
\na p(t,x)&=\f{1}{4\pi}\sum_{j,k=1}^3\int_{\R^3}\na_x\Bigl(\f{1}{|x-y|}\Bigr)\p_k(u^j\p_ju^k)(t,y)dy.
\end{aligned}\eeno
Introducing a cut-off function $\theta(x)\in C_c^\infty(\R^3)$ such that
\beno 
0\leq\theta(x)\leq 1,\quad\theta(x)=1\quad\text{if }\, |x|\leq 1,\quad\text{and}\quad
\theta(x)=0\quad\text{if }\, |x|\geq 2.
\eeno
we split $\na p$ into two parts as follows
\beq\label{eq:e3}\begin{aligned}
\na p(t,x)&=\f{1}{4\pi}\sum_{j,k=1}^3\int_{\R^3}\na_x(\f{1}{|x-y|})\theta(x-y)
		(\p_ku^j\p_ju^k)(t,y)dy\\ 
&\qquad
+\f{1}{4\pi}\sum_{j,k=1}^3\int_{\R^3}\na_x(\f{1}{|x-y|})
	\bigl(1-\theta(x-y)\bigr)\p_k(u^j\p_ju^k)(t,y)dy\\ 
&=:I_1(t,x)+I_2(t,x).
\end{aligned}\eeq
In the above decomposition, both forms $-\Delta p=\operatorname{div}(\vv u\cdot\nabla\vv u)$ and $-\Delta p=\sum_{j,k}\partial_k u^j\partial_j u^k$ are equivalent under $\operatorname{div}\vv u=0$. For $I_1$, which is supported near the diagonal, we estimate directly using the product form. For $I_2$, the far-field part, we employ the divergence form and integrate by parts; the cut-off $\theta$ ensures that no boundary terms appear at infinity. The resulting kernel bounds $|\partial_{x_j}\partial_{x_k}\nabla_x(1/|x-y|)|\lesssim|x-y|^{-4}$ are then used to control the weighted integral.

{\bf Estimate for $I_1$.} For any $|x-y|\leq 2$, there holds
\beq\label{eq:e4} 
\langle x\rangle^\gamma\lesssim\langle y\rangle^\gamma.
\eeq
Using the bound $\bigl|\na_x\bigl(\f{1}{|x-y|}\bigr)\bigr|\lesssim\f{1}{|x-y|^2}$, we obtain 
\beno 
\langle x\rangle^\gamma |I_1(t,x)|
\lesssim\sum_{j,k=1}^3\int_{|x-y|\leq 2}\f{1}{|x-y|^2}\langle y\rangle^\gamma
(|\p_ku^j|\cdot|\p_ju^k|)(t,y)dy.
\eeno
Applying Young's and H\"older's inequalities to the above inequality yields
\beno
\|\langle x\rangle^\gamma I_1\|_{L^2}\lesssim\Bigl\|\f{1_{|x|\leq 2}}{|x|^2}\Bigr\|_{L^1}\cdot\|\langle x\rangle^\gamma|\na\vv u|^2\|_{L^2}\lesssim\|\na\vv u\|_{L^3}\cdot\|\langle x\rangle^\gamma\na\vv u\|_{L^6}.
\eeno
By Sobolev inequality, we have
\beno 
\|\langle x\rangle^\gamma I_1\|_{L^2}
\lesssim\|\na\vv u\|_{H^1}\cdot\|\na(\langle x\rangle^\gamma\na\vv u)\|_{L^2}\lesssim\|\na\vv u\|_{H^1}\cdot\bigl(\|\langle x\rangle^\gamma\na^2\vv u\|_{L^2}+\|\langle x\rangle^{\gamma-1}\na\vv u\|_{L^2}\bigr),
\eeno
which together with the div-curl formula \eqref{eq:div-curl 3} and $\dive\vv u=0$ implies
\beq\label{eq:e5}
\|\langle x\rangle^\gamma I_1\|_{L^2}
\lesssim\|\na\vv u\|_{H^1}\cdot\bigl(\|\langle x\rangle^\gamma\na\vv w\|_{L^2}+\|\langle x\rangle^\gamma\vv w\|_{L^2}+\|\langle x\rangle^{\gamma-1}\vv u\|_{L^2}\bigr).
\eeq

{\bf Estimate for $I_2$.} 
Integrating by parts twice (once in $\p_k$ and once in $\p_j$) leads to
\beno\begin{aligned}
I_2(t,x)
&=-\f{1}{4\pi}\sum_{j,k=1}^3\int_{\R^3}\na_x(\f{1}{|x-y|})(\p_k\theta)(x-y)(u^j\p_ju^k)(t,y)dy\\
&\qquad
-\f{1}{4\pi}\sum_{j,k=1}^3\int_{\R^3}\p_{x_k}\na_x(\f{1}{|x-y|})(\p_j\theta)(x-y)(u^ju^k)(t,y)dy\\ 
&\qquad+\f{1}{4\pi}\sum_{j,k=1}^3\int_{\R^3}\p_{x_j}\p_{x_k}\na_x(\f{1}{|x-y|})\bigl(1-\theta(x-y)\bigr)(u^ju^k)(t,y)dy\\ 
&
=:I_{21}(t,x)+I_{22}(t,x)+I_{23}(t,x).
\end{aligned}\eeno

For $I_{21}$ and $I_{22}$, since the integrations occur for all $1\leq |x-y|\leq 2$, similar derivation as \eqref{eq:e5} yields 
\beno\begin{aligned}
\|\langle x\rangle^\gamma I_{21}\|_{L^2}+\|\langle x\rangle^\gamma I_{22}\|_{L^2}
&\lesssim\|\vv u\|_{L^\infty}\cdot\bigl(\|\langle x\rangle^\gamma\na\vv u\|_{L^2}+\|\langle x\rangle^\gamma\vv u\|_{L^2}\bigr),
\end{aligned}\eeno
which along with the div-curl formula \eqref{eq:div-curl} implies
\beq\label{eq:e6}
\|\langle x\rangle^\gamma I_{21}\|_{L^2}+\|\langle x\rangle^\gamma I_{22}\|_{L^2}\lesssim\|\na\vv u\|_{H^1}\cdot\bigl(\|\langle x\rangle^\gamma\vv w\|_{L^2}+\|\langle x\rangle^\gamma\vv u\|_{L^2}\bigr).
\eeq

For $I_{23}$, note that the kernel satisfies $|\p_{x_j}\p_{x_k}\na_x(1/|x-y|)|\lesssim |x-y|^{-4}$ and the integrations occur for all $|x-y|\geq 1$. For $|x-y|\geq 1$,  we have
\beno\begin{aligned}
\langle x\rangle^2&=1+|x|^2 \leq 1+(|x-y|+|y|)^2
\leq 1+|y|^2+|x-y|^2+2|x-y|\cdot|y|\\
&\leq \langle y\rangle^2+|x-y|^2+2|x-y|\cdot\langle y\rangle
\leq 4|x-y|^2\langle y\rangle^2,
\end{aligned}\eeno
which implies
\beno
\langle x\rangle^\gamma\lesssim|x-y|^\gamma\langle y\rangle^\gamma.
\eeno
Hence, we obtain 
\beno
\langle x\rangle^\gamma|I_{23}(t,x)|
\lesssim\int_{|x-y|\geq 1}\f{1}{|x-y|^{4-\gamma}}\cdot\langle y\rangle^\gamma|\vv u(t,y)|^2dy.
\eeno
Applying Young's  and H\"older's inequalities, and using $\gamma<\f52$, we get
\beq\label{eq:e7}
\|\langle x\rangle^\gamma I_{23}\|_{L^2}
\lesssim\Bigl\|\f{1_{|x|\geq 1}}{|x|^{4-\gamma}}\Bigr\|_{L^2}\cdot\|\vv u\|_{L^2}\cdot\|\langle x\rangle^\gamma\vv u\|_{L^2}
\lesssim\|\vv u\|_{L^2}\cdot\|\langle x\rangle^\gamma\vv u\|_{L^2}.
\eeq

Thanks to \eqref{eq:e6} and \eqref{eq:e7}, we obtain 
\beq\label{eq:e8}
\|\langle x\rangle^\gamma I_2\|_{L^2}\lesssim\|\vv u\|_{H^2}\cdot\bigl(\|\langle x\rangle^\gamma\vv w\|_{L^2}+\|\langle x\rangle^\gamma\vv u\|_{L^2}\bigr).
\eeq

By virtue of \eqref{eq:e5} and \eqref{eq:e8}, we deduce from \eqref{eq:e3} that
\beno 
\|\langle x\rangle^\gamma\na p\|_{L^2}
\lesssim\|\vv u\|_{H^2}\cdot\bigl(\|\langle x\rangle^\gamma\na\vv w\|_{L^2}+\|\langle x\rangle^\gamma\vv w\|_{L^2}+\|\langle x\rangle^\gamma\vv u\|_{L^2}\bigr),
\eeno
which together with \eqref{eq:e2} shows
\beno\begin{aligned}
&\quad\f12\f{d}{dt}\|\langle x\rangle^\gamma\vv u\|_{L^2}^2
+\|\langle x\rangle^\gamma\na \vv u\|_{L^2}^2
\\ 
&\leq 15\|\langle x\rangle^{\gamma-1}\vv u\|_{L^2}^2
+C\|\vv u\|_{H^2}\cdot\bigl(\|\langle x\rangle^\gamma\na\vv w\|_{L^2}+\|\langle x\rangle^\gamma\vv w\|_{L^2}+\|\langle x\rangle^\gamma\vv u\|_{L^2}\bigr)\|\langle x\rangle^\gamma\vv u\|_{L^2}.
\end{aligned}\eeno
By Young's inequality, we obtain
\beq\label{eq:e10}
\begin{aligned}
&\f{d}{dt}\|\langle x\rangle^\gamma\vv u\|_{L^2}^2
+2\|\langle x\rangle^\gamma\na \vv u\|_{L^2}^2\\
&
\leq 30\|\langle x\rangle^{\gamma-1}\vv u\|_{L^2}^2+C\|\vv u\|_{H^2}\bigl(\|\langle x\rangle^\gamma\vv u\|_{L^2}^2+\|\langle x\rangle^\gamma\vv w\|_{L^2}^2+\|\langle x\rangle^\gamma\na\vv w\|_{L^2}^2\bigr).
\end{aligned}\eeq

{\bf Step 2. Estimate for $\langle x\rangle^\beta\vv w$.} As in Step 1, taking the $L^2(\R^3)$-inner product of \eqref{eq:vorticity} with $\langle x\rangle^{2\beta}\vv w$, we obtain
 \beq\label{eq:e11}
\f12\f{d}{dt}\|\langle x\rangle^\beta\vv w\|_{L^2}^2
-\bigl(\Delta\vv w\,|\,\langle x\rangle^{2\beta}\vv w\bigr)
=-\bigl(\vv u\cdot\na\vv w\,|\,\langle x\rangle^{2\beta}\vv w\bigr)+\bigl(\vv w\cdot\na\vv u\,|\,\langle x\rangle^{2\beta}\vv w\bigr).
\eeq
Applying \eqref{eq:e1a} to $\vv w$ with $\gamma$ replaced by $\beta$, and using $\beta\leq\gamma+1<\f72$, we obtain
\beq\label{eq:e12}
-\bigl(\Delta\vv w\,|\,\langle x\rangle^{2\beta}\vv w\bigr)
\geq \|\langle x\rangle^\beta\na \vv w\|_{L^2}^2-\beta(2\beta+1)\|\langle x\rangle^{\beta-1}\vv w\|_{L^2}^2
\geq \|\langle x\rangle^\beta\na \vv w\|_{L^2}^2-28\|\langle x\rangle^{\beta-1}\vv w\|_{L^2}^2.
\eeq

For the first term on the right-hand side (RHS) of \eqref{eq:e11}, a similar derivation as \eqref{eq:e1b} gives
\beq\label{eq:e13}\begin{aligned}
\bigl|\bigl(\vv u\cdot\na\vv w\,|\,\langle x\rangle^{2\beta}\vv w\bigr)\bigr|
&\leq\beta\|\vv u\|_{L^\infty}\|\langle x\rangle^\beta\vv w\|_{L^2}\|\langle x\rangle^{\beta-1}\vv w\|_{L^2}\\
&
\leq\f14\|\langle x\rangle^{\beta-1}\vv w\|_{L^2}^2
+C\|\na\vv u\|_{H^1}^2\|\langle x\rangle^\beta\vv w\|_{L^2}^2.
\end{aligned}\eeq
For the last term in \eqref{eq:e11}, applying H\"older's inequality and Sobolev inequality results  
\beno\begin{aligned}
\bigl|\bigl(\vv w\cdot\na\vv u\,|\,\langle x\rangle^{2\beta}\vv w\bigr)\bigr|
&\leq\|\na\vv u\|_{L^3}\|\langle x\rangle^\beta\vv w\|_{L^6}\|\langle x\rangle^\beta\vv w\|_{L^2}\\
&\leq C\|\na\vv u\|_{H^1}\bigl(\|\langle x\rangle^\beta\na\vv w\|_{L^2}+\|\langle x\rangle^{\beta-1}\vv w\|_{L^2}\bigr)\|\langle x\rangle^\beta\vv w\|_{L^2}\\
&\leq\f14\|\langle x\rangle^\beta\na\vv w\|_{L^2}^2+\f14\|\langle x\rangle^{\beta-1}\vv w\|_{L^2}^2
+C\|\na\vv u\|_{H^1}^2\|\langle x\rangle^\beta\vv w\|_{L^2}^2.
\end{aligned}\eeno
Combining this estimate  with \eqref{eq:e12} and \eqref{eq:e13}, and using the fact that $\|\langle x\rangle^{\beta-1}\vv w\|_{L^2}^2\leq \|\langle x\rangle^{\beta-1}\na\vv u\|_{L^2}^2$, we deduce from \eqref{eq:e11} that
\beq\label{eq:e14}
\begin{aligned}
\f{d}{dt}\|\langle x\rangle^\beta\vv w\|_{L^2}^2
+\f32\|\langle x\rangle^\beta\na \vv w\|_{L^2}^2
&\leq 57\|\langle x\rangle^{\beta-1}\na\vv u\|_{L^2}^2
+C\|\na\vv u\|_{H^1}^2\|\langle x\rangle^\beta\vv w\|_{L^2}^2.
\end{aligned}\eeq

{\bf Step 3. Estimate for $\langle x\rangle^\beta\na\vv w$.}
Applying $\p_j$ to \eqref{eq:vorticity} for $j=1,2,3$, we have
\beno
\p_t(\p_j\vv w)-\Delta(\p_j\vv w)=-\vv u\cdot\na(\p_j\vv w)+(\p_j\vv w)\cdot\na\vv u-\p_j\vv u\cdot\na\vv w+\vv w\cdot\na(\p_j\vv u).
\eeno
A similar derivation as \eqref{eq:e14} yields
\beq\label{eq:e15}\begin{aligned}
&\f{d}{dt}\|\langle x\rangle^\beta\na\vv w\|_{L^2}^2
+\f32\|\langle x\rangle^\beta\na^2 \vv w\|_{L^2}^2
\leq57\|\langle x\rangle^{\beta-1}\na\vv w\|_{L^2}^2
+C\|\na\vv u\|_{H^1}^2\|\langle x\rangle^\beta\na\vv w\|_{L^2}^2\\
&\qquad\qquad\qquad+\underbrace{2\sum_{j=1}^3\Bigl(\bigl|\bigl(\p_j\vv u\cdot\na\vv w\,|\,\langle x\rangle^{2\beta}\p_j\vv w\bigr)\bigr|+\bigl|\bigl(\vv w\cdot\na(\p_j\vv u)\,|\,\langle x\rangle^{2\beta}\p_j\vv w\bigr)\bigr|\Bigr)}_{A}.
\end{aligned}\eeq

Using H\"older's inequality and Sobolev inequality, we get
\beno\begin{aligned}
A&\leq2\|\na\vv u\|_{L^3}\|\langle x\rangle^\beta\na\vv w\|_{L^6}\|\langle x\rangle^\beta\na\vv w\|_{L^2}
+2\|\na^2\vv u\|_{L^3}\|\langle x\rangle^\beta\vv w\|_{L^6}\|\langle x\rangle^\beta\na\vv w\|_{L^2}\\ 
&\leq C\|\na\vv u\|_{H^2}\bigl(\|\langle x\rangle^\beta\na^2\vv w\|_{L^2}\|\langle x\rangle^\beta\na\vv w\|_{L^2}+\|\langle x\rangle^{\beta-1}\na\vv w\|_{L^2}\|\langle x\rangle^\beta\na\vv w\|_{L^2}\\
&\qquad\qquad+\|\langle x\rangle^\beta\na\vv w\|_{L^2}\|\langle x\rangle^\beta\na\vv w\|_{L^2}+\|\langle x\rangle^{\beta-1}\vv w\|_{L^2}\|\langle x\rangle^\beta\na\vv w\|_{L^2}\bigr)\\
&\leq\f12\|\langle x\rangle^\beta\na^2\vv w\|_{L^2}^2+\f12\|\langle x\rangle^\beta\na\vv w\|_{L^2}^2+\f12\|\langle x\rangle^{\beta-1}\vv w\|_{L^2}^2
+C\|\na\vv u\|_{H^2}^2\|\langle x\rangle^\beta\na\vv w\|_{L^2}^2,
\end{aligned}\eeno
from which and \eqref{eq:e15}, we deduce that
\beq\label{eq:e16}\begin{aligned}
\f{d}{dt}\|\langle x\rangle^\beta\na\vv w\|_{L^2}^2
+\|\langle x\rangle^\beta\na^2 \vv w\|_{L^2}^2&\leq58\|\langle x\rangle^\beta\na\vv w\|_{L^2}^2+\f12\|\langle x\rangle^{\beta-1}\na\vv u\|_{L^2}^2\\
&\qquad
+C\|\na\vv u\|_{H^2}^2\|\langle x\rangle^\beta\na\vv w\|_{L^2}^2.
\end{aligned}\eeq

{\bf Step 4. Weighted energy estimates.} In view of \eqref{eq:e10}, \eqref{eq:e14} and \eqref{eq:e16}, we define the weighted energy functional as follows
\beno 
\cE^w(t):=\|\langle x\rangle^\gamma\vv u\|_{L^2}^2+\f{1}{57}\|\langle x\rangle^ \beta\vv w\|_{L^2}^2+\f{1}{57\times58}\|\langle x\rangle^ \beta\na\vv w\|_{L^2}^2.
\eeno
Then for $\beta\in[\gamma,\gamma+1]$, we derive that
\beno
\begin{aligned}
&\f{d}{dt}\cE^w(t)
+\f12\bigl(\|\langle x\rangle^\gamma\na \vv u\|_{L^2}^2+\f{1}{57}\|\langle x\rangle^ \beta\na \vv w\|_{L^2}^2+\f{1}{57\times58}\|\langle x\rangle^ \beta\na^2 \vv w\|_{L^2}^2\bigr)\\
&\leq C\|\langle x\rangle^{\gamma-1}\vv u\|_{L^2}^2+ C\bigl(\|\vv u\|_{H^2}+\|\na\vv u\|_{H^2}^2\bigr)\bigl(\|\langle x\rangle^\gamma\vv u\|_{L^2}^2+\|\langle x\rangle^ \beta\vv w\|_{L^2}^2+\|\langle x\rangle^ \beta\na\vv w\|_{L^2}^2\bigr).
\end{aligned}\eeno
We remark that the terms arising from the first term on the RHS of \eqref{eq:e14} and from the first two terms on the RHS of \eqref{eq:e16} are absorbed by the diffusion terms on the LHS of the above diffusion tems.
Applying Gronwall's inequality to the above inequality, we deduce that for all $t\in[0,T],$
\beq\label{eq:e18}
\begin{aligned}
&\cE^w(t)
+\f12\int_0^t\Bigl(\|\langle x\rangle^\gamma\na \vv u\|_{L^2}^2+\f{1}{57}\|\langle x\rangle^ \beta\na \vv w\|_{L^2}^2+\f{1}{57\times58}\|\langle x\rangle^\beta\na^2 \vv w\|_{L^2}^2\Bigr)d\tau\\
&\leq\exp\Bigl(C\int_0^t\bigl(\|\vv u\|_{H^2}+\|\na\vv u\|_{H^2}^2\bigr)d\tau\Bigr)\bigl(\cE^w(0)+Ct\sup_{0\leq\tau\leq t}\|\langle x\rangle^{\gamma-1}\vv u\|_{L^2}^2\bigr).
\end{aligned}\eeq

Notice that 
\beno 
\int_0^T\|\vv u\|_{H^2}dt\leq T+\int_0^T\|\vv u\|_{H^2}^2dt\leq T\bigl(1+\sup_{0\leq t\leq T}\|\vv u\|_{L^2}^2\bigr)+\int_0^T\|\na\vv u\|_{H^1}^2dt,
\eeno 
which along with the energy identity for \eqref{eq:INS}
\beq\label{eq:identity} 
\f12\|\vv u(t)\|_{L^2}^2+\int_0^t\|\na\vv u\|_{L^2}^2d\tau=\f12\|\vv u_0\|_{L^2}^2,
\eeq
implies
\beno 
\int_0^t\bigl(\|\vv u\|_{H^2}+\|\na\vv u\|_{H^2}^2\bigr)d\tau\leq T(1+\|\vv u_0\|_{L^2}^2)+2\int_0^T\|\na\vv u\|_{H^2}^2dt\leq T(1+\|\vv u_0\|_{L^2}^2)+2\cE_{0,\!T},
\eeno
where we used the assumption \eqref{eq:ansatz 1} in the last inequality.  Consequently, by the definition of $\cE^w(t)$, we deduce from \eqref{eq:e18} that
\beq\label{eq:e18a}
\begin{aligned}
&\sup_{0\leq t\leq T}\bigl(\|\langle x\rangle^\gamma\vv u\|_{L^2}^2+\|\langle x\rangle^ \beta\vv w\|_{L^2}^2+\|\langle x\rangle^ \beta\na\vv w\|_{L^2}^2\bigr)\\
&\qquad
+\int_0^T\bigl(\|\langle x\rangle^\gamma\na \vv u\|_{L^2}^2+\|\langle x\rangle^ \beta\na \vv w\|_{L^2}^2+\|\langle x\rangle^ \beta\na^2 \vv w\|_{L^2}^2\bigr)dt\\
&\leq e^{C\cE_{0,\!T}}\cdot e^{CT(1+\|\vv u_0\|_{L^2}^2)}\bigl(C_0^w+CT\sup_{0\leq t\leq T}\|\langle x\rangle^{\gamma-1}\vv u\|_{L^2}^2\bigr).
\end{aligned}\eeq

To bound the last term  of \eqref{eq:e18a}, for $\gamma\in[0,\f52)$, applying the same argument with $(\gamma,\beta)$ replaced by $(\gamma-1,\beta-1)$, and then by $(\gamma-2,\beta-2)$, to reduce the term $\|\langle x\rangle^{\gamma-1}\vv u\|_{L^2}^2$ to $\|\vv u\|_{L^2}^2$. This yields
\beno\begin{aligned}
\sup_{0\leq t\leq T}\|\langle x\rangle^{\gamma-1}\vv u\|_{L^2}^2&\leq e^{C\cE_{0,\!T}}\cdot e^{CT(1+\|\vv u_0\|_{L^2}^2)}\bigl(C_0^w+CT\sup_{0\leq t\leq T}\|\langle x\rangle^{\gamma-2}\vv u\|_{L^2}^2\bigr),\\
\sup_{0\leq t\leq T}\|\langle x\rangle^{\gamma-2}\vv u\|_{L^2}^2&\leq e^{C\cE_{0,\!T}}\cdot e^{CT(1+\|\vv u_0\|_{L^2}^2)}\bigl(C_0^w+CT\sup_{0\leq t\leq T}\|\vv u\|_{L^2}^2\bigr),
\end{aligned}\eeno
which, along with \eqref{eq:identity}, implies
\beno
\begin{aligned} 
\sup_{0\leq t\leq T}\|\langle x\rangle^{\gamma-2}\vv u\|_{L^2}^2
&\leq e^{C\cE_{0,\!T}}\cdot e^{CT(1+\|\vv u_0\|_{L^2}^2)}\bigl(C_0^w+CT\|\vv u_0\|_{L^2}^2\bigr)\leq C_0^we^{C\cE_{0,\!T}}\cdot e^{CT(1+\|\vv u_0\|_{L^2}^2)},
\end{aligned}\eeno 
and consequently,
\beno
\sup_{0\leq t\leq T}\|\langle x\rangle^{\gamma-1}\vv u\|_{L^2}^2\leq C_0^we^{C\cE_{0,\!T}}\cdot e^{CT(1+\|\vv u_0\|_{L^2}^2)}.
\eeno 
Substituting this estimate into \eqref{eq:e18} yields
\beq\label{eq:e18b}
\begin{aligned}
&\sup_{t\in(0,T)}\bigl(\|\langle x\rangle^\gamma\vv u\|_{L^2}^2+\|\langle x\rangle^ \beta\vv w\|_{L^2}^2+\|\langle x\rangle^ \beta\na\vv w\|_{L^2}^2\bigr)\\
&\qquad
+\int_0^T\bigl(\|\langle x\rangle^\gamma\na \vv u\|_{L^2}^2+\|\langle x\rangle^ \beta\na \vv w\|_{L^2}^2+\|\langle x\rangle^ \beta\na^2 \vv w\|_{L^2}^2\bigr)dt\\
&\leq C_0^we^{C\cE_{0,\!T}}\cdot e^{CT(1+\|\vv u_0\|_{L^2}^2)}=C_0^we^{C\cE_{0,\!T}}\cdot e^{C_0T},
\end{aligned}\eeq 
where we used the notation $C_0=C(1+\|\vv u_0\|_{L^2}^2)$ for some $C\geq 1$ in the last equality.

Hence, using \eqref{eq:div-curl 2} and \eqref{eq:div-curl 3}, we derive the desired estimate \eqref{eq:propagation of weighted energy} from \eqref{eq:e18b} and $\beta\in[\gamma,\gamma+1]$. This completes the proof of the theorem.
\end{proof}
\begin{remark}\label{rmk:exponential facor}
The exponential constant $e^{C_0T}$ in \eqref{eq:propagation of weighted energy} originates from the lowest-order weighted estimate for $\vv u$ in \eqref{eq:e10}. To illustrate the key difficulty, we simplify the estimate \eqref{eq:e10} schematically as
\beno\begin{aligned}
&\f12\f{d}{dt}\|\langle x\rangle^\gamma\vv u\|_{L^2}^2
+\|\langle x\rangle^\gamma\na \vv u\|_{L^2}^2
\lesssim\|\langle x\rangle^{\gamma-1}\vv u\|_{L^2}^2
+\|\vv u\|_{L^2}\|\langle x\rangle^\gamma\vv u\|_{L^2}^2.
\end{aligned}\eeno
According to the classical theory for the incompressible Navier-Stokes equations \eqref{eq:INS} (see \cite{Schonbek, Wiegner}),  if  $\vv u_0\in L^1(\R^3)\cap L^2(\R^3)$, one has
\beno
\|\vv u\|_{L^2}\leq \wt{C}_0 (1+t)^{-\f34},
\eeno
where the constant $\wt{C}_0$  depends on $\|\vv u_0\|_{L^2\cap L^1}$, and may change from line to line. This decay rate is known to be optimal for \eqref{eq:INS} among all divergence-free vector $\vv u_0\in L^1(\R^3)\cap L^2(\R^3)$. As a result, 
\beno 
\f{d}{dt}\|\langle x\rangle^\gamma\vv u\|_{L^2}^2
+\|\langle x\rangle^\gamma\na \vv u\|_{L^2}^2
\leq C\|\langle x\rangle^{\gamma-1}\vv u\|_{L^2}^2
+\wt{C}_0(1+t)^{-\f34}\|\langle x\rangle^\gamma\vv u\|_{L^2}^2.
\eeno
Applying Gronwall's inequality gives rise to
\beq\label{eq:e10b}\begin{aligned}
&\quad\sup_{0\leq t\leq T}\|\langle x\rangle^\gamma\vv u\|_{L^2}^2+\int_0^T\|\langle x\rangle^\gamma\na \vv u\|_{L^2}^2dt\\
&
\leq C\exp\Bigl(\wt{C}_0\int_0^T(1+t)^{-\f34}dt\Bigr)\cdot\Bigl(\|\langle x\rangle^\gamma\vv u_0\|_{L^2}^2+T\sup_{0\leq t\leq T}\|\langle x\rangle^{\gamma-1}\vv u\|_{L^2}^2\Bigr)\\
&\leq Ce^{\wt{C}_0T^{\f14}}(1+T)\cdot\Bigl(\|\langle x\rangle^\gamma\vv u_0\|_{L^2}^2+\sup_{0\leq t\leq T}\|\langle x\rangle^{\gamma-1}\vv u\|_{L^2}^2\Bigr).
\end{aligned}\eeq
We note that the proof of Theorem~\ref{thm:t1} only requires $\gamma\in[0,\f52)$. In view of the above estimate, one may apply the same argument with  $\gamma$ replaced by $\gamma-1$, and then by $\gamma-2$,  to reduce the term $\|\langle x\rangle^{\gamma-1}\vv u\|_{L^2}^2$ on the RHS of \eqref{eq:e10b} to $\|\langle x\rangle^{\gamma-2}\vv u\|_{L^2}^2$, and ultimately to the unweighted norm $\|\vv u\|_{L^2}^2$ for $\gamma\in[0,\f52)$.  Hence, the RHS in \eqref{eq:e10b} is bounded by 
$Ce^{\wt{C}_0T^{\f14}}(1+T)\cdot\Bigl(\|\langle x\rangle^\gamma\vv u_0\|_{L^2}^2+\sup_{0\leq t\leq T}\|\vv u\|_{L^2}^2\Bigr)$, which together with the energy identity \eqref{eq:identity} shows that it is further bounded by $C_0^we^{\wt{C}_0T^{\f14}}$ after absorbing constants.

The estimates in Theorem~\ref{thm:t1} are stated with the simpler uniform exponential factor $e^{C_0T}$ for notational simplicity. The Gronwall argument sketched above shows that one may replace this factor by $C_0^we^{C\cE_{0,\!T}}\cdot e^{\wt{C}_0(1+T)^{1/4}}$ under the optimal decay $t^{-3/4}$, and further improvements are possible under additional decay assumptions on the initial data. Since the present work does not aim to optimize the time dependence, we retain the uniform exponential bound throughout the main proof.
\end{remark}

\section{Large-box limit for incompressible Navier--Stokes}\label{sec:largebox}
In this section, we establish the quantitative large-box approximation for the Cauchy
problem \eqref{eq:INS}, as stated in Theorem~\ref{thm:t2}. 

\subsection{The approximate solutions supported on a box}
With the cut-off function $\varphi_L$ defined in \eqref{eq:cut-off}, we define the approximate solutions by
\beno 
\vv u^L:=\varphi_L\vv u,\quad\vv w^L:=\varphi_L\vv w.
\eeno
With these definitions, we obtain the following lemma.

\begin{lemma}\label{lem:L1}
Under the assumptions of Theorem \ref{thm:t2},  we have
\beq\label{eq:the first app 1}
\left\{\begin{aligned}
&\p_t\vv w^L+\vv u^L\cdot\na\vv w^L-\Delta\vv w^L=\vv w^L\cdot\na\vv u^L+\vv f_L,\quad t\in(0,T],\,\, x\in\R^3,\\
&-\Delta\vv u^L=\curl\vv w^L+\vv\r_L,\\
&\int_{Q_{2L}}\vv u^Ldx=\int_{\R^3}\vv u_0dx+\vv R_L,
\end{aligned}\right.
\eeq 
where $\vv f_L$ and $\vv\r_L$ satisfy
\beq\label{eq:app 1}
\text{supp}\,\vv f_L,\, \text{supp}\,\vv\r_L\subset Q_{2L},\quad\text{and}\quad\int_{Q_{2L}}\vv\r_L(t,x)dx=\int_{\R^3}\vv\r_L(t,x)dx=0,\quad\forall t\in[0,T].
\eeq
Moreover, there hold
\beq\label{eq:app 2}\begin{aligned}
&\sup_{0\leq t\leq T}\|\vv f_L\|_{L^2}\leq C_0^we^{C\cE_{0,\!T}}\cdot e^{C_0T}L^{-(\beta+1)},\quad\sup_{0\leq t\leq T}\|\vv\r_L\|_{H^1}\leq C_0^we^{C\cE_{0,\!T}}\cdot e^{C_0T}L^{-(\beta+1)},\\
&\sup_{0\leq t\leq T}|\vv R_L|\leq C_0^we^{C\cE_{0,\!T}}\cdot e^{C_0T}L^{-(\gamma-\f32)}.
\end{aligned}\eeq

\end{lemma}
\begin{proof} We divide the proof into two steps.

{\bf Step 1. Derivation of \eqref{eq:the first app 1}.}
Thanks to \eqref{eq:vorticity}, we get
\beq\label{eq:app 3}
\p_t\vv w^L+\vv u^L\cdot\na\vv w^L-\Delta\vv w^L=\vv w^L\cdot\na\vv u^L+\vv f_L,
\eeq
where 
\beq\label{eq:app 4}
\vv f_L:=\vv u^L\cdot\na[(\varphi_L-1)\vv w]+\varphi_L\Delta\vv w-\Delta(\varphi_L\vv w)+\vv w^L\cdot\na[(1-\varphi_L)\vv u].
\eeq
This establishes the first equality in \eqref{eq:the first app 1} and shows that $\text{supp}\,\vv f_L\subset Q_{2L}$.

A direct calculation yields 
\beno\begin{aligned}
-\Delta\vv u^L&=\curl\curl(\varphi_L\vv u)-\na\dive(\varphi_L\vv u)\\
&=\curl\bigl(\varphi_L\curl\vv u+\na\varphi_L\times\vv u\bigr)-\na\bigl(\varphi_L\dive\vv u+\vv u\cdot\na\varphi_L\bigr),
\end{aligned}\eeno
which along with $\dive\vv u=0$ and $\vv w=\curl\vv u$ implies
\beq\label{eq:app 5}
-\Delta\vv u^L=\curl\vv w^L+\vv\r_L,
\eeq
where
\beq\label{eq:app 5a}
\vv\r_L:=\curl(\na\varphi_L\times\vv u)-\na(\vv u\cdot\na\varphi_L).
\eeq
This verifies the second equality in \eqref{eq:the first app 1}. It is easy to check that $\text{supp}\,\vv\r_L\subset Q_{2L}$ and
that  \eqref{eq:app 1} holds.

For the last equality of \eqref{eq:the first app 1}, we first have
\beno 
\int_{Q_{2L}}\vv u^L(t,x)dx=\int_{\R^3}\vv u(t,x)dx
+\int_{\R^3}\bigl(\varphi_L(x)-1\bigr)\vv u(t,x)dx.
\eeno
By virtue of \eqref{eq:INS}, we have
\beno
\f{d}{dt}\int_{\R^3}\vv udx=\int_{\R^3}\bigl(\p_t\vv u+\vv u\cdot\na\vv u\bigr)dx=\int_{\R^3}\bigl(\Delta\vv u-\na p\bigr)dx=0,
\eeno
which implies
\beno 
\int_{\R^3}\vv udx=\int_{\R^3}\vv u_0dx,\quad\forall\,0\leq t\leq T.
\eeno
Consequently, we obtain
\beq\label{eq:app 6}
\int_{Q_{2L}}\vv u^Ldx=\int_{\R^3}\vv u_0dx+\vv R_L,
\eeq
where
\beno 
\vv R_L:=\int_{\R^3}\bigl(\varphi_L-1\bigr)\vv udx.
\eeno
This is the last equality of \eqref{eq:the first app 1}.

\medskip

{\bf Step 2. Verification of \eqref{eq:app 2}. } We estimate $\vv f_L$, $\vv\r_L$ and $\vv R_L$ one by one.

{\it Step 2.1. Estimate for $\vv f_L$.}
For the first term of $\vv f_L$, since
\beno
\vv u^L\cdot\na[(\varphi_L-1)\vv w]
=\varphi_L\vv u\cdot\na[(\varphi_L-1)\vv w]
=\varphi_L(\varphi_L-1)\vv u\cdot\na\vv w+\varphi_L(\vv u\cdot\na\varphi_L)\vv w,
\eeno
we obtain
\beq\label{eq:app 7}\begin{aligned}
\|\vv u^L\cdot\na[(\varphi_L-1)\vv w]\|_{L^2}
&\lesssim\|(\varphi_L-1)\langle x\rangle^{-(\gamma+\beta)}\|_{L^\infty}
\|\langle x\rangle^{\gamma} \vv u\|_{L^\infty}\|\langle x\rangle^\beta\na\vv w\|_{L^2}\\
&\qquad
+\|\na\varphi_L\langle x\rangle^{-(\gamma+\beta)}\|_{L^\infty}
  \|\langle x\rangle^\gamma \vv u\|_{L^\infty}\|\langle x\rangle^\beta\vv w\|_{L^2}\\
&\overset{L\geq 1}{\lesssim}L^{-(\gamma+\beta)}\|\langle x\rangle^\gamma \vv u\|_{H^2}\bigl(\|\langle x\rangle^\beta\na\vv w\|_{L^2}+\|\langle x\rangle^\beta\vv w\|_{L^2}\bigr),
\end{aligned}\eeq
where we used the facts that  $\text{supp}(\varphi_L-1)\cup\text{supp}(\na\varphi_L)\subset\overline{\R^3\setminus Q_L}$ in the last inequality.
A similar argument applied to the last term of $\vv f_L$ gives rise to
\beq\label{eq:app 8}\begin{aligned} 
\|\vv w^L\cdot\na[(1-\varphi_L)\vv u]\|_{L^2}
&\lesssim L^{-(\gamma+\beta+1)}\|\langle x\rangle^\gamma \vv u\|_{L^\infty}\|\langle x\rangle^\beta\vv w\|_{L^2}+L^{-(\gamma+\beta)}\|\langle x\rangle^\gamma\na\vv u\|_{L^3}\|\langle x\rangle^\beta\vv w\|_{L^6}\\
&\lesssim L^{-(\gamma+\beta)}\|\langle x\rangle^\gamma \vv u\|_{H^2}\bigl(\|\langle x\rangle^\beta\na\vv w\|_{L^2}+\|\langle x\rangle^\beta\vv w\|_{L^2}\bigr).
\end{aligned}\eeq

For the remaining terms of $\vv f_L$, since
\beno
\varphi_L\Delta\vv w-\Delta(\varphi_L\vv w)=-\Delta\varphi_L\vv w-2\na\varphi_L\cdot\na\vv w,
\eeno
we have
\beno
\|\varphi_L\Delta\vv w-\Delta(\varphi_L\vv w)\|_{L^2}\lesssim L^{-(\beta+1)}\bigl(\|\langle x\rangle^\beta\na\vv w\|_{L^2}+\|\langle x\rangle^\beta\vv w\|_{L^2}\bigr),
\eeno
which, together with \eqref{eq:app 7}, \eqref{eq:app 8}, and the facts that $\beta\in[\gamma,\gamma+1]$ and $\gamma\in(\f32,\f52)$, implies
\beq\label{eq:app 9}
\|\vv f_L\|_{L^2}\lesssim L^{-(\beta+1)}\|\langle x\rangle^\gamma \vv u\|_{H^2}
  \bigl(\|\langle x\rangle^\beta\na\vv w\|_{L^2}+\|\langle x\rangle^\beta\vv w\|_{L^2}\bigr).
\eeq

Using \eqref{eq:propagation of weighted energy}, we then deduce from \eqref{eq:app 9} that
\beq\label{eq:app 10}
\sup_{0\leq t\leq T}\|\vv f_L\|_{L^2}\leq  C_0^we^{C\cE_{0,\!T}}\cdot e^{C_0T}L^{-(\beta+1)}.
\eeq
This is exactly the first inequality of \eqref{eq:app 2}.

{\it Step 2.2. Estimate for $\vv\r_L$.} Due to the expression of $\vv\r_L$, $\beta\in[\gamma,\gamma+1]$ and \eqref{eq:propagation of weighted energy}, we have
\beno\begin{aligned} 
\|\vv\r_L\|_{H^1}\leq CL^{-(\beta+1)}\bigl(\|\langle x\rangle^\gamma\vv u\|_{L^2}+\|\langle x\rangle^\beta\na \vv u\|_{L^2}+\|\langle x\rangle^\beta\na^2 \vv u\|_{L^2}\bigr)\leq  C_0^we^{C\cE_{0,\!T}}\cdot e^{C_0T} L^{-(\beta+1)},
\end{aligned}\eeno
which establishes the second inequality of \eqref{eq:app 2}.

{\it Step 2.3. Estimate for $\vv R_L$.} By H\"older's inequality, we have
\beno 
|\vv R_L|\leq\|(\varphi_L-1\bigr)\langle x\rangle^{-\gamma}\|_{L^2}\|\langle x\rangle^\gamma\vv u\|_{L^2}.
\eeno
Since $\gamma>\f32$, we have
\beno 
\|(\varphi_L-1\bigr)\langle x\rangle^{-\gamma}\|_{L^2}^2\lesssim\int_L^{+\infty}(1+r^2)^{-\gamma}r^2dr\lesssim L^{-2(\gamma-\f32)}.
\eeno
Then using \eqref{eq:propagation of weighted energy}, we obtain 
\beno 
|\vv R_L|\leq C L^{-(\gamma-\f32)}\|\langle x\rangle^\gamma\vv u\|_{L^2}\leq  C_0^we^{C\cE_{0,\!T}}\cdot e^{C_0T}L^{-(\gamma-\f32)}.
\eeno
This gives rise to the third part of \eqref{eq:app 2}. Thus, the lemma is proved.
\end{proof}
\begin{remark}
By this lemma, for sufficiently large $L$, the error terms $\vv f_L$, $\vv\r_L$ and $\vv R_L$ in the RHS of \eqref{eq:the first app 1} are sufficiently small. Neglecting these terms, we thus derive an asymptotic model for \eqref{eq:INS} and \eqref{eq:vorticity} that is consistent with the original equations. The obtained asymptotic model is supported in $Q_{2L}$.
\end{remark}

\subsection{The proof of Theorem \ref{thm:t2}}  With Lemma \ref{lem:L1}, we are now in a position to prove Theorem \ref{thm:t2}.
\begin{proof}[Proof of Theorem \ref{thm:t2}] We divide the proof into several steps.

{\bf Step 1. Reduction of the problem.} To establish the existence and uniqueness of a solution to \eqref{eq:INS on Q 2L}, we define
\beno 
\vv w_e:=\vv w^L-\vv w_p,\quad\vv u_e:=\vv u^L-\vv u_p.
\eeno
Solving \eqref{eq:INS on Q 2L} is then reduced to solving the following system for $\vv w_e$:
\beq\label{eq:error eq 1}
\left\{\begin{aligned}
&\p_t\vv w_e-\Delta\vv w_e=\vv f_e+\vv f_L,\quad t\in(0,T],\,\, x\in Q_{2L},\\
&\vv w_e|_{t=0}=
(\curl\vv u_0 )\varphi_L-\curl(\vv u_0\varphi_L)=-\na\varphi_L\times\vv u_0,
\end{aligned}\right.
\eeq 
and 
\beq\label{eq:error eq 2}
-\Delta\vv u_e=\curl\vv w_e+\vv\r_L,\quad\int_{Q_{2L}}\vv u_e\,dx=\vv R_L,
\eeq
where $\vv f_L$, $\vv\r_L$ and $\vv R_L$ are defined in \eqref{eq:the first app 1} and 
\[
\vv f_e:=-\vv u^L\cdot\na\vv w_e
-\vv u_e\cdot\na(\vv w^L-\vv w_e)+\vv w^L\cdot\na\vv u_e+\vv w_e\cdot\na(\vv u^L-\vv u_e).
\]

Since $\text{supp}\,\vv w^L,\, \text{supp}\,\vv u^L\subset Q_{2L}$ and Lemma \ref{lem:L1} implies $\int_{Q_{2L}}\vv\r_L(t,x)\,dx=0$, \eqref{eq:error eq 1} and \eqref{eq:error eq 2} can be regarded as a problem on the periodic domain $Q_{2L}$ with periodic boundary conditions. Throughout the proof, $\|\cdot\|_{L^p}$ and $\|\cdot\|_{H^k}$ denote $\|\cdot\|_{L^p(Q_{2L})}$ and $\|\cdot\|_{H^k(Q_{2L})}$ respectively, with the domain being clear from context.

{\bf Step 2. The {\it a priori} estimate for $\vv u_e$.} 
Recall that $\{e^{i\vv k\cdot\f{\pi x}{2L}}\}_{\vv k\in\Z^3}$ forms a complete orthogonal basis of $L^2(Q_{2L})$ and we shall use the notation $f^{(\vv k)}$ to denote the Fourier coefficient for the periodic function $f$ on $Q_{2L}$. 

By virtue of Lemma \ref{lem:Fourier}, we derive from \eqref{eq:error eq 2} that
\beno 
\Bigl|\f{\vv k\pi}{2L}\Bigr|^2\vv u_e^{(\vv k)}=\f{i\vv k\pi}{2L}\times\vv w_e^{(\vv k)}+\vv\r_L^{(\vv k)},
\eeno 
which implies
\beq\label{eq:app 11} 
\vv u_e^{(\vv k)}=\Bigl|\f{\vv k\pi}{2L}\Bigr|^{-2}\f{i\vv k\pi}{2L}\times\vv w_e^{(\vv k)}+\Bigl|\f{\vv k\pi}{2L}\Bigr|^{-2}\vv\r_L^{(\vv k)},\quad\forall\,\vv k\neq\vv 0.
\eeq

By the expression of $\vv\r_L$ in \eqref{eq:app 5a}, we have
\beno 
\vv\r_L^{(\vv k)}:=\f{i\vv k\pi}{2L}\times(\na\varphi_L\times\vv u)^{(\vv k)}-\f{i\vv k\pi}{2L}(\vv u\cdot\na\varphi_L)^{(\vv k)},
\eeno
which along with \eqref{eq:app 11} implies
\beq\label{eq:app 11a}
|\vv u_e^{(\vv k)}|\leq\Bigl|\f{\vv k\pi}{2L}\Bigr|^{-1}\Bigl(\bigl|\vv w_e^{(\vv k)}\bigr|+\bigl|(\na\varphi_L\times\vv u)^{(\vv k)}\bigr|+\bigl|(\vv u\cdot\na\varphi_L)^{(\vv k)}\bigr|\Bigr),\quad\forall\,\vv k\neq\vv 0.
\eeq
Consequently, we get
\beno\begin{aligned}
\sum_{\vv k\neq\vv 0}|\vv u_e^{(\vv k)}|^2&\leq L^2\sum_{\vv k\neq\vv 0}|\vv k|^{-2}\Bigl(\bigl|\vv w_e^{(\vv k)}\bigr|^2+\bigl|(\na\varphi_L\times\vv u)^{(\vv k)}\bigr|^2+\bigl|(\vv u\cdot\na\varphi_L)^{(\vv k)}\bigr|^2\Bigr)\\
&\leq L^2\sum_{\vv k\neq\vv 0}\Bigl(\bigl|\vv w_e^{(\vv k)}\bigr|^2+\bigl|(\na\varphi_L\times\vv u)^{(\vv k)}\bigr|^2+\bigl|(\vv u\cdot\na\varphi_L)^{(\vv k)}\bigr|^2\Bigr),
\end{aligned}\eeno
which along with  \eqref{eq:Fourier norm} and \eqref{eq:propagation of weighted energy} implies
\beq\label{eq:app 12}\begin{aligned}
&\f{1}{(4L)^3}\sum_{\vv k\neq\vv 0}|\vv u_e^{(\vv k)}|^2
\leq L^2\bigl(\|\vv w_e\|_{L^2}^2+\|\na\varphi_L\times\vv u\|_{L^2}^2+\|\vv u\cdot\na\varphi_L\|_{L^2}^2\bigr)\\ 
&\quad\leq C L^2\|\vv w_e\|_{L^2}^2+CL^{-2\gamma}\|\langle x\rangle^\gamma\vv u\|_{L^2(\R^3)}^2\leq C L^2\|\vv w_e\|_{L^2}^2+C_0^we^{C\cE_{0,\!T}}\cdot e^{C_0T}L^{-2\gamma}.
\end{aligned}\eeq

For $\vv k=\vv 0$, by  the definition and  the second equality of \eqref{eq:error eq 2}, we have
\beno 
\vv u_e^{(\vv 0)}=\int_{Q_{2L}}\vv u_e\cdot 1dx=\vv R_L,
\eeno
which along with the last inequality in \eqref{eq:app 2} gives rise to
\beno
|\vv u_e^{(\vv 0)}|\leq  C_0^we^{C\cE_{0,\!T}}\cdot e^{C_0T} L^{-(\gamma-\f32)}.
\eeno
Using this estimate and \eqref{eq:app 12}, we derive 
\beq\label{eq:app 13}
\|\vv u_e\|_{L^2}^2=\f{1}{(4L)^3}\sum_{\vv k\in\Z^3}|\vv u_e^{(\vv k)}|^2\leq CL^2\|\vv w_e\|_{L^2}^2+C_0^we^{C\cE_{0,\!T}}\cdot e^{C_0T}L^{-2\gamma}.
\eeq

Similarly, by Lemma \ref{lem:Fourier} and \eqref{eq:app 11a}, we get
\beno\begin{aligned} 
\|\na\vv u_e\|_{L^2}^2&\lesssim\f{1}{(4L)^3}\sum_{\vv k\in\Z^3}\Bigl|\f{\vv k\pi}{2L}\Bigr|^2\cdot|\vv u_e^{(\vv k)}|^2\\ 
&\lesssim\f{1}{(4L)^3}\sum_{\vv k\neq\vv 0}\Bigl(\bigl|\vv w_e^{(\vv k)}\bigr|^2+\bigl|(\na\varphi_L\times\vv u)^{(\vv k)}\bigr|^2+\bigl|(\vv u\cdot\na\varphi_L)^{(\vv k)}\bigr|^2\Bigr),
\end{aligned}\eeno
which implies
\beq\label{eq:app 14}
\|\na\vv u_e\|_{L^2}^2\leq C\|\vv w_e\|_{L^2}^2+C_0^we^{C\cE_{0,\!T}}\cdot e^{C_0T}L^{-2(\gamma+1)}.
\eeq
Moreover, there also holds
\beq\label{eq:app 15}
\|\na^2\vv u_e\|_{L^2}^2\leq C\|\na\vv w_e\|_{L^2}^2+C_0^we^{C\cE_{0,\!T}}\cdot e^{C_0T}L^{-2(\gamma+1)}.
\eeq

Combining \eqref{eq:app 13}, \eqref{eq:app 14} and \eqref{eq:app 15}, we deduce that 
\beq\label{eq:app 16}\begin{aligned}
&L^{-1}\|\vv u_e\|_{L^2}+\|\na\vv u_e\|_{L^2}\leq C\|\vv w_e\|_{L^2}+C_0^we^{C\cE_{0,\!T}}\cdot e^{C_0T}L^{-(\gamma+1)},\\
&\|\na^2\vv u_e\|_{L^2}\leq C\|\na\vv w_e\|_{L^2}+C_0^we^{C\cE_{0,\!T}}\cdot e^{C_0T}L^{-(\gamma+1)}.
\end{aligned}\eeq

{\bf Step 3. The {\it a priori} estimate for $\vv w_e$.} 

{\it Step 3.1. Estimate for $\vv w_e$.} Taking the $L^2(Q_{2L})$-inner of \eqref{eq:error eq 1} with $\vv w_e$ leads to
\beq\label{eq:app 17}
\f12\f{d}{dt}\|\vv w_e\|_{L^2}^2+\|\na\vv w_e\|_{L^2}^2=\bigl(\vv f_e+\vv f_L\,|\,\vv w_e\bigr)\leq\|\vv w_e\|_{L^2}^2+\f12\bigl(\|\vv f_e\|_{L^2}^2+\|\vv f_L\|_{L^2}^2\bigr).
\eeq

Taking the $L^2(Q_{2L})$-inner of \eqref{eq:error eq 1} with $-\Delta\vv w_e$ and integrating by parts yields 
\beno\begin{aligned}
\f12\f{d}{dt}\|\na\vv w_e\|_{L^2}^2+\|\na^2\vv w_e\|_{L^2}^2&=-\bigl(\vv f_e+\vv f_L\,|\,\Delta\vv w_e\bigr)\\
&\leq\f12\|\Delta\vv w_e\|_{L^2}^2+\f12\bigl(\|\vv f_e\|_{L^2}^2+\|\vv f_L\|_{L^2}^2\bigr),
\end{aligned}\eeno 
which implies
\beq\label{eq:app 18}
\f12\f{d}{dt}\|\na\vv w_e\|_{L^2}^2+\f12\|\na^2\vv w_e\|_{L^2}^2\leq\f12\bigl(\|\vv f_e\|_{L^2}^2+\|\vv f_L\|_{L^2}^2\bigr).
\eeq

Thanks to \eqref{eq:app 17} and \eqref{eq:app 18}, we obtain
\beq\label{eq:app 19}
\f{d}{dt}\|\vv w_e\|_{H^1}^2+\|\na\vv w_e\|_{H^1}^2\leq2\|\vv w_e\|_{H^1}^2+2\|\vv f_e\|_{L^2}^2+2\|\vv f_L\|_{L^2}^2.
\eeq

{\it Step 3.2. The bound of $\|\vv f_e\|_{L^2}$.} By H\"older's inequality, we have
\beq\label{eq:app 20}\begin{aligned}
\|\vv f_e\|_{L^2}&\leq\|\vv u^L\|_{L^\infty}
\|\na\vv w_e\|_{L^2}+\|\vv u_e\|_{L^\infty}\bigl(\|\na\vv w^L\|_{L^2}+\|\na\vv w_e\|_{L^2}\bigr)\\ 
&\qquad+\|\vv w^L\|_{L^3}\|\na\vv u_e\|_{L^6}+\|\vv w_e\|_{L^6}\bigl(\|\na\vv u^L\|_{L^3}+\|\na\vv u_e\|_{L^3}\bigr).
\end{aligned}\eeq

By virtue of \eqref{eq:sobolev}, \eqref{eq:sobolev in linfty} and $L\geq 1$, we have
\beno\begin{aligned}
&\|\vv u_e\|_{L^\infty}\lesssim L^{-\f32}\|\vv u_e\|_{L^2}+\|\na\vv u_e\|_{H^1},\quad\|\na\vv u_e\|_{L^6}\lesssim\|\na\vv u_e\|_{H^1},\\ 
&\|\na\vv u_e\|_{L^3}\leq\|\na\vv u_e\|_{L^2}^{\f12}\|\na\vv u_e\|_{L^6}^{\f12}\lesssim\|\na\vv u_e\|_{H^1},\quad \|\vv w_e\|_{L^6}\lesssim \|\vv w_e\|_{H^1},
\end{aligned}\eeno
from which and \eqref{eq:app 20}, we derive that
\beq\label{eq:app 21}\begin{aligned}
\|\vv f_e\|_{L^2}&\lesssim\bigl(\|\vv u^L\|_{L^\infty}+\|\na\vv u^L\|_{L^3}\bigr)\|\vv w_e\|_{H^1}\\
&\qquad+\bigl(\|\vv w^L\|_{L^3}+\|\na\vv w^L\|_{L^2}+\|\vv w_e\|_{H^1}\bigr)\bigl(L^{-\f32}\|\vv u_e\|_{L^2}+\|\na\vv u_e\|_{H^1}\bigr).
\end{aligned}\eeq

Since $\vv u_L=\varphi_L\vv u$ and $\vv w_L=\varphi_L\vv w$, we have
\beno\begin{aligned}
&\|\vv u^L\|_{L^\infty(Q_{2L})}\leq\|\vv u\|_{L^\infty(\R^3)}\lesssim\|\na\vv u\|_{H^1(\R^3)}\lesssim\|\vv u\|_{H^2(\R^3)},
\\
&\|\na\vv u^L\|_{L^3(Q_{2L})}\lesssim L^{-1}\|\vv u\|_{L^3(\R^3)}+\|\na\vv u\|_{L^3(\R^3)}\lesssim \|\vv u\|_{H^2(\R^3)},\\
&\|\vv w^L\|_{L^3(Q_{2L})}\lesssim\|\vv w\|_{H^1(\R^3)}\lesssim \|\vv u\|_{H^2(\R^3)},\quad\|\na\vv w^L\|_{L^2(Q_{2L})}\lesssim\|\vv w\|_{H^1(\R^3)}\lesssim \|\vv u\|_{H^2(\R^3)}.
\end{aligned}\eeno
Combining this with \eqref{eq:app 16} and the assumption \eqref{eq:ansatz 1}, we deduce from \eqref{eq:app 21} that
\beno\begin{aligned}
\|\vv f_e\|_{L^2}&\leq \bigl(C\|\vv w_e\|_{H^1}+C_0^we^{C\cE_{0,\!T}}\cdot e^{C_0T}L^{-(\gamma+1)}\bigr)\bigl(\|\vv u\|_{H^2}+\|\vv w_e\|_{H^1}\bigr),
\end{aligned}\eeno
which implies
\beq\label{eq:app 23}\begin{aligned}
\|\vv f_e\|_{L^2}^2&\leq C_0^we^{C\cE_{0,\!T}}\cdot e^{C_0T}L^{-2(\gamma+1)}\|\vv w_e\|_{H^1}^2+C\|\vv u\|_{H^2}^2\|\vv w_e\|_{H^1}^2\\
&\qquad+C\|\vv w_e\|_{H^1}^4+C_0^we^{C\cE_{0,\!T}}\cdot e^{C_0T}L^{-2(\gamma+1)}.
\end{aligned}\eeq
The last term of \eqref{eq:app 23} arises from the term $C_0^we^{C\cE_{0,\!T}}\cdot e^{C_0T}L^{-2(\gamma+1)}\|\vv u\|_{H^2}^2$, which is estimated by using \eqref{eq:ansatz 1} and $e^{C\cE_{0,\!T}}\cE_{0,\!T}\lesssim e^{C\cE_{0,\!T}}$. 

{\it Step 3.3. The  a priori estimate for $\vv w_e$. } By taking $L\geq C_{01}^we^{C_1\cE_{0,\!T}}\cdot e^{C_{01}T}$ sufficiently large so that the first term on the RHS of \eqref{eq:app 23} is bounded by  $\|\vv w_e\|_{H^1}^2$, and using \eqref{eq:app 23} together with the first inequality in \eqref{eq:app 2}, we  deduce from \eqref{eq:app 19} that
\beno
\f{d}{dt}\|\vv w_e\|_{H^1}^2+\f12\|\na\vv w_e\|_{H^1}^2\leq B(t)\|\vv w_e\|_{H^1}^2+C_0^we^{C\cE_{0,\!T}}\cdot  e^{C_0T}L^{-2(\gamma+1)},
\eeno
where 
\beno 
B(t):=3+C\|\vv u\|_{H^2(\R^3)}^2+C\|\vv w_e\|_{H^1}^2.
\eeno
Applying Gronwall's inequality, we arrive at
\beq\label{eq:app 23a}\begin{aligned}
\|\vv w_e\|_{H^1}^2+\int_0^t\|\na\vv w_e\|_{H^1}^2dt
&\leq\exp\Bigl(\int_0^tB(\tau)d\tau\Bigr)\cdot\Bigl(\|\vv w_e|_{t=0}\|_{H^1}^2+C_0^we^{C\cE_{0,\!T}}\cdot  e^{C_0T}L^{-2(\gamma+1)}\Bigr).
\end{aligned}\eeq

Since $\vv w_e|_{t=0}=-\na\varphi_L\times\vv u_0$, using \eqref{eq:ansatz 2}, we have 
\beq\label{eq:app 23b}\begin{aligned} 
\|\vv w_e|_{t=0}\|_{H^1}
&\leq
\|\langle x\rangle^{-\gamma}\na\varphi_L\|_{L^\infty}
\bigl(
\|\langle x\rangle^{\gamma}\vv u_0\|_{L^2}
+\|\langle x\rangle^{\gamma}\na\vv u_0\|_{L^2}
\bigr) \\
&\quad
+\|\langle x\rangle^{-\gamma}\na^2\varphi_L\|_{L^\infty}
\|\langle x\rangle^{\gamma}\vv u_0\|_{L^2} \\
&\leq C_0^w L^{-(\gamma+1)}.
\end{aligned}\eeq
Here we used the estimate
\beno 
\|\langle x\rangle^\gamma \na\vv u_0\|_{L^2}
\leq 2\|\langle x\rangle^\gamma \vv w_0\|_{L^2}
+C\|\langle x\rangle^{\gamma-1}\vv u_0\|_{L^2}
\leq C_0^w,
\eeno
which follows from 
\(\dive\vv u_0=0\), \(\curl\vv u_0=\vv w_0\),
 the weighted div-curl estimate
\eqref{eq:div-curl}, \eqref{eq:ansatz 2} and the assumption \(\beta\ge\gamma\).

By virtue of \eqref{eq:ansatz 1} and \eqref{eq:identity}, we have
\begin{align*}
\int_0^tB(\tau)d\tau
&\leq 3T+CT\sup_{0\leq t\leq T}\|\vv u\|_{L^2(\R^3)}^2+C\int_0^T\|\na\vv u\|_{H^1(\R^3)}^2dt+CT\sup_{0\leq t\leq T}\|\vv w_e\|_{H^1}^2\\
&\leq 3T+CT\|\vv u_0\|_{L^2}^2+C\cE_{0,\!T}+CT\sup_{0\leq t\leq T}\|\vv w_e\|_{H^1}^2,
\end{align*}
which implies 
\beno 
\exp\Bigl(\int_0^TB(t)dt\Bigr)\leq e^{C\cE_{0,\!T}}\cdot e^{C_0T}\cdot\exp\Bigl(CT\sup_{0\leq t\leq T}\|\vv w_e\|_{H^1}^2\Bigr).
\eeno 

Combining this estimate with the fact that $t\leq T$ and \eqref{eq:app 23b}, we deduce from \eqref{eq:app 23a} that
\beq\label{eq:app 24}
\sup_{0\leq t\leq T}\|\vv w_e\|_{H^1}^2+\int_0^T\|\na\vv w_e\|_{H^1}^2dt
\leq C_{02}^we^{C_2\cE_{0,\!T}}\cdot  e^{C_{02}T}L^{-2(\gamma+1)}\cdot\exp\Bigl(C_3T\sup_{0\leq t\leq T}\|\vv w_e\|_{H^1}^2\Bigr).
\eeq

To close the estimate, we employ a standard continuity argument. We first assume that 
\beq\label{eq:app 24a} 
\sup_{0\leq t\leq T}\|\vv w_e\|_{H^1}^2+\int_0^T\|\na\vv w_e\|_{H^1}^2dt\leq4C_{02}^we^{C_2\cE_{0,\!T}}\cdot e^{C_{02}T}L^{-2(\gamma+1)}.
\eeq 
With this assumption, it follows from \eqref{eq:app 24} that 
\beno\begin{aligned}
&\sup_{0\leq t\leq T}\|\vv w_e\|_{H^1}^2+\int_0^T\|\na\vv w_e\|_{H^1}^2dt\\
&
\leq C_{02}^we^{C_2\cE_{0,\!T}}\cdot e^{C_{02}T}L^{-2(\gamma+1)}\cdot\exp\Bigl(4C_3C_{02}^we^{C_2\cE_{0,\!T}}\cdot Te^{C_{02}T}L^{-2(\gamma+1)}\Bigr).
\end{aligned}\eeno 
For each fixed $T>0$, we choose $L$ sufficiently large such that $4C_3C_{02}^we^{C_2\cE_{0,\!T}}\cdot Te^{C_{02}T}L^{-2(\gamma+1)}\leq \ln 2$, which implies that $\exp\Bigl(4C_3C_{02}^we^{C_2\cE_{0,\!T}}\cdot Te^{C_{02}T}L^{-2(\gamma+1)}\Bigr)\leq 2$. Consequently, there exist sufficiently large constants $c_{0}^w\geq 1$, $c_{0}\geq 1$ and $c>0$ such that 
\beno 
L^w_{0,T}:=c_{0}^we^{c\cE_{0,\!T}}\cdot e^{c_{0}T}\geq\max\left\{\Bigl(\f{4C_3C_{02}^we^{C_2\cE_{0,\!T}}\cdot Te^{C_{02}T}}{\ln 2}\Bigr)^{\f{1}{2(\gamma+1)}},\, C_{01}^we^{C_1\cE_{0,\!T}}\cdot e^{C_{01}T}\right\},
\eeno
and for all $L\geq L^w_{0,T}$, we have
\beq\label{eq:app 25}
\sup_{0\leq t\leq T}\|\vv w_e\|_{H^1}^2+\int_0^T\|\na\vv w_e\|_{H^1}^2dt\leq2C_{02}^we^{C_2\cE_{0,\!T}}\cdot e^{C_{02}T}L^{-2(\gamma+1)}.
\eeq 
This improves the initial ansatz \eqref{eq:app 24a} and thereby closes the continuity argument, yielding the error estimate \eqref{eq:app 25}.

{\bf Step 4. Solvability of \eqref{eq:INS on Q 2L} and error estimates.}
The {\it a priori} estimates for $\vv w_e$ and $\vv u_e$, together with standard methods for the semi-linear heat equation imply that \eqref{eq:error eq 1}-\eqref{eq:error eq 2} admits a unique solution $\vv w_e^L\in C([0,T];H^1(Q_{2L}))$ with $\na\vv w_e^L\in L^2([0,T];H^1(Q_{2L}))$, provided that $L\geq L_{0,T}^w=c_{0}^we^{c\cE_{0,\!T}}\cdot e^{c_{0}T}$. 
Consequently, \eqref{eq:INS on Q 2L} also admits a unique solution $\vv w_p\in C([0,T];H^1(Q_{2L}))$ satisfying $\na\vv w_p\in L^2([0,T];H^1(Q_{2L}))$. 

We now derive the error estimates for $\vv w-\vv w_p$. We first have
\beno 
\vv w-\vv w_p=(\vv w-\vv w^L)+(\vv w^L-\vv w_p)=(\vv w-\vv w^L)+\vv w_e.
\eeno

Since $\vv w-\vv w^L=\vv w(1-\varphi_L)$, we obtain for $ \beta\in[\gamma,\gamma+1]$, 
\beno\begin{aligned}
&\sup_{0\leq t\leq T}\|\vv w-\vv w^L\|_{H^1(\R^3)}^2+
\int_0^T\|\na(\vv w-\vv w^L)\|_{H^1(\R^3)}^2dt\\
&\leq CL^{-2 \beta}\cdot
\sum_{j=0}^1\Bigl(\sup_{0\leq t\leq T}\|\langle x\rangle^\beta\na^j\vv w\|_{L^2}^2+\int_0^T\|\langle x\rangle^\beta\na\na^j\vv w\|_{L^2}^2dt\Bigr)+CL^{-2(\beta+1)}T\sup_{0\leq t\leq T}\|\langle x\rangle^\beta\vv w\|_{L^2}^2\\
&\leq C_0^we^{C\cE_{0,\!T}}\cdot e^{C_0T}L^{-2 \beta}\bigl(1+TL^{-2}\bigr),
\end{aligned}\eeno 
where we used \eqref{eq:propagation of weighted energy} in the last inequality. Since $L\geq c_{0}^we^{c\cE_{0,\!T}}\cdot e^{c_{0}T}$, we have $TL^{-2}\leq 1$ for any $T>0$. Hence, we obtain
\beno 
\sup_{0\leq t\leq T}\|\vv w-\vv w^L\|_{H^1(\R^3)}^2+
\int_0^T\|\na(\vv w-\vv w^L)\|_{H^1(\R^3)}^2dt
\leq C_0^we^{C\cE_{0,\!T}}\cdot e^{C_0T}L^{-2 \beta}.
\eeno
This estimate together with \eqref{eq:app 25} yields the desired error estimate \eqref{eq:error estimate 1}.

Similarly, concerning the error estimate for $\vv u-\vv u_p$, we first have
\beno 
\|\vv u-\vv u^L\|_{L^2(\R^3)}^2=\|\vv u(1-\varphi_L)\|_{L^2(\R^3)}^2
\leq CL^{-2\gamma}\|\langle x\rangle^\gamma\vv u\|_{L^2(\R^3)}^2
\overset{\eqref{eq:propagation of weighted energy}}{\leq} C_0^we^{C\cE_{0,\!T}}\cdot e^{C_0T} L^{-2\gamma},
\eeno
which together with \eqref{eq:app 16} implies
\beno 
\|\vv u-\vv u_p\|_{L^2(Q_{2L})}^2\leq 2\|\vv u-\vv u^L\|_{L^2(\R^3)}^2+2\|\vv u_e\|_{L^2(Q_{2L})}^2\leq CL^2\|\vv w_e\|_{L^2}^2+C_0^we^{C\cE_{0,\!T}}\cdot e^{C_0T}L^{-2\gamma}.
\eeno
Using \eqref{eq:app 25}, we obtain
\beno
\sup_{0\leq t\leq T}\|\vv u-\vv u_p\|_{L^2(Q_{2L})}^2\leq C_0^we^{C\cE_{0,\!T}}\cdot e^{C_0T}L^{-2\gamma}.
\eeno
Similarly, we also get
\beno
\int_0^T\|\na(\vv u-\vv u_p)\|_{L^2(Q_{2L})}^2dt\leq C_0^we^{C\cE_{0,\!T}}\cdot e^{C_0T}L^{-2\gamma}.
\eeno
These two estimates establish the estimate \eqref{eq:error estimate 1a}.
The theorem is  proved.
\end{proof}

\section{Sharpness of the large-box convergence rates}\label{sec:sharpness}

This section is devoted to proving Theorem \ref{thm:optimal}, thereby showing that the large-box convergence rates stated in Theorem~\ref{thm:t2} are sharp. The proof relies on the construction of a family of specific vector fields in $\cX_{\gamma,\beta}$ which matches the lower bounds of the errors in the uniform sense. 

\begin{proof}[The proof of Theorems \ref{thm:optimal}] Thanks to Theorem~\ref{thm:t2} and \ref{thm:t1}, for fixed $T>0$, the upper bounds in \eqref{eq:error estimate 1} and \eqref{eq:error estimate 1a} are uniform for initial data with bounded weighted $\cX_{\gamma,\beta}$-norms. 
The proof is divided into four steps.

{\bf Step 1. Construction of the initial velocity fields.} For the cut-off function $\varphi$ in \eqref{eq:cut-off}, there exists $y_0\in Q_2\setminus(Q_1\cup\p Q_2)$ such that
\begin{equation}\label{eq:sharp-cutoff-point}
 a:=\varphi(y_0)\in(0,1).
\end{equation}

Choose a non-zero divergence-free field $U\in C_c^\infty(\R^3)$ with $\text{supp}\,U\subset B_1:=\{x\in\R^3\,|\, |x|<1\}$. Then  $\curl U\neq\vv 0$; otherwise, a compactly supported vector field satisfying both $\dive U=0$ and  $\curl U=\vv 0$ must vanish identically, contradicting the choice of $ U$. Let $\delta:=\beta-\gamma\in[0,1]$ and define
\beno
\ell_L=\left\{
\begin{aligned}
&L^\delta,\quad\text{if}\quad \delta\in[0,1),\\
&\e L,\quad\text{if}\quad\delta=1,
\end{aligned}
\right.
\eeno 
where $\e\in(0,1)$ is a sufficiently small number. 

We now define 
\beq\label{eq:sharp-function}
\vv v^L(x):=L^{-\gamma}\ell_L^{-3/2}
 U\left(\frac{x-Ly_0}{\ell_L}\right).
\eeq
Choosing $\e\leq\e_1$ sufficiently small when $\delta=1$, and then taking $L$ sufficiently large, we have
\beq\label{eq:sharp 1}
\text{supp}\,\vv v^L\subset Q_{2L}\setminus Q_L,\quad \dive\vv v^L=0,\quad \curl\vv v^L\neq\vv 0.
\eeq

With $\vv v^L$, we associate the periodic velocity field $\vv v^L_p$ obtained from \eqref{eq:INS on Q 2L}, namely
\beq\label{eq:sharp 2}
 -\Delta\vv v^L_p=\curl\curl(\varphi_L\vv v^L),
 \qquad
 \int_{Q_{2L}}\vv v^L_p\,dx=\int_{\R^3}\vv v^L\,dx.
\eeq
Since \eqref{eq:sharp 1} for $\vv v^L=(v^L_1,v^L_2,v^L_3)$ implies
\beno 
\int_{\R^3}v^L_j\,dx=\int_{\R^3}\dive(x_j\vv v^L)\,dx=0,\quad j=1,2,3,
\eeno
we derive from \eqref{eq:sharp 2} that
\beq\label{eq:sharp 3}
\int_{Q_{2L}}\vv v^L_p\,dx=\int_{\R^3}\vv v^L\,dx=0,\quad\text{and}\quad \vv v^L_p=\P_L^\circ (\varphi_L\vv v^L), 
\eeq 
where $\varphi_L(x)=\varphi\bigl(x/L\bigr)$ and $\P_L^\circ$ is the zero-mean Leray projection on the periodic box $Q_{2L}$ given by 
\beq\label{eq:sharp 4}
 (\P_L^\circ\vv f)^{(\vv k)}
 =\begin{cases}
 \displaystyle
 \left(I-\frac{\vv k\otimes\vv k}{|\vv k|^2}\right)\vv f^{(\vv k)},
 &\vv k\neq\vv 0,\\[1ex]
 \vv 0,&\vv k=\vv 0.
 \end{cases}
\eeq


{\bf Step 2. The uniform lower bounds.} This step aims to prove that there exist constants $c_*,\,C_*,\,L_*>0$ independent of $L$, such that for all $L\geq L_*$
\beq\label{eq:sharp 6}
\|\vv v^L\|_{\cX_{\gamma,\beta}}\leq C_*,
\eeq
\beq\label{eq:sharp 6a}
\|\vv v^L-\vv v_p^L\|_{L^2(Q_{2L})}\geq c_* L^{-\gamma},\quad \|\curl\vv v^L-\curl\vv v_p^L\|_{H^1(Q_{2L})}
 \geq c_* L^{-\beta}.
\eeq
Indeed, by the definition of $\vv v^L$, for each $m\in\Z_{\geq 0}$,  we have
\beq\label{eq:sharp 7}
 \|\nabla^m\vv v^L\|_{L^2}
 =L^{-\gamma}\ell_L^{-m}\|\nabla^mU\|_{L^2},
 \quad
 \|\nabla^m\curl\vv v^L\|_{L^2}
 =L^{-\gamma}\ell_L^{-m-1}
 \|\nabla^m\curl U\|_{L^2}.
\eeq
Since $\langle x\rangle\sim L$ on $\text{supp}\,\vv v^L$, there hold
\beno
\|\langle x\rangle^\gamma\vv v^L\|_{L^2}\leq C,
\quad  \|\langle x\rangle^\beta\curl\vv v^L\|_{L^2}
 \leq CL^{\beta-\gamma}/\ell_L\leq C_\e,
 \quad
 \|\langle x\rangle^\beta\nabla\curl\vv v^L\|_{L^2}
 \leq C L^{\beta-\gamma}/\ell_L^2\leq C_\e,
\eeno
which together with $L\geq 1$ and
\beno 
\|\vv v^L\|_{H^2}\leq C \|U\|_{H^2}\leq C,
\eeno
imply that there exists a constant $C_*>0$ independent of $L$ such that 
\beno
\|\vv v^L\|_{\cX_{\gamma,\beta}}\leq C_*.
\eeno
Here $C_*>0$ may depend on $\e$ when $\delta=1$. Since  $\e$ will be fixed at the end of the proof, we treat $C_*$ as a universal constant. 
This establishes \eqref{eq:sharp 6}.

To derive the lower bound estimates in \eqref{eq:sharp 6a},  we first introduce
\beno
 \theta_L:=\sup_{x\in\text{supp}\vv v^L}
 |\varphi_L(x)-a|=\sup_{x\in\text{supp}\vv v^L}
 |\varphi_L(x)-\varphi(y_0)|.
\eeno
For $x\in \text{supp}\,\vv v^L$, we have $|x-Ly_0|<\ell_L$ and hence
\beq\label{eq:sharp 8} 
\theta_L\leq\sup_{|y-y_0|<\ell_L/L}|\varphi(y)-\varphi(y_0)|
\leq
\begin{cases}
\displaystyle
C\ell_L/L=CL^{-(1-\delta)},&\text{if}\quad
\delta\in[0,1),\\
\sup_{|y-y_0|\leq\varepsilon}|\varphi(y)-\varphi(y_0)|\leq C\e,&\quad\text{if}\quad\delta=1.
\end{cases}
\eeq 

Since $\dive\vv v^L=0$, we obtain $\P_L^\circ\vv v^L=\vv v^L$, which together with the $L^2$- contraction property of $\P_L^\circ$ implies
\beq\label{eq:sharp 9}
\|\vv v^L-\vv v_p^L\|_{L^2}
=\left\|(1-a)\vv v^L-\P_L^\circ\bigl((\varphi_L-a)\vv v^L\bigr)\right\|_{L^2}\geq (1-a-\theta_L)\|\vv v^L\|_{L^2}.
\eeq
For the vorticity, using $\curl\vv v_p^L=\curl(\varphi_L\vv v^L)$, we have
\beno
\curl\vv v^L-\curl\vv v_p^L
 =(1-\varphi_L)\curl\vv v^L-\nabla\varphi_L\times\vv v^L,
\eeno
which implies
\beno
\|\curl\vv v^L-\curl\vv v_p^L\|_{L^2}
\geq(1-a-\theta_L)\|\curl\vv v^L\|_{L^2}
 -CL^{-1}\|\vv v^L\|_{L^2}.
\eeno
From \eqref{eq:sharp 7}, it follows that
\beno 
\|\vv v^L\|_{L^2}=C\ell_L\|\curl\vv v^L\|_{L^2}.
\eeno
which shows that
\beq\label{eq:sharp 10}
\|\curl\vv v^L-\curl\vv v_p^L\|_{H^1}\geq \|\curl\vv v^L-\curl\vv v_p^L\|_{L^2}
\geq(1-a-\theta_L-C\ell_L/L)\|\curl\vv v^L\|_{L^2}.
\eeq

In view of \eqref{eq:sharp 8} and the definition of $\ell_L$, the inequality
\beno
1-a-\theta_L-C\ell_L/L\geq\f12(1-a).
\eeno
holds for all sufficiently large $L\geq L_*$. More precisely, when $\delta\in[0,1)$, it suffices to  take $L_*\geq 1$ sufficiently large; when $\delta=1$, one first chooses $\e_2\in(0,\e_1]$ sufficiently small and then takes $L_*\geq 1$ sufficiently large, so that the inequality holds for $\e=\e_2$ and all $L\geq L_*$. 

Consequently, thanks to \eqref{eq:sharp 7}, \eqref{eq:sharp 9} and \eqref{eq:sharp 10}, there exists $c_*>0$ such that
\beq\label{eq:sharp 11} 
\begin{aligned}
\|\vv v^L-\vv v_p^L\|_{L^2}&\geq \f12(1-a)\|\vv v^L\|_{L^2}\geq c_*L^{-\gamma},\\
\|\curl\vv v^L-\curl\vv v_p^L\|_{H^1}&\geq \f12(1-a)\|\curl\vv v^L\|_{L^2}\geq CL^{-\gamma}\ell_L^{-1}\geq c_*L^{-\beta}.
\end{aligned}\eeq
These are precisely the estimates in \eqref{eq:sharp 6a}.

{\bf Step 3. No uniform algebraic improvement.} By virtue of \eqref{eq:sharp 6}, we have 
\beno 
\|\eta\vv v^L\|_{\cX_{\gamma,\beta}}\leq C_*\eta\leq C_*,\quad\forall\,\eta\in(0,1].
\eeno  
Thus, $\{\eta\vv v^L\}_{0<\eta\leq 1}$ is a bounded subset of $\cX_{\gamma,\beta}$, uniformly in $L$. Hence, for $\vv u_0=\eta\vv v^L$ with any $\eta\in(0,1]$, the upper bounds in \eqref{eq:error estimate 1} and \eqref{eq:error estimate 1a} are uniformly of orders $L^{-\beta}$ and $L^{-\gamma}$, respectively. 

On the other hand, \eqref{eq:sharp 6a} provides  lower bounds $c_*\eta L^{-\beta}$ and $c_*\eta L^{-\gamma}$  for the LHS of \eqref{eq:error estimate 1} and \eqref{eq:error estimate 1a}, respectively. Therefore, neither the upper bound in \eqref{eq:error estimate 1} nor that in \eqref{eq:error estimate 1a} can be improved to $O(L^{-\beta-\sigma})$ or $O(L^{-\gamma-\sigma})$ for any $\sigma>0$; otherwise, letting $L\rightarrow+\infty$ would  contradict the lower bounds  $c_*\eta L^{-\beta}$ and $c_*\eta L^{-\gamma}$.

This establishes that no uniform algebraic improvement of the convergence rates in \eqref{eq:error estimate 1} and \eqref{eq:error estimate 1a} is possible over the family $\{\eta\vv v^L\}_{0<\eta\leq 1}$. In this sense, the convergence rates are sharp.  

{\bf Step 4. Small-data dynamic sharpness.} In this step, we prove that there exist $\eta_T\in(0,1)$, $t_*\in(0,T]$ such that for $\vv u_0=\eta\vv v^L$ with any $\eta\in(0,\eta_T]$, and for any $L\geq L_*$,  we have 
\beq\label{eq:sharp 12}
\|\vv u(t,\cdot)-\vv u_p(t,\cdot)\|_{L^2(Q_{2L})}\geq\f14 c_*\eta L^{-\gamma},\quad\forall\, t\in(0,t_*],
\eeq
and 
\beq\label{eq:sharp 13}
\|\vv w-\vv w_p\|_{H^1(Q_{2L})}\geq\f14 c_*\eta L^{-\beta},\quad\forall\, t\in(0,t_*],
\eeq
where $\vv w=\curl\vv u$ and $\vv w_p=\curl\vv u_p$.
The proof of \eqref{eq:sharp 12} and \eqref{eq:sharp 13} is divided into the following two substeps.

{\it Step 4.1. Uniform quadratic approximation by Stokes flow.} Let $\Omega$ be either $\R^3$ or $Q_{2L}$. Assume that $\vv v_0\in H^2(\Omega)$ is  divergence-free and $\vv v\in C\bigl([0,T];H^2(\Omega)\bigr)$ is a solution to the Navier-Stokes equations on $\Omega$ with initial data $\vv v_0$ . When $\Omega=Q_{2L}$, both $\vv v_0$ and $\vv v$ are understood as periodic vector fields. 

We first recall the following mild formulation of the Navier-Stokes equations
\beq\label{eq:sharp 14} 
\vv v(t,x)=e^{t\Delta_\Omega}\vv v_0(x)
 -\int_0^t e^{(t-s)\Delta_\Omega}
\P_\Omega(\vv v\cdot\nabla \vv v)(s,x)\,ds,
\eeq
where $\Delta_\Omega$ is the Laplace operator on $\Omega$, and $\P_\Omega$ denotes the Leray projection on $\Omega$; on $Q_{2L}$, we have $\P_{Q_{2L}}(\vv v\cdot\nabla \vv v)=\P^\circ_L(\vv v\cdot\nabla \vv v)$, since $\vv v\cdot\nabla \vv v\overset{\dive\vv v=0}{=}\na\cdot(\vv v\otimes\vv v)$. 

For the operator $e^{t\Delta_{\Omega}}$ appearing in \eqref{eq:sharp 14}, Fourier analysis yields that
\beno\begin{aligned} 
&\mathcal{F}(e^{t\Delta_{\R^3}}f)(\xi)
=e^{-t|\xi|^2}\widehat{f}(\xi),\quad\xi\in\R^3,\\
&\bigl(e^{t\Delta_{Q_{2L}}}f\bigr)^{(\vv k)}
=e^{-t\left|\pi\vv k/(2L)\right|^2}f^{(\vv k)},\quad\vv k\in\Z^3,
\end{aligned}\eeno
which imply 
\beq\label{eq:sharp 15} 
\|e^{t\Delta_\Omega}f\|_{H^2(\Omega)}\leq\|f\|_{H^2(\Omega)},\quad \|e^{t\Delta_\Omega}f\|_{H^2(\Omega)}\leq C(1+t^{-\f12})\|f\|_{H^1(\Omega)},\quad 0<t\leq T.
\eeq

For the nonlinear term $\vv v\cdot\na\vv v$,  we  have
\beq\label{eq:sharp 16}
\|\vv v\cdot\na\vv v\|_{H^1(\Omega)}\leq C\|\vv v\|_{L^\infty(\Omega)}\|\vv v\|_{H^2(\Omega)}+C\|\na\vv v\|_{L^3(\Omega)}\|\na\vv v\|_{L^6(\Omega)}\leq C\|\vv v\|_{H^2(\Omega)}^2,
\eeq
where we used Lemma \ref{lem:Sobolev} in the case $\Omega=Q_{2L}$. Then using the second inequality in \eqref{eq:sharp 15} and the $L^2$-boundedness of $\P_\Omega$, we obtain 
\beno\begin{aligned} 
\left\|\int_0^t e^{(t-s)\Delta_\Omega}
\P_\Omega(\vv v\cdot\nabla \vv v)(s,x)\,ds\right\|_{H^2(\Omega)}&\leq C\int_0^t\bigl(1+(t-s)^{-\f12}\bigr)ds\cdot\sup_{0\leq s\leq t}\|\vv v\cdot\nabla \vv v\|_{H^1(\Omega)},
\end{aligned}\eeno 
which together with \eqref{eq:sharp 16} implies
\beq\label{eq:sharp 17}
\left\|\int_0^t e^{(t-s)\Delta_\Omega}
\P_\Omega(\vv v\cdot\nabla \vv v)(s,x)\,ds\right\|_{H^2(\Omega)}\leq C_4(t+\sqrt t)\sup_{0\leq s\leq t}\|\vv v\|_{H^2(\Omega)}^2,\quad 0<t\leq T.
\eeq

By virtue of the frist inequality in  \eqref{eq:sharp 15} and \eqref{eq:sharp 17}, we derive from \eqref{eq:sharp 14} that 
\beno 
\sup_{0\leq t\leq T}\|\vv v\|_{H^2(\Omega)}\leq \|\vv v_0\|_{H^2(\Omega)}+C_4(T+\sqrt T)\sup_{0\leq t\leq T}\|\vv v\|_{H^2(\Omega)}^2.
\eeno 
Consequently, there exists a constant $\e_T\in(0,1)$, independent of $L\geq 1$, such that $2C_4(T+\sqrt T)\e_T\leq\f12$. The fixed-point argument then shows that if $\|\vv v_0\|_{H^2(\Omega)}\leq\e_T$, we get
\beq\label{eq:sharp 18} 
\sup_{0\leq t\leq T}\|\vv v\|_{H^2(\Omega)}\leq 2\|\vv v_0\|_{H^2(\Omega)}.
\eeq  

Therefore, when $\|\vv v_0\|_{H^2(\Omega)}\leq\e_T$, \eqref{eq:sharp 14} together with \eqref{eq:sharp 17} and \eqref{eq:sharp 18} shows that 
\beq\label{eq:sharp 19}
\sup_{0\leq t\leq T}\|\vv v-e^{t\Delta_\Omega}\vv v_0\|_{H^2(\Omega)}\leq 4C_4(T+\sqrt T)\|\vv v_0\|_{H^2}^2=C_T\|\vv v_0\|_{H^2}^2,
\eeq 
where $C_T=4C_4(T+\sqrt T)>0$ is  independent of $L\geq 1$. 

{\it Step 4.2. Small-data solution with lower bounds.} The scaling in \eqref{eq:sharp 7} gives 
\beq\label{eq:sharp 20a}
\|\vv v^L\|_{L^2(\R^3)}\leq CL^{-\gamma},
\quad 
\|\na\vv v^L\|_{H^2(\R^3)}\leq C L^{-\beta}.
\eeq
Since $\vv v^L_p=\P_L^\circ (\varphi_L\vv v^L)$ (see \eqref{eq:sharp 3}),  the $L^2$-boundedness of $\mathbb P_L^\circ$ together with the product
estimates and \eqref{eq:sharp 20a}, implies 
\beq\label{eq:sharp 20b}
\begin{aligned}
\|\vv v_p^L\|_{L^2(Q_{2L})}&\leq\|\varphi_L\vv v^L\|_{L^2(\R^3)}\leq CL^{-\gamma},\\
\|\na\vv v_p^L\|_{H^2(Q_{2L})}&\leq \|\na(\varphi_L\vv v^L)\|_{H^2(\R^3)}\leq C L^{-\beta}.
\end{aligned}\eeq

For the heat semigroup, Fourier anlysis yields that for $t>0$
\beq\label{eq:sharp 21}
 \|e^{t\Delta_{\R^3}}f-f\|_{L^2(\R^3)}
 \leq \sqrt{t}\,\|\nabla f\|_{L^2(\R^3)},
 \quad
 \|e^{t\Delta_{Q_{2L}}}g-g\|_{H^1(Q_{2L})}
 \leq C\sqrt{t}\,\|g\|_{H^2(Q_{2L})}.
\eeq
Using \eqref{eq:sharp 6a} and \eqref{eq:sharp 21}, we obtain, for any $L\geq L_*$
\begin{align*}
\|e^{t\Delta_{\R^3}}\vv v^L-e^{t\Delta_{Q_{2L}}}\vv v_p^L\|_{L^2(Q_{2L})}&\geq\|\vv v^L-\vv v_p^L\|_{L^2(Q_{2L})}-\|e^{t\Delta_{\R^3}}\vv v^L-\vv v^L\|_{L^2(\R^3)}\\
&\qquad-\|e^{t\Delta_{Q_{2L}}}\vv v_p^L-\vv v_p^L\|_{L^2(Q_{2L})}\\
&\geq c_*L^{-\gamma}-\sqrt{t}\,\|\nabla\vv v^L\|_{L^2(\R^3)}-C\sqrt{t}\,\|\nabla\vv v_p^L\|_{L^2(Q_{2L})},
\end{align*}
which along with  \eqref{eq:sharp 20a} and \eqref{eq:sharp 20b} implies
\beno 
\|e^{t\Delta_{\R^3}}\vv v^L-e^{t\Delta_{Q_{2L}}}\vv v_p^L\|_{L^2(Q_{2L})}\geq c_*L^{-\gamma}-C\sqrt tL^{-\beta}.
\eeno 
A similar derivation also gives 
\beno 
\|e^{t\Delta_{\R^3}}\curl\vv v^L-e^{t\Delta_{Q_{2L}}}\curl\vv v_p^L\|_{H^1(Q_{2L})}\geq c_*L^{-\beta}-C\sqrt tL^{-\beta}.
\eeno 
Hence, there exist $t_*\in(0,T]$ sufficiently small such that  for any $L\geq L_*$ and $t\in(0,t_*]$
\beq\label{eq:sharp 22}
\begin{aligned}
&\|e^{t\Delta_{\R^3}}\vv v^L-e^{t\Delta_{Q_{2L}}}\vv v_p^L\|_{L^2(Q_{2L})}\geq\f12c_*L^{-\gamma},\\
&\|e^{t\Delta_{\R^3}}\curl\vv v^L-e^{t\Delta_{Q_{2L}}}\curl\vv v_p^L\|_{H^1(Q_{2L})}\geq\f12c_*L^{-\beta}.
\end{aligned}
\eeq 

By virtue of \eqref{eq:sharp 20a} and \eqref{eq:sharp 20b}, there exists $\eta_T'>0$ sufficiently small, such that for any $\eta\in(0,\eta_T')$ and $L\geq1$
\beno 
\|\eta\vv v^L\|_{H^2(\R^3)}+\|\eta\vv v_p^L\|_{H^2(Q_{2L})}\leq \e_T. 
\eeno
We now take $\vv u_0=\eta\vv v^L$ in \eqref{eq:INS} with $\eta\in(0,\eta_T']$. Using \eqref{eq:sharp 19} and \eqref{eq:sharp 20a}, we have
\begin{align*}
&\sup_{0\leq t\leq T}\|\vv u-e^{t\Delta_{\R^3}}(\eta\vv v^L)\|_{H^2(\R^3)}\leq C_T\eta^2\|\vv v^L\|_{H^2}^2\leq CC_T\eta^2L^{-2\gamma},\\
&\sup_{0\leq t\leq T}\|\vv u_p-e^{t\Delta_{Q_{2L}}}(\eta\vv v_p^L)\|_{H^2(Q_{2L})}\leq C_T\eta^2\|\vv v_p^L\|_{H^2}^2\leq CC_T\eta^2L^{-2\gamma}.
\end{align*}
Then there exists a constant $\eta_T\in(0,\eta_T']$ such that for any $\eta\in(0,\eta_T]$
\beq\label{eq:sharp 23}
\sup_{0\leq t\leq T}\bigl(\|\vv u-e^{t\Delta_{\R^3}}(\eta\vv v^L)\|_{H^2(\R^3)}+\|\vv u_p-e^{t\Delta_{Q_{2L}}}(\eta\vv v_p^L)\|_{H^2(Q_{2L})}\bigr)
\leq\f14 c_*\eta L^{-\beta},
\eeq
where we used the fact that $\beta\leq\gamma+1\leq 2\gamma$ with $\gamma\in(\f32,\f52)$. This estimate together with \eqref{eq:sharp 22} yields
\begin{align*}
\|\vv u-\vv u_p\|_{L^2(Q_{2L})}
&\geq\eta\|e^{t\Delta_{\R^3}}\vv v^L-e^{t\Delta_{Q_{2L}}}\vv v_p^L\|_{L^2(Q_{2L})}-\|\vv u-e^{t\Delta_{\R^3}}(\eta\vv v^L)\|_{L^2(\R^3)}\\
&\qquad-\|\vv u_p-e^{t\Delta_{Q_{2L}}}(\eta\vv v_p^L)\|_{L^2(Q_{2L})}\geq\f14c_*\eta L^{-\gamma},\quad\forall\,
t\in(0,t_*],
\end{align*} 
provided $\eta\in(0,\eta_T]$ and $L\geq L_*$. A similar derivation gives 
\begin{align*}
\|\vv w-\vv w_p\|_{H^1(Q_{2L})}
&\geq\f14c_*\eta L^{-\beta},\quad\forall\,
t\in(0,t_*].
\end{align*} 
Thus, \eqref{eq:sharp 12} and \eqref{eq:sharp 13} hold for all  $\eta\in(0,\eta_T]$ and $L\geq L_*$.
This completes the proof of the theorem.
\end{proof}
\begin{remark}[One fixed datum]\label{rmk:fixed-datum-little-o}
Theorem~\ref{thm:optimal} concerns uniform estimates on a class
of initial data.  For one fixed datum $\vv u_0$ with bounded $\cX_{\gamma,\beta}$-norm,  the complete
initial errors in fact obey
\beq\label{eq:sharp 24}
 \|\vv u_0-\vv u_{p}(0)\|_{L^2(Q_{2L})}=o(L^{-\gamma}),
 \qquad
 \|\vv w_0-\vv w_{p}(0)\|_{H^1(Q_{2L})}=o(L^{-\beta}),
\eeq
where $\vv u_{p}(0):=\vv u_p|_{t=0}$ and $\vv w_{p}(0):=\vv w_p|_{t=0}$.
Indeed, $\gamma>3/2$ implies $\vv u_0\in L^1(\R^3)$, and continuity of its Fourier transform together with $\dive\vv u_0=0$ yields $\int_{\R^3}\vv u_0\,dx=0$. Since $\int_{Q_{2L}}\vv u_p(0)\,dx=\int_{\R^3}\vv u_0\,dx=0$, there holds
\[
\vv u_0-\vv u_{p}(0)=(1-\varphi_L)\vv u_0+(I-\mathbb P_L^\circ)(\varphi_L\vv u_0),\quad\text{on}\,\, Q_{2L}.
\]
Consequently, a direct Fourier estimate gives
\begin{align*}
\|(I-\mathbb P_L^\circ)(\varphi_L\vv u_0)\|_{L^2(Q_{2L})}
&\lesssim L\|\dive(\varphi_L\vv u_0)\|_{L^2(Q_{2L})}
 +|Q_{2L}|^{-1/2}\left|\int_{Q_{2L}}\varphi_L\vv u_0\,dx\right|\\
&\lesssim L\|\na\varphi_L\cdot\vv u_0\|_{L^2(\R^3)}
 +|Q_{2L}|^{-1/2}\left|\int_{\R^3}(1-\varphi_L)\vv u_0\,dx\right|,
\end{align*}
which implies that
\beno 
\|\vv u_0-\vv u_{p}(0)\|_{L^2(Q_{2L})}\lesssim \|\vv u_0\|_{L^2\{|x|\geq L\}}+\|(1-\varphi_L)\vv u_0\|_{L^2}\lesssim\|\vv u_0\|_{L^2\{|x|\geq L\}}.
\eeno 
Since $\langle x\rangle^\gamma\vv u_0\in L^2(\R^3)$, the absolute continuity of $L^2$-integral yields
\beno 
L^\gamma\|\vv u_0\|_{L^2\{|x|\geq L\}}\leq\|\langle x\rangle^\gamma\vv u_0\|_{L^2(\{|x|\geq L\})}\xrightarrow[L\rightarrow+\infty]{}0,
\eeno 
which gives 
\beno 
\|\vv u_0-\vv u_{p}(0)\|_{L^2(Q_{2L})}=o(L^{-\gamma}).
\eeno 
This establishes the first equality in \eqref{eq:sharp 24}.

A similar argument together with $\beta\leq\gamma+1$ and 
\[
 \vv w_0-\vv w_{p}(0)=(1-\varphi_L)\vv w_0-
 \nabla\varphi_L\times\vv u_0,
\]
implies
\beno
\|\vv w_0-\vv w_{p}(0)\|_{H^1(Q_{2L})}=o(L^{-\beta}).
\eeno 
This is exactly the second equality in \eqref{eq:sharp 24}.

A little-$o$ refinement uniform in $t\in[0,T]$ follows from the proof of
Theorem~\ref{thm:t2} under uniform tightness of the weighted solution orbit: 
$\forall\,\e>0$, $\exists R_\e>0$, s.t., $\sup_{0\leq t\leq T}\bigl(\|\langle x\rangle^\gamma\vv u\|_{L^2(\{|x|\geq R_\e\})}+\|\langle x\rangle^\beta\vv w\|_{L^2(\{|x|\geq R_\e\})}\bigr)<\e$.
This improvement, however, does not imply an algebraic rate:  one can construct sparse packets on sperical shells whose weighted coefficients decay to zero slower than any  algebraic rate.
\end{remark}

\begin{remark}
The comparison in Step 4  does not subtract two nonlinear Duhamel terms that live on different domains. Instead,  each nonlinear solution is compared with its own Stokes flow, and the two quadratic error terms are then removed by the triangle inequality.  Additionally, if $\eta$ is chosen below the usual small-data threshold, the constructed solutions can be chosen global, although this is not required for the fixed-time lower bound.
\end{remark}

\section{Numerical discretization strategy}\label{sec:numerical}
The preceding sections have established that, for sufficiently large $L$, the whole-space solution is well approximated by the periodic solution on $Q_{2L}$, with uniformly sharp errors of orders $L^{-\gamma}$ for the velocity and $L^{-\beta}$ for the vorticity. In this section, we discretize the periodic problem \eqref{eq:INS on Q 2L} on $Q_{2L}$ using a Fourier spectral method in space and an exponential Runge-Kutta method in time. We briefly outline the numerical strategy below.


\subsection{Fourier spectral spatial discretization}

On the periodic box \(Q_{2L}=[-2L,2L]^3\), we discretize the spatial variables using a Fourier spectral method. 
For a Fourier cutoff \(N\), we take \(M=2N+1\) collocation points in each spatial direction and define
\[
    x_\ell=\frac{4L\ell}{2N+1},\qquad \ell=-N,\ldots,N,
\]
together with the Fourier wave numbers
\[
    \vv\kappa_{\vv m}=\frac{\pi}{2L}\vv m,\qquad 
   \vv m=(m_1,m_2,m_3),\qquad\|\vv m\|_\infty:=\max_{j=1,2,3}|m_j|\le N .
\]
The projection onto the resolved Fourier modes is given by
\[
    \Pi_N f=\sum_{\|\vv m\|_\infty\le N} f^{(\vv m)} e^{i\vv\kappa_{\vv m}\cdot x}.
\]
Spatial derivatives are then computed as Fourier multipliers:
\[
    (\partial_{x_j} f)^{(\vv m)}
    =
    i(\vv\kappa_{\vv m})_j f^{(\vv m)}, \quad j=1,2,3,\quad
    (\Delta f)^{(\vv m)}
    =
    -|\vv\kappa_{\vv m}|^2 f^{(\vv m)},
\]
We denote by \(I_N\) the trigonometric interpolant associated with the collocation grid. 
The nonlinear terms are evaluated using the fast Fourier transform (FFT): the relevant fields are transformed to physical space, the pointwise products are computed on the grid, and the results are transformed back to Fourier space. 

\subsection{Vorticity--velocity formulation}\label{subsec:numerical-vorticity-velocity}
The vorticity equation can be written in the following form
\[
\partial_t \vv w(t)=\cL\vv w(t)+\mathcal{N}(\vv w(t)),\qquad \cL:=\Delta,
\]
where the nonlinearity is
\[
\mathcal{N}(\vv w)
:=
-\vv{u}(\vv w)\cdot\nabla \vv w
+
\vv{w}\cdot\nabla \vv{u}(\vv{w}),
\]
and $\vv u=\vv u(\vv w)$ is determined by $-\Delta \vv u=\curl\vv w$ in $Q_{2L}$ and $\int_{Q_{2L}}\vv udx=\int_{\R^3}\vv u_0dx$.

For the numerical initialization, we truncate the initial velocity before
taking curl:
\beno
\vv u_{0,N}^L:=I_N(\varphi_L\vv u_0),\qquad
\vv w_{0,N}^L:=\nabla\times \vv u_{0,N}^L,
\eeno
where \(I_N\) is the trigonometric interpolant.
For any discrete vorticity field, the velocity \(K_N(\vv w_N)\) is recovered by
solving the discrete Poisson equation
\[
-\Delta K_N(\vv w_N)=\nabla\times \vv w_N,
\qquad
\int_{Q_{2L}}K_N(\vv w_N)\,dx
=\int_{Q_{2L}}\vv{u}_{0,N}^L\,dx.
\]
In Fourier space, the coefficients of $K_N(\vv w_N)$ are given by
\[
K_N(\vv w_N)^{(\vv m)}
=
\frac{i\,\vv\kappa_{\vv m}\times\vv{w}_N^{(\vv m)}}{|\vv\kappa_{\vv m}|^2}\quad\text{for}\,\, \vv m\neq\vv 0,\quad\text{and}
\quad
K_N(\vv w_N)^{(\vv 0)}
=\frac{1}{|Q_{2L}|}\int_{Q_{2L}}\vv{u}_{0,N}^L\,dx.
\]
The discrete nonlinear term is then
\[
\mathcal{N}_N(\vv w_N)
=
\Pi_N\left[
-K_N(\vv w_N)\cdot\nabla\vv w_N
+
\vv w_N\cdot\nabla K_N(\vv w_N)
\right].
\]

\subsection{Exponential Runge--Kutta time stepping}
To integrate the semilinear system efficiently, we employ an $s$-stage exponential Runge--Kutta (ExpRK) method~\cite{CoxMatthews02,HO10,Krogstad05}. Let \(\tau>0\), \(t_n=n\tau\), and let \(\vv w_N^n\) denote the Fourier pseudospectral approximation of \(\vv w(t_n)\). Choose nodes \(c_1,\ldots,c_s\in[0,1]\) and coefficient functions \(a_{jk}(\cdot)\), \(b_j(\cdot)\) built from the \(\varphi\)-functions
\[
\varphi_0(z)=e^z,\qquad
\varphi_\ell(z)=\int_0^1 e^{(1-\theta)z}\,\frac{\theta^{\ell-1}}{(\ell-1)!}\,d\theta,\quad\ell\ge 1.
\]
The fully discrete $s$-stage scheme reads:
\[
\begin{aligned}
\vv{W}_{N,j}
&=
e^{c_j\tau\Delta}\,\vv{w}_N^n
+
\tau\sum_{k=1}^{j-1} a_{jk}(\tau\Delta)\,\mathcal{N}_N(\vv{W}_{N,k}),
\qquad j=1,\ldots,s,\\[4pt]
\vv{w}_N^{n+1}
&=
e^{\tau\Delta}\,\vv{w}_N^n
+
\tau\sum_{j=1}^{s} b_j(\tau\Delta)\,\mathcal{N}_N(\vv{W}_{N,j}).
\end{aligned}
\]

In the computations below we use the fourth-order ETDRK4 scheme \cite{CoxMatthews02}.  Let
\(z=\tau\Delta\), and take the limiting values of the \(\varphi\)-functions at
\(z=0\) by continuity.  Its coefficients are given by the exponential
Runge--Kutta tableau
\[
\begin{array}{c|cccc}
0 & 0 & 0 & 0 & 0\\
\frac12 & \frac12\varphi_1(z/2) & 0 & 0 & 0\\
\frac12 & 0 & \frac12\varphi_1(z/2) & 0 & 0\\
1 & \frac12(e^{z/2}-1)\varphi_1(z/2) & 0
  & \varphi_1(z/2) & 0\\
\hline
  & \varphi_1-3\varphi_2+4\varphi_3
  & 2(\varphi_2-2\varphi_3)
  & 2(\varphi_2-2\varphi_3)
  & -\varphi_2+4\varphi_3
\end{array},
\]
where \(\varphi_j=\varphi_j(z)\) in the last row.

\subsection{Numerical experiments}
We now report numerical tests for the Fourier large-box method described
above.  The experiments have three purposes.  First, we visualize the
vorticity--velocity computation for a smooth compactly supported velocity.
Second, we check the long-time diagnostic
\[
    D(t)=\|\vv w_N(t)\|_{L^\infty(Q_{2L})},
    \qquad
    I(t)=\int_0^t D(s)\,ds,
\]
where \(D(t_n)\) is computed as the maximum of \(|\vv w_N|\) over the
collocation grid and \(I(t)\) is evaluated by the trapezoidal rule.  Third, we
measure the large-box convergence for algebraically decaying initial data.  In
all cases the initial data are discretized by
\(\vv u_{0,N}^L,\vv w_{0,N}^L\) from
Subsection~\ref{subsec:numerical-vorticity-velocity}; in particular the
velocity is first cut off by \(\varphi_L\), then interpolated on the periodic
grid, and the vorticity is computed as follows,
\[
    \vv u_{0,N}^L=I_N(\varphi_L\vv u_0),\qquad
    \vv w_{0,N}^L=\nabla\times \vv u_{0,N}^L .
\]

\subsubsection{ \bf Smooth compactly supported data.}
The first example uses the smooth compactly supported velocity
\[
\vv u_0(x,y,z)=
\begin{cases}
\displaystyle
\left(
-\frac{2yz}{(1-r^2)^2}e^{-\frac{1}{1-r^2}},
\frac{2xz}{(1-r^2)^2}e^{-\frac{1}{1-r^2}},
0
\right), & r<1,\\[1.2em]
(0,0,0), & r\ge 1,
\end{cases}
\qquad r^2=x^2+y^2+z^2 .
\]

\begin{figure}[h!]
  \centering
    \begin{minipage}{0.32\textwidth}
        \centering
        \includegraphics[width=0.95\linewidth]{\detokenize{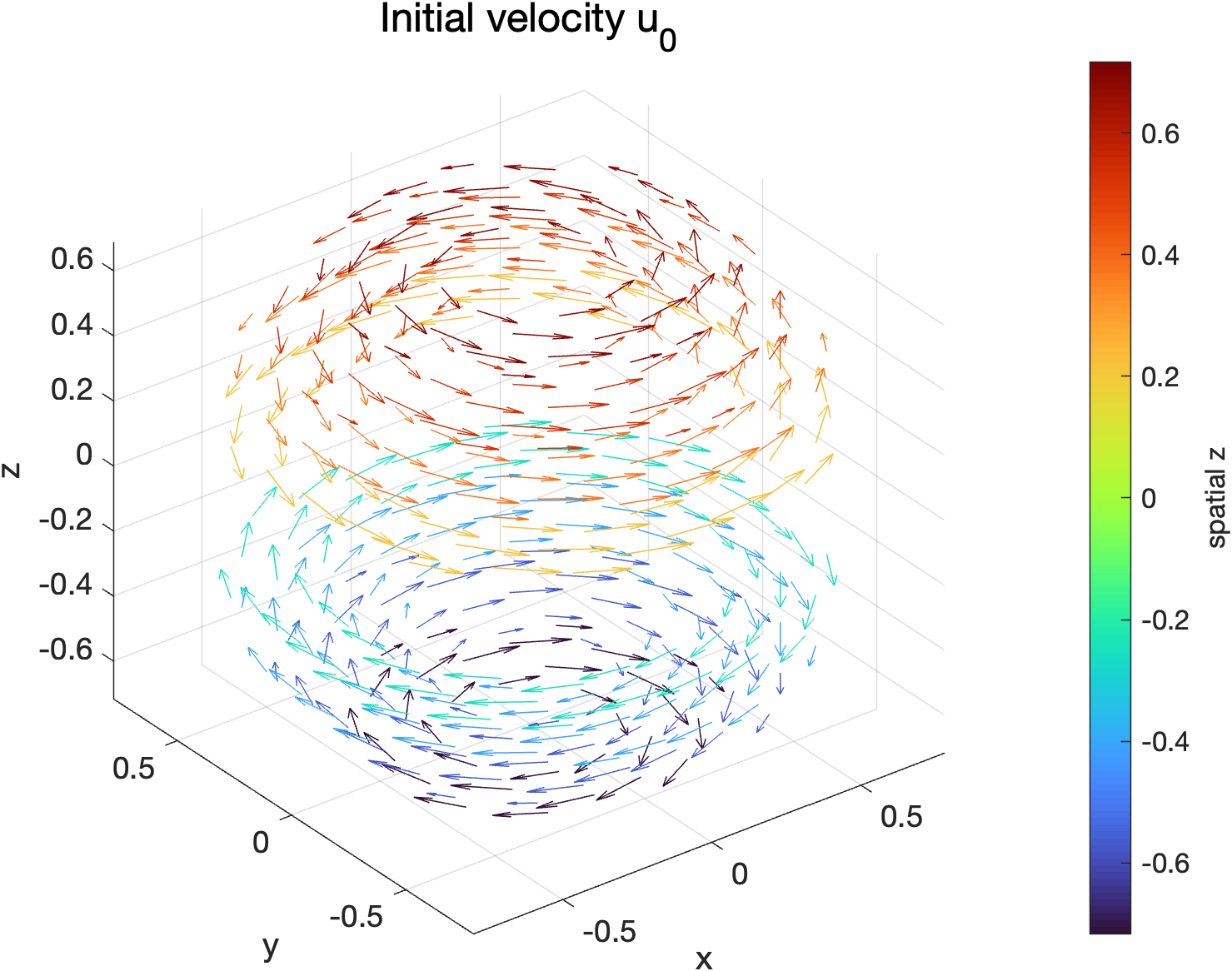}}
        {\small 3D vector field}
    \end{minipage}\hfill
    \begin{minipage}{0.32\textwidth}
        \centering
        \includegraphics[width=0.95\linewidth]{\detokenize{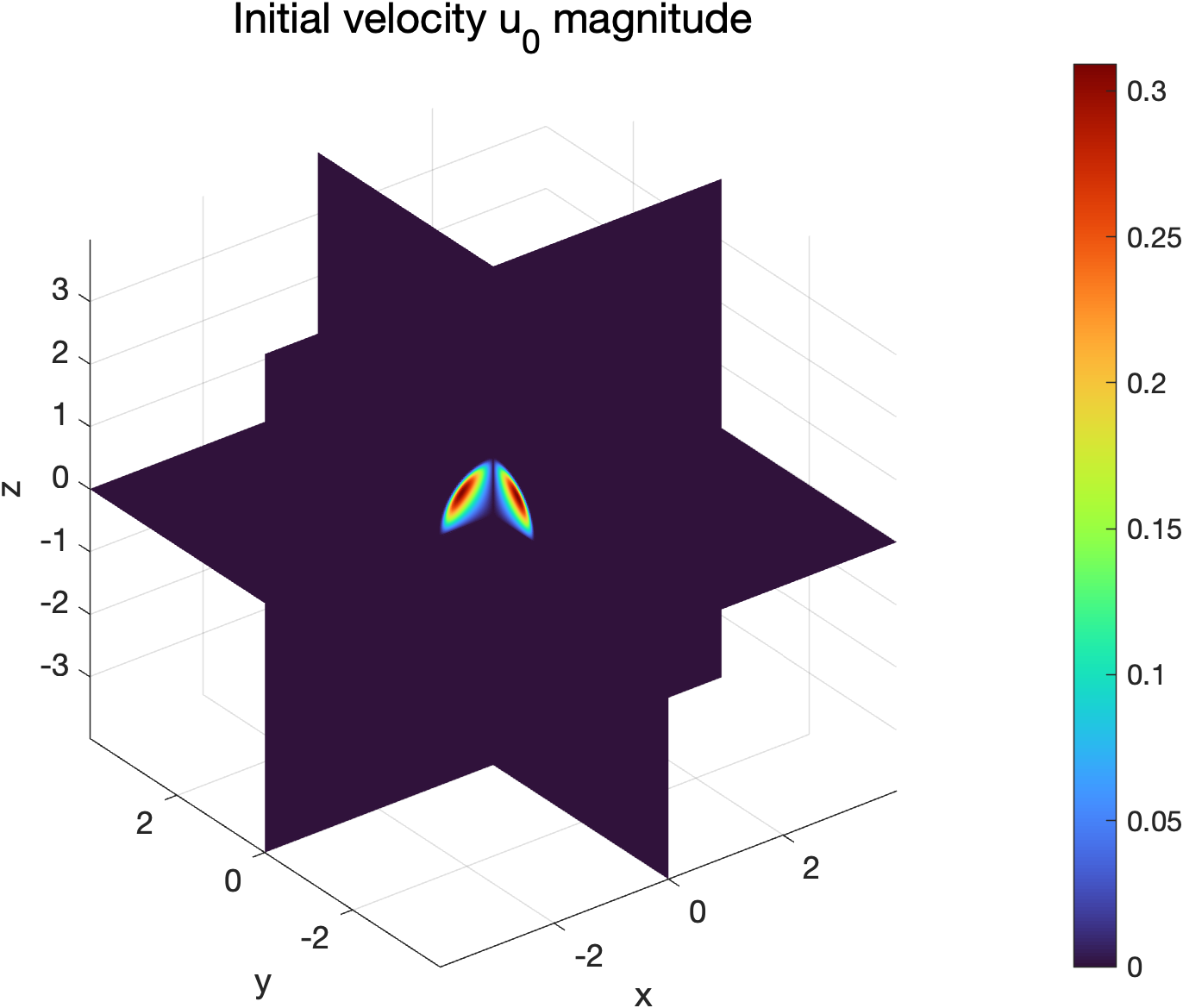}}
        {\small coordinate slices of \(|\vv u_0|\)}
    \end{minipage}\hfill
    \begin{minipage}{0.32\textwidth}
        \centering
        \includegraphics[width=0.95\linewidth]{\detokenize{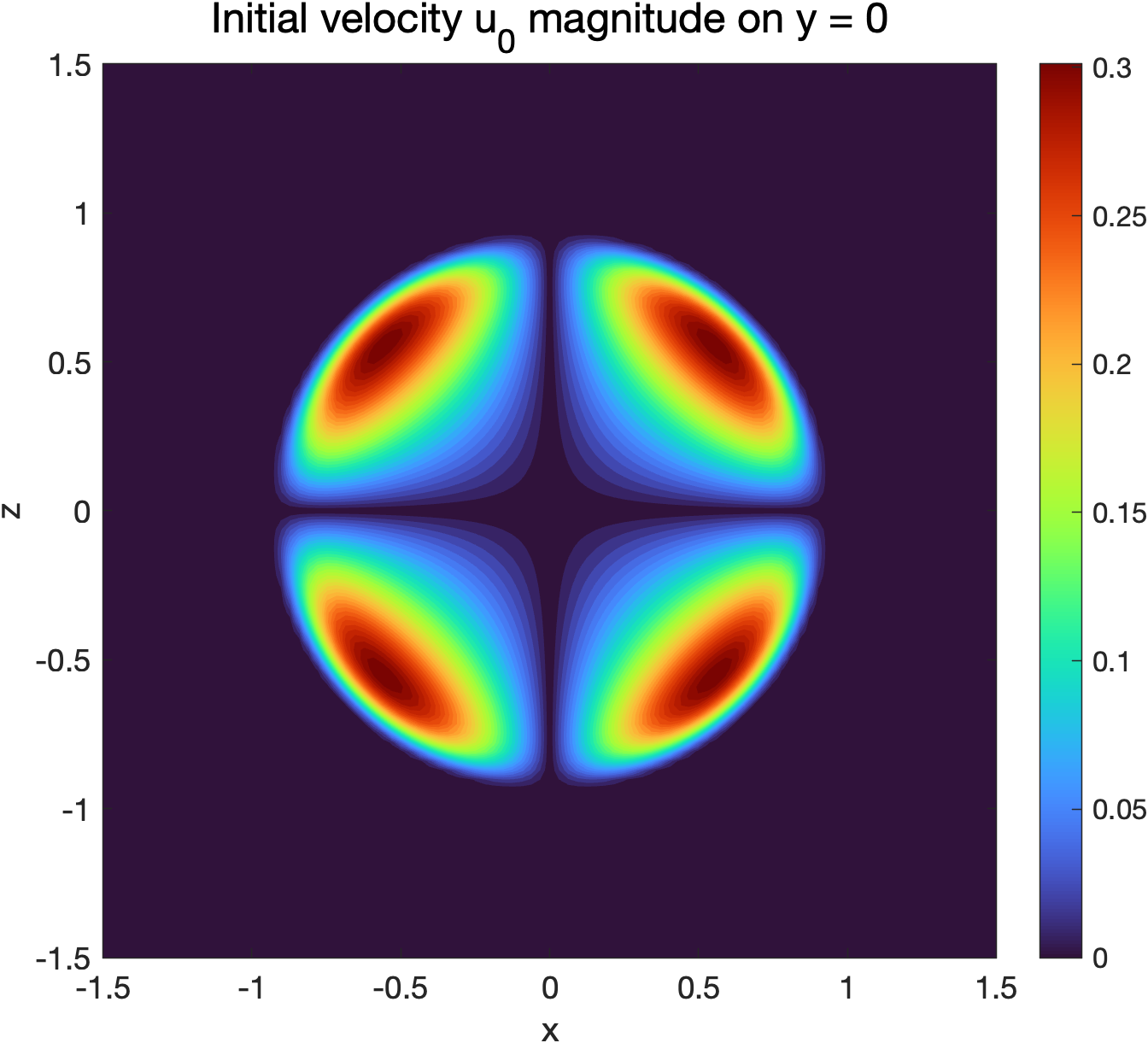}}
        {\small \(|\vv u_0|\) on \(y=0\)}
    \end{minipage}
    \caption{Compact data: initial velocity.}
    \label{fig:main-compact-initial-u}
\end{figure}

\begin{figure}[h!]
    \centering
    \begin{minipage}{0.32\textwidth}
        \centering
        \includegraphics[width=0.95\linewidth]{\detokenize{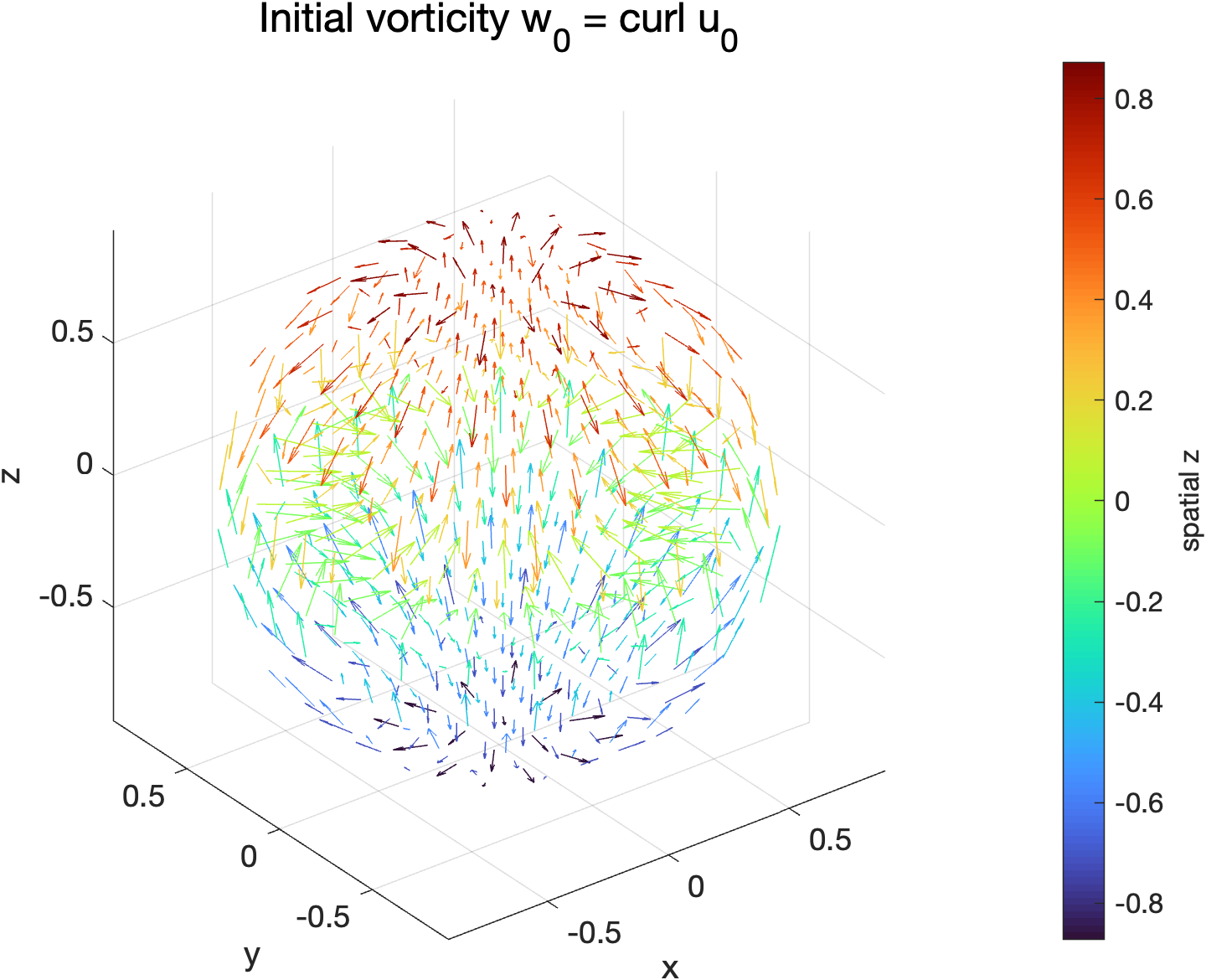}}

        {\small 3D vector field}
    \end{minipage}\hfill
    \begin{minipage}{0.32\textwidth}
        \centering
        \includegraphics[width=0.95\linewidth]{\detokenize{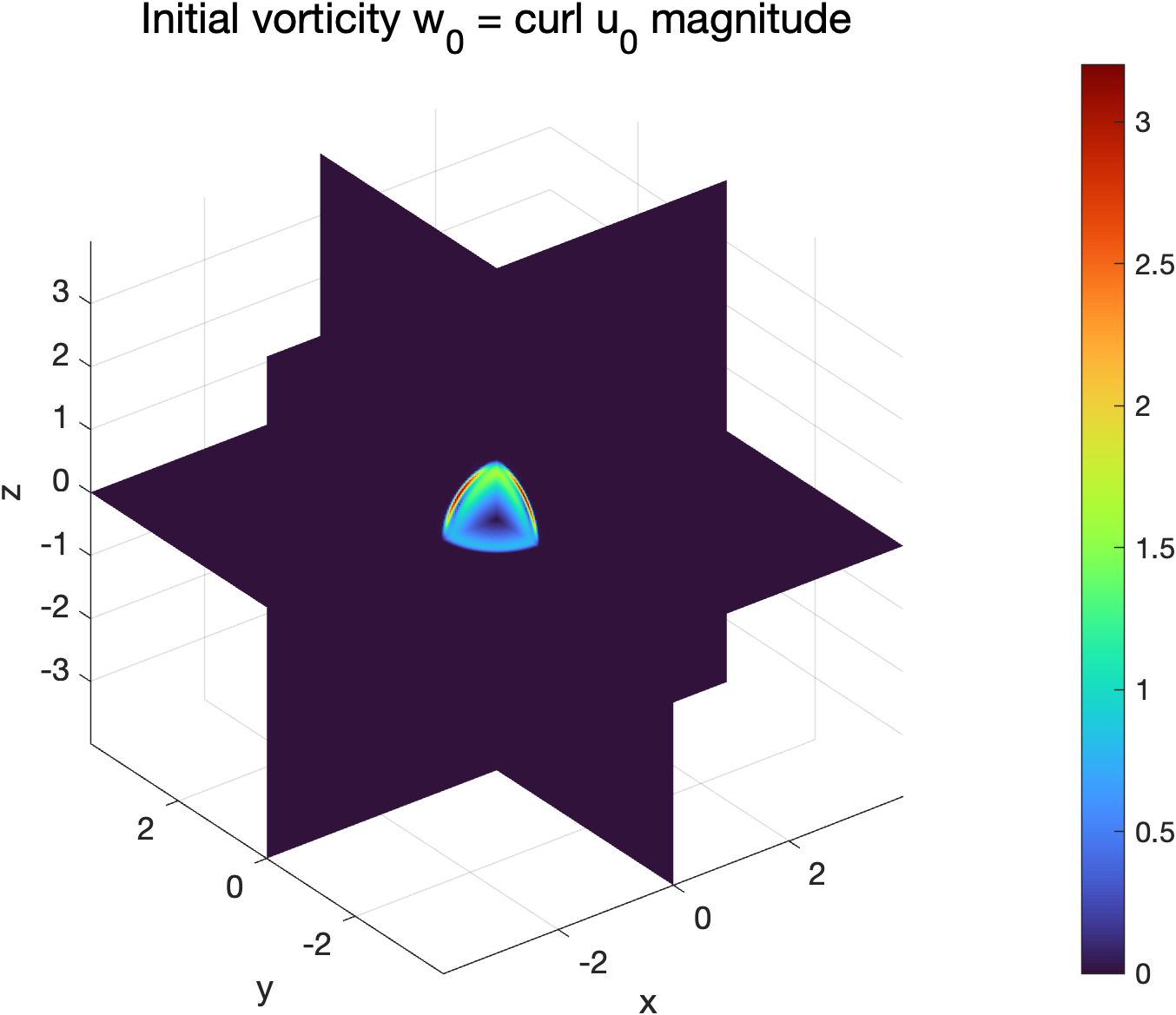}}

        {\small coordinate slices of \(|\vv w_0|\)}
    \end{minipage}\hfill
    \begin{minipage}{0.32\textwidth}
        \centering
        \includegraphics[width=0.95\linewidth]{\detokenize{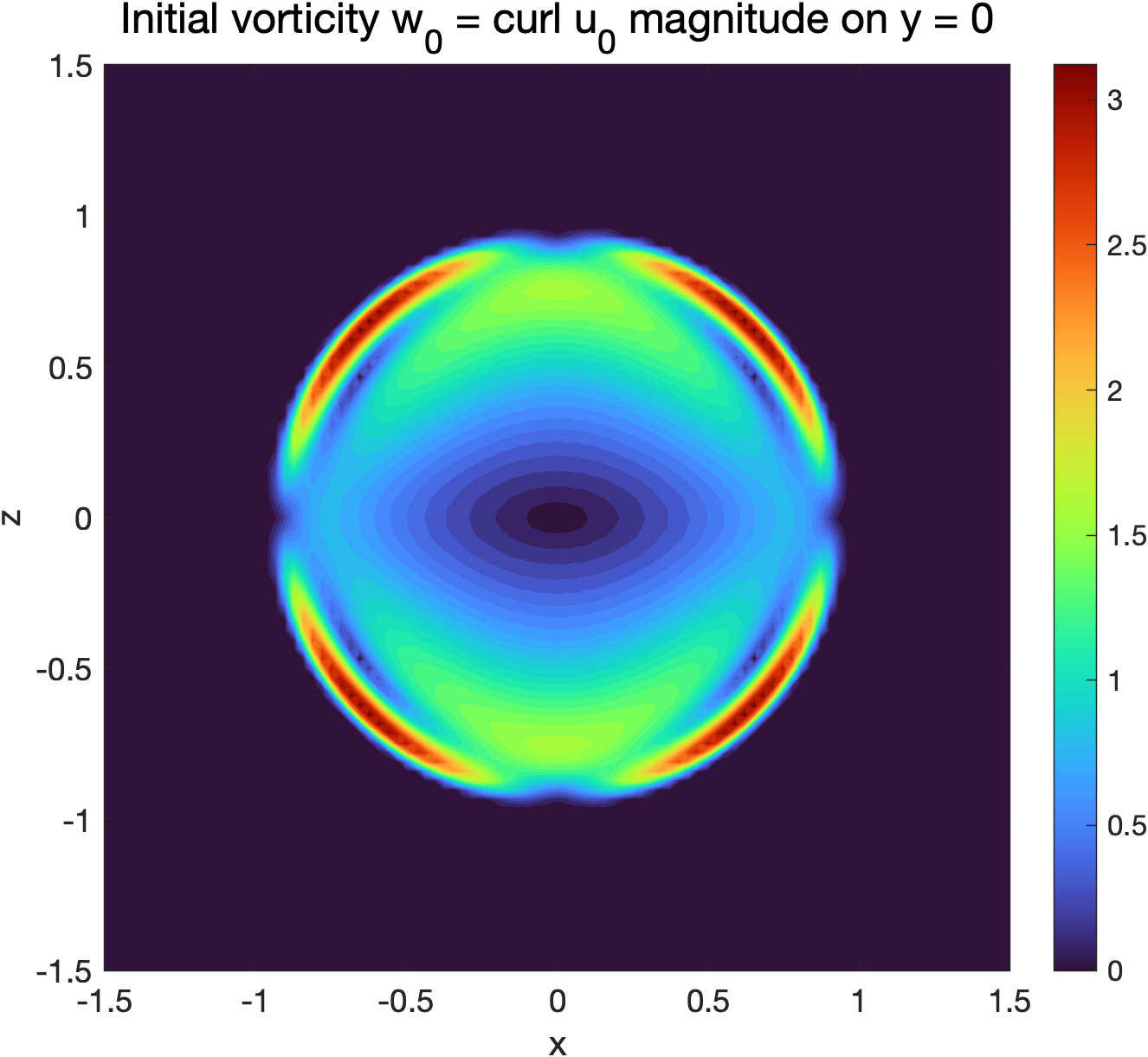}}

        {\small \(|\vv w_0|\) on \(y=0\)}
    \end{minipage}
    \caption{Compact data: initial vorticity.}
    \label{fig:main-compact-initial-w}
\end{figure}

Figures~\ref{fig:main-compact-initial-u}--\ref{fig:main-compact-initial-w}
show the initial velocity and vorticity on \(Q_{2L}=[-4,4]^3\), with
\(L=2\), \(N=128\).  The three panels in each figure show,
respectively, a three-dimensional vector plot, coordinate slices of the magnitude, and
a planar magnitude slice.  The vector plots are colored by the
spatial \(z\)-coordinate.  The velocity vanishes on the plane \(z=0\) because
of the explicit factor \(z\), while the vorticity remains nontrivial there.

\vspace{-1.5em}

\begin{figure}[h!]
    \centering
    \begin{minipage}{0.32\textwidth}
        \centering
        \includegraphics[width=0.95\linewidth]{\detokenize{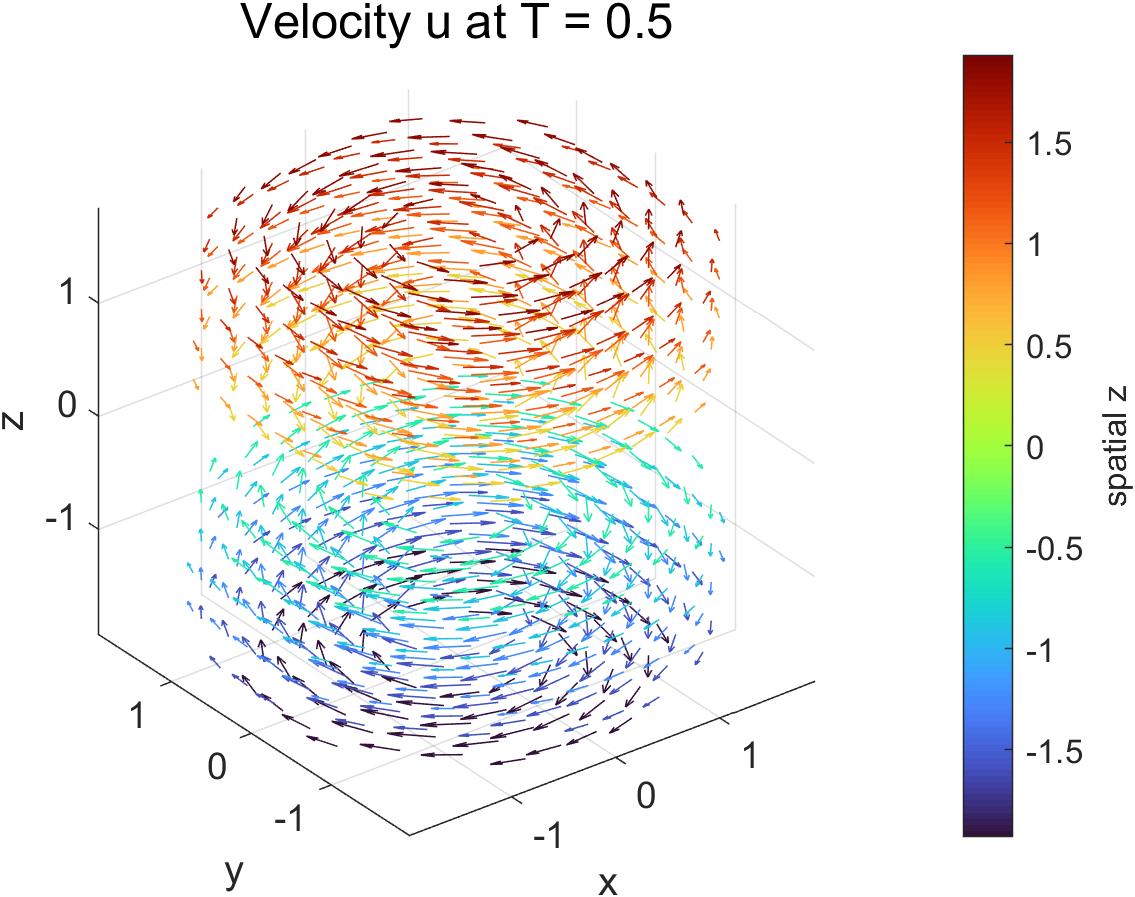}}

        {\small 3D vector field}
    \end{minipage}\hfill
    \begin{minipage}{0.32\textwidth}
        \centering
        \includegraphics[width=0.95\linewidth]{\detokenize{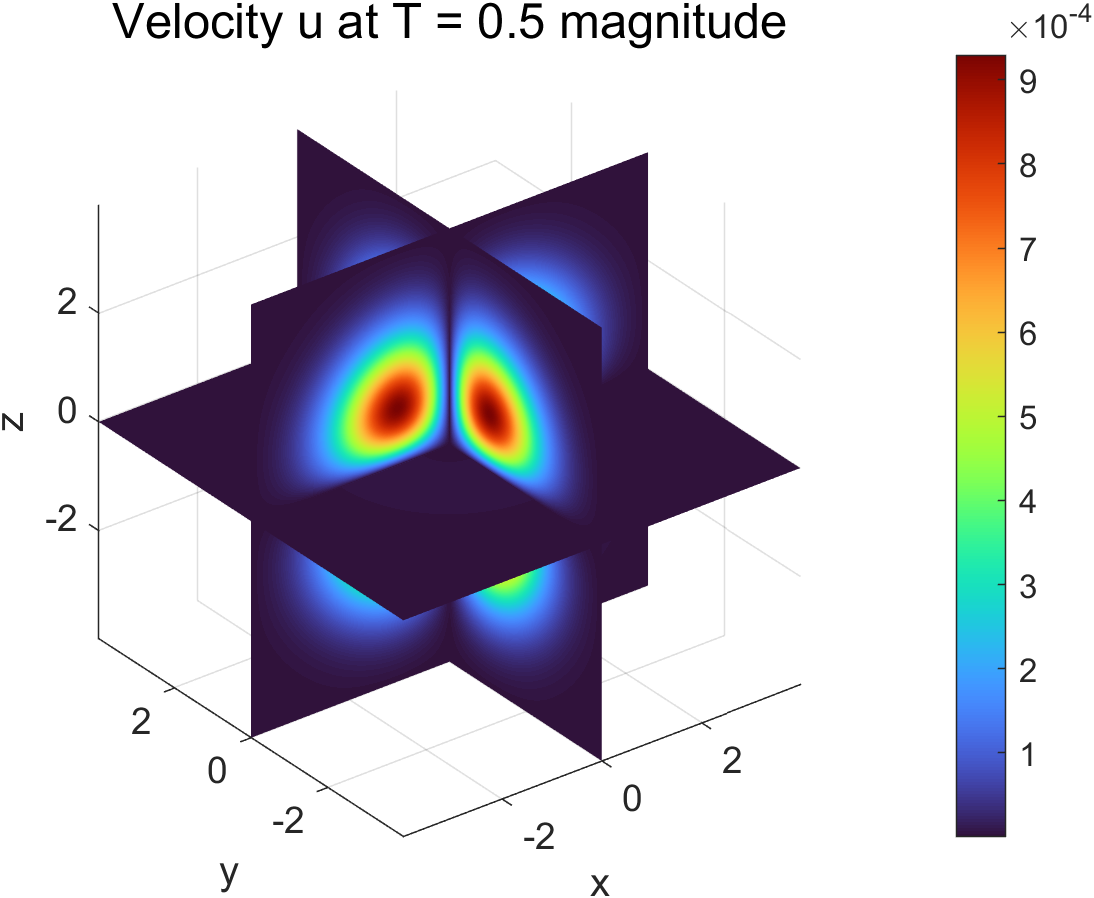}}

        {\small coordinate slices of \(|\vv u|\)}
    \end{minipage}\hfill
    \begin{minipage}{0.32\textwidth}
        \centering
        \includegraphics[width=0.95\linewidth]{\detokenize{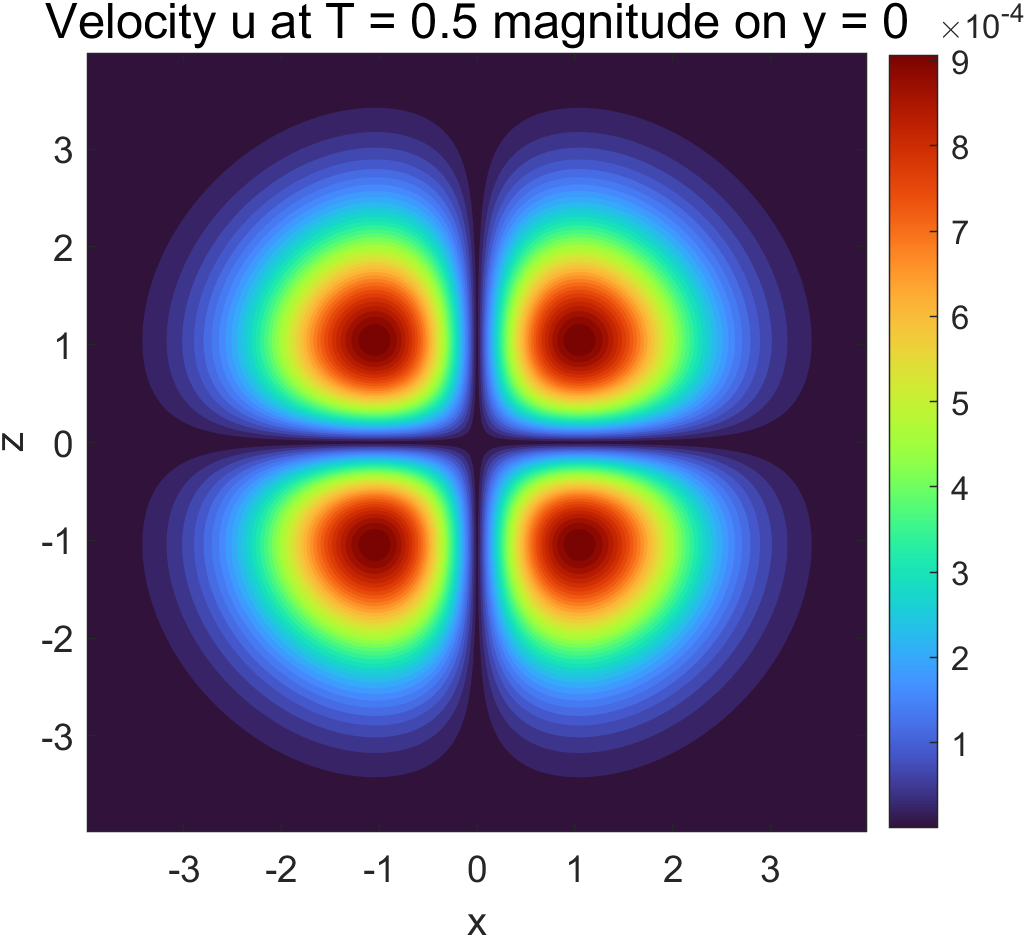}}

        {\small \(|\vv u|\) on \(y=0\)}
    \end{minipage}
    \caption{Compact data: velocity at \(T=0.5\).}
    \label{fig:main-compact-final-u}
\end{figure}

\begin{figure}[h!]
    \centering
    \begin{minipage}{0.32\textwidth}
        \centering
        \includegraphics[width=0.95\linewidth]{\detokenize{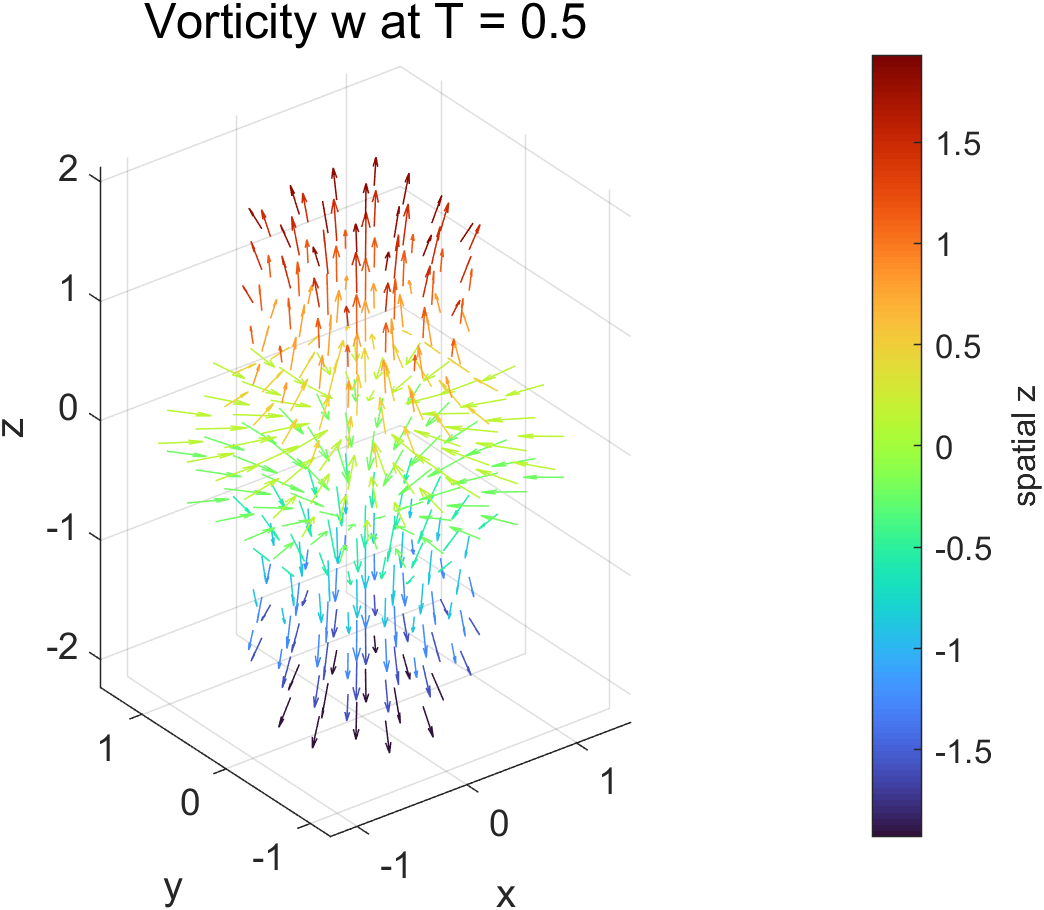}}
        {\small 3D vector field}
    \end{minipage}\hfill
    \begin{minipage}{0.32\textwidth}
        \centering
        \includegraphics[width=0.95\linewidth]{\detokenize{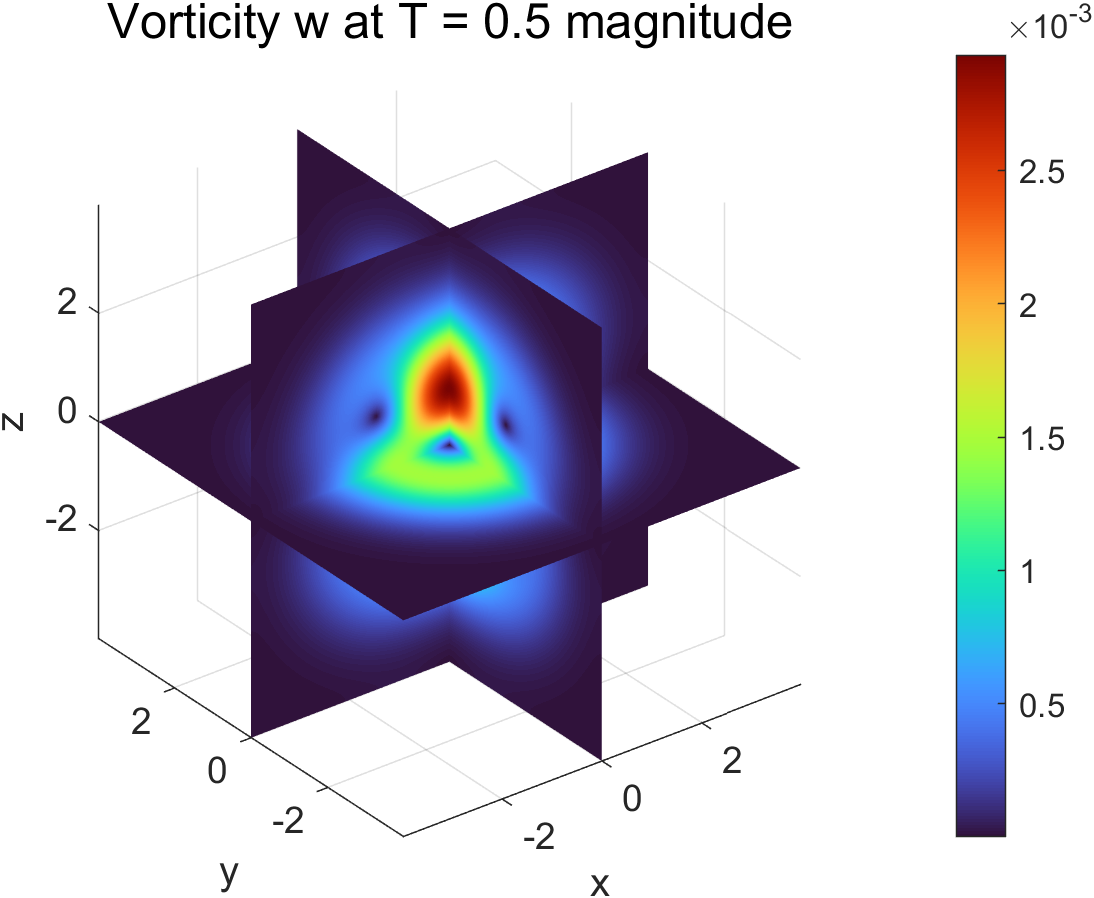}}
        {\small coordinate slices of \(|\vv w|\)}
    \end{minipage}\hfill
    \begin{minipage}{0.32\textwidth}
        \centering
        \includegraphics[width=0.95\linewidth]{\detokenize{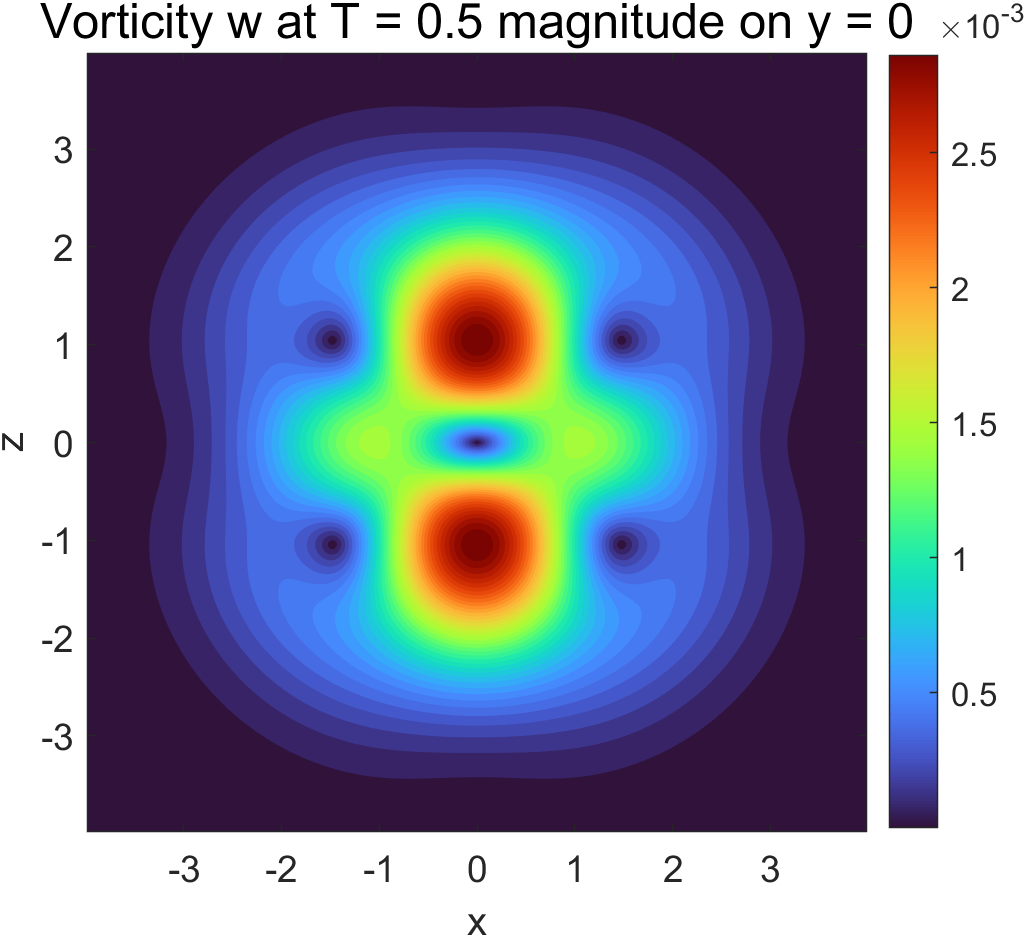}}
        {\small \(|\vv w|\) on \(y=0\)}
    \end{minipage}
    \caption{Compact data: vorticity at \(T=0.5\).}
    \label{fig:main-compact-final-w}
\end{figure}

We then evolve the same data to \(T=0.5\) with \(\tau=10^{-3}\), keeping
\(L=2\) and \(N=128\).  The mean velocity is zero, hence the zero Fourier mode
in the velocity recovery is fixed to zero.  The final-time plots in
Figures~\ref{fig:main-compact-final-u}--\ref{fig:main-compact-final-w} show the
diffusive spreading of the velocity and the deformation of the vorticity under
transport and vortex stretching.


\begin{figure}[h!]
\setlength{\abovecaptionskip}{2pt}
    \centering
    \includegraphics[width=0.75\textwidth]{\detokenize{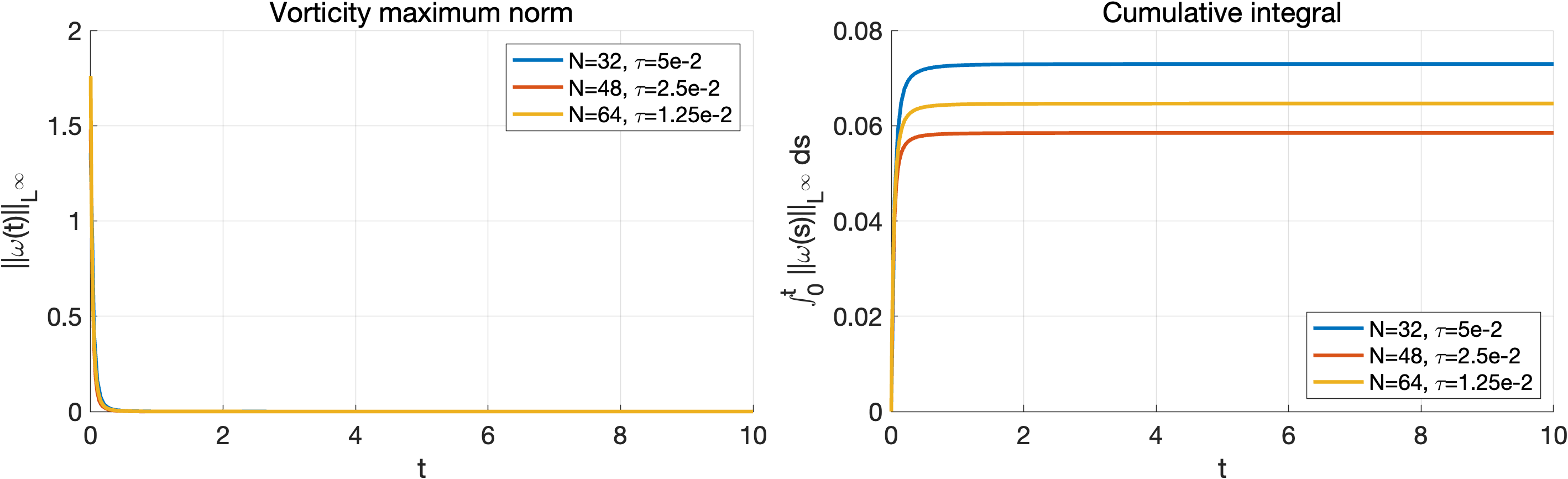}}
    \caption{Compact data: resolution check.}
    \label{fig:main-compact-resolution}
\end{figure}

\begin{figure}[h!]
\setlength{\abovecaptionskip}{2pt}
    \centering
    \includegraphics[width=0.75\textwidth]{\detokenize{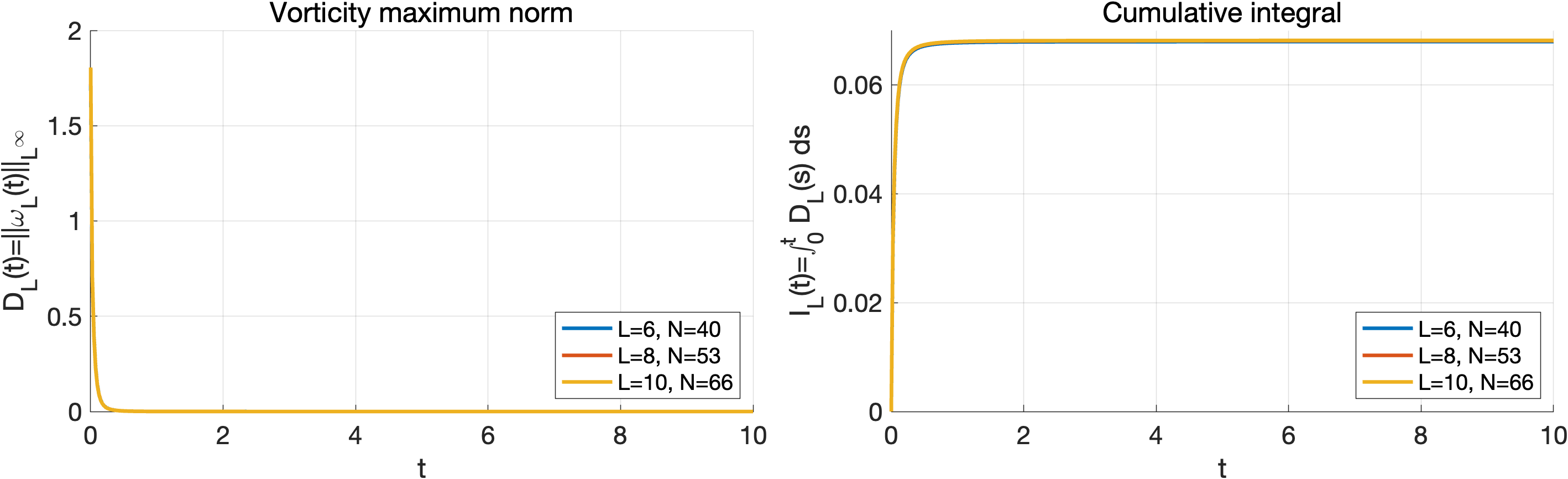}}
    \caption{Compact data: box-size check.}
    \label{fig:main-compact-boxsize}
\end{figure}

For the compactly supported data we also compute \(D(t)\) and \(I(t)\) up to
\(T=10\).  The quantity \(D(t)\) records the instantaneous maximum vorticity,
whereas \(I(t)\) records its accumulated strength over time.  Thus \(I(t)\) is
a useful BKM-type diagnostic: rapid growth of this quantity would indicate
that the long-time computation is entering a strongly under-resolved or
potentially singular regime.  The resolution check fixes \(L=10\) and compares
\[
    (N,\tau)=(32,5\times10^{-2}),\quad
    (48,2.5\times10^{-2}),\quad
    (64,1.25\times10^{-2}).
\]
The curves in Figure~\ref{fig:main-compact-resolution} show that the
diagnostic is stable under simultaneous refinement of the Fourier grid and the
time step.  In particular, \(D(t)\) remains bounded on the computed interval,
and \(I(t)\) grows gradually rather than rapidly.  The box-size check in
Figure~\ref{fig:main-compact-boxsize} uses
\[
    (L,N)=(6,40),\ (8,53),\ (10,66),
    \qquad \tau=2.5\times10^{-2},
\]
so that the mesh width \(h=4L/(2N+1)\) is approximately fixed.  The three
curves for \(D(t)\) and \(I(t)\) are close, indicating that the boundary is
already far enough from the active vorticity region for this diagnostic.

\subsubsection{\bf Algebraically decaying data with $ \beta = 2, \gamma = 2$.}
In the second example, we consider a divergence-free initial velocity field
that is not compactly supported. It is generated by the vector potential
\[
    \vv A_0=(0,0,(1+r^2)^{- \alpha/2}\sin(\sqrt{1+r^2})),\qquad     \alpha=3.51,
\qquad    \vv u_0=\nabla\times \vv A_0.
\]
This construction ensures that \(\nabla\cdot \vv u_0=0\) exactly at the
continuous level.
Equivalently, the velocity field can be written explicitly as follows
\[
    \vv u_{0}(x,y,z)
    =
   B(r)\bigl(y, -x,0\bigr), 
\]
where 
\[
   B(r)= (1+r^2)^{-\alpha/2-1}
    \left[- \alpha\sin(\sqrt{1+r^2})+\sqrt{1+r^2} \cos(\sqrt{1+r^2})\right].
    \]
Consequently, as $r\to \infty$, we have
\[
     B(r)=O(r^{-\alpha-1}) \qquad {\rm and}\qquad   |\vv u_0|=O(r^{- \alpha})=O(r^{-3.51}).
\]

For the vorticity, using \(\vv{w}_0=\nabla\times \vv u_0\), we obtain
\[
    \vv{w}_0
    =
    \left(
        xz\frac{B'(r)}{r},
        yz\frac{B'(r)}{r},
        -2B(r)-\frac{x^2+y^2}{r}B'(r)
    \right).
\]
Moreover, differentiating the oscillatory factor \(\sin(\sqrt{1+r^2})\) does
not improve the algebraic decay, since
\[
    \partial_r\sqrt{1+r^2}
    =
    \frac{r}{\sqrt{1+r^2}}
    =
    O(1).
\]
Therefore the vorticity has the same leading algebraic decay,
\[
       B'(r)=O(r^{-\alpha-1}) \qquad {\rm and}\qquad  |\vv{w}_0|= |\nabla\times \vv u_0(x)|=O(r^{- \alpha})=O(r^{-3.51}).
\]
Thus, in the notation of Theorem~\ref{thm:t2}, the admissible weighted
exponents satisfy
\[
    \gamma<3.51-\frac32=2.01,\qquad
    \beta<3.51-\frac32=2.01.
\]
This example therefore corresponds to the case where \(\gamma\) and
\(\beta\) equal to \(2\), so the theorem predicts essentially
\(L^{-2}\) decay for both the velocity \(L^2\)-error and the vorticity
\(H^1\)-error.

\begin{figure}[h!]
    \centering
    \begin{minipage}{0.32\textwidth}
        \centering
        \includegraphics[width=0.98\linewidth,height=0.17\textheight,keepaspectratio]{\detokenize{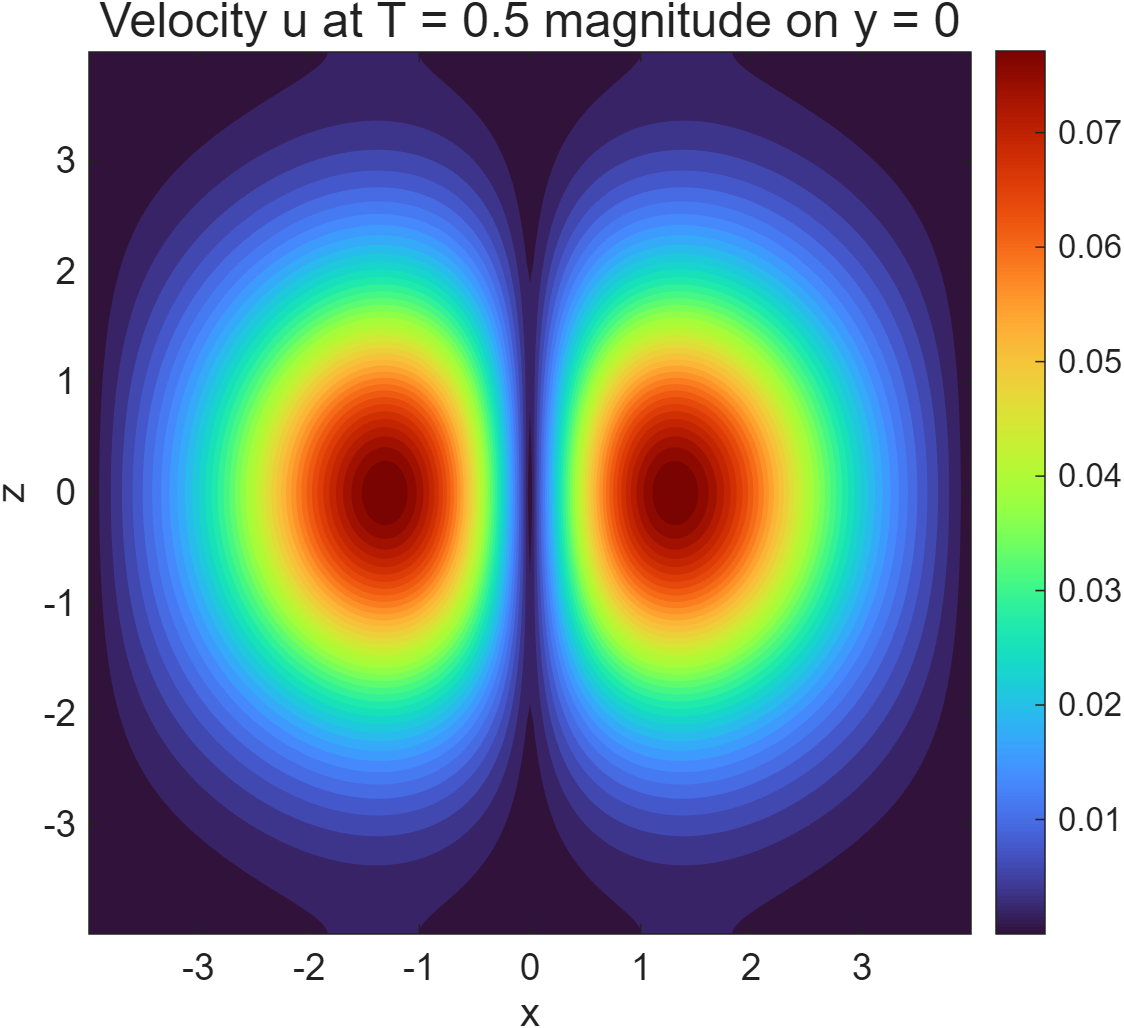}}
 
        {\small \(|\vv{u}|\) on \(y=0\), \(T=0.5\)}
    \end{minipage}
    \begin{minipage}{0.32\textwidth}
        \centering
        \includegraphics[width=0.98\linewidth,height=0.17\textheight,keepaspectratio]{\detokenize{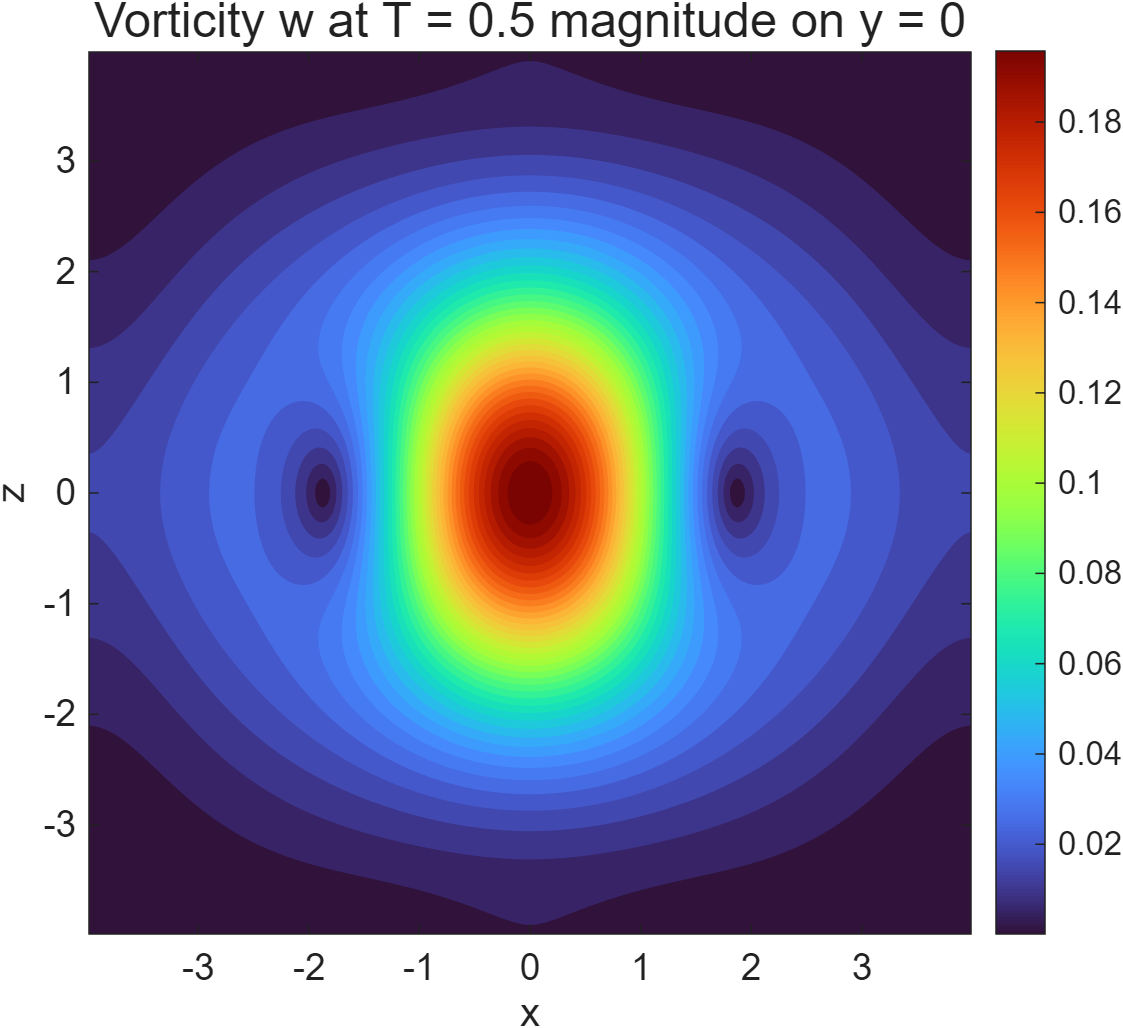}}
        
        {\small \(|\vv{w}|\) on \(y=0\), \(T=0.5\)}
    \end{minipage}
    \begin{minipage}{0.32\textwidth}
        \centering
        \includegraphics[width=0.98\linewidth,height=0.17\textheight,keepaspectratio]{\detokenize{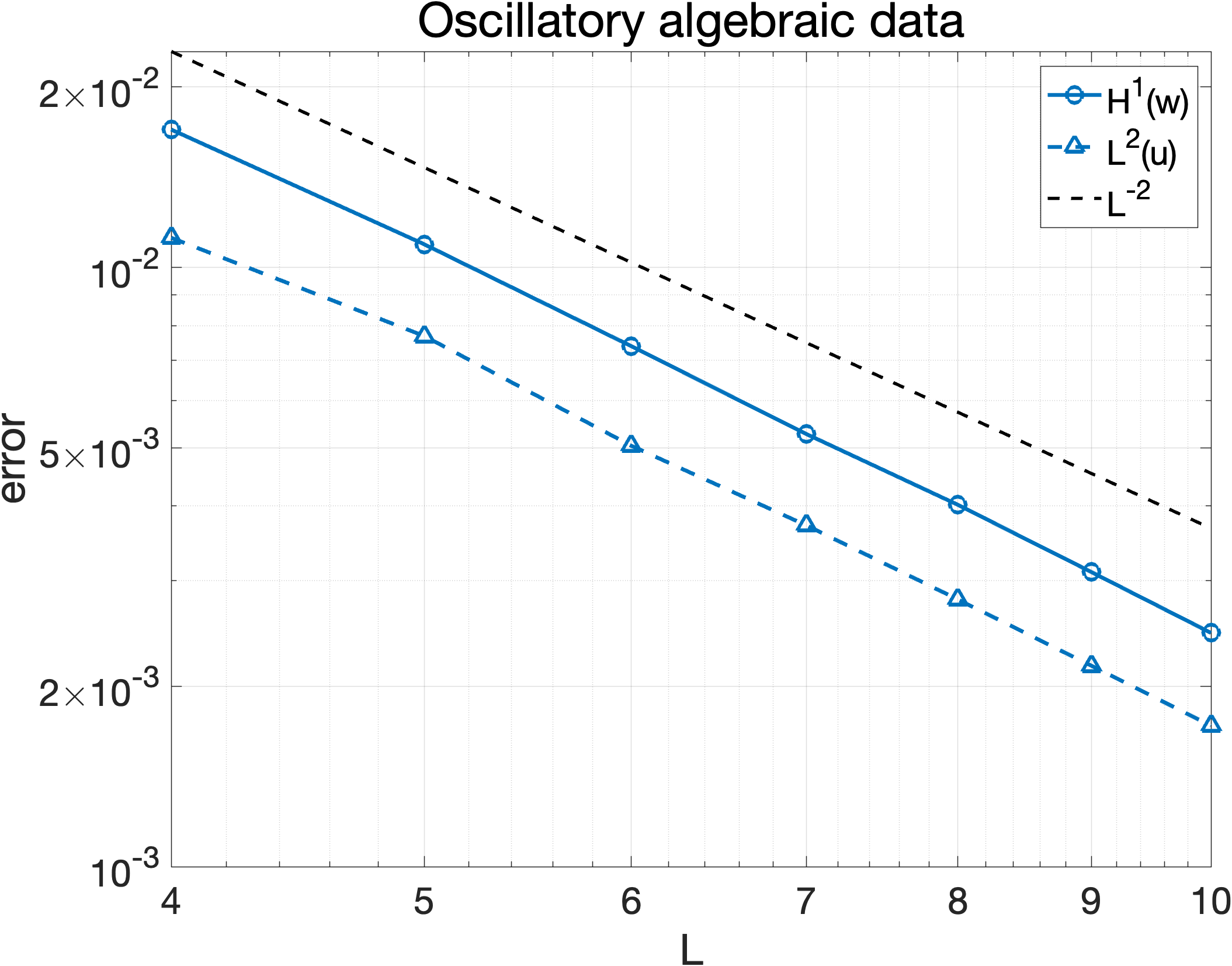}}
        
        {\small large-box convergence}
    \end{minipage}
    \caption{Numerical solutions and the large-box convergence
    order at \(T=0.5\).  
    }
    \label{fig:main-algebraic-oscillatory-summary}
\end{figure}

In Figure~\ref{fig:main-algebraic-oscillatory-summary}, we first show the
computed velocity and vorticity at \(T=0.5\), and then test convergence with
respect to the computational box size. 
The large-box convergence test is performed
with \(\tau=5\times 10^{-2}\) and $N=10L$.
The reference solution is computed on the larger box with \(L_{\rm ref}=20\).
For each smaller box, the numerical solution is first extended by zero from
its computational domain to the full reference domain. The errors are then
computed over the entire reference domain against the reference solution. 
The reference box and the spatial-temporal resolution are chosen sufficiently
large so that the reference-domain truncation error and the discretization error
are negligible compared with the plotted large-box errors.
In Figure~\ref{fig:main-algebraic-oscillatory-summary}, we report the convergence
rates of the vorticity error in the \(H^1\)-norm and the velocity error in the
\(L^2\)-norm. The observed slopes are both second order, which is 
in agreement with the near-\(L^{-2}\) decay predicted by
Theorem~\ref{thm:t2} for the chosen weighted exponents.

\begin{figure}[h!]
    \centering
    \includegraphics[width=0.80\textwidth]{\detokenize{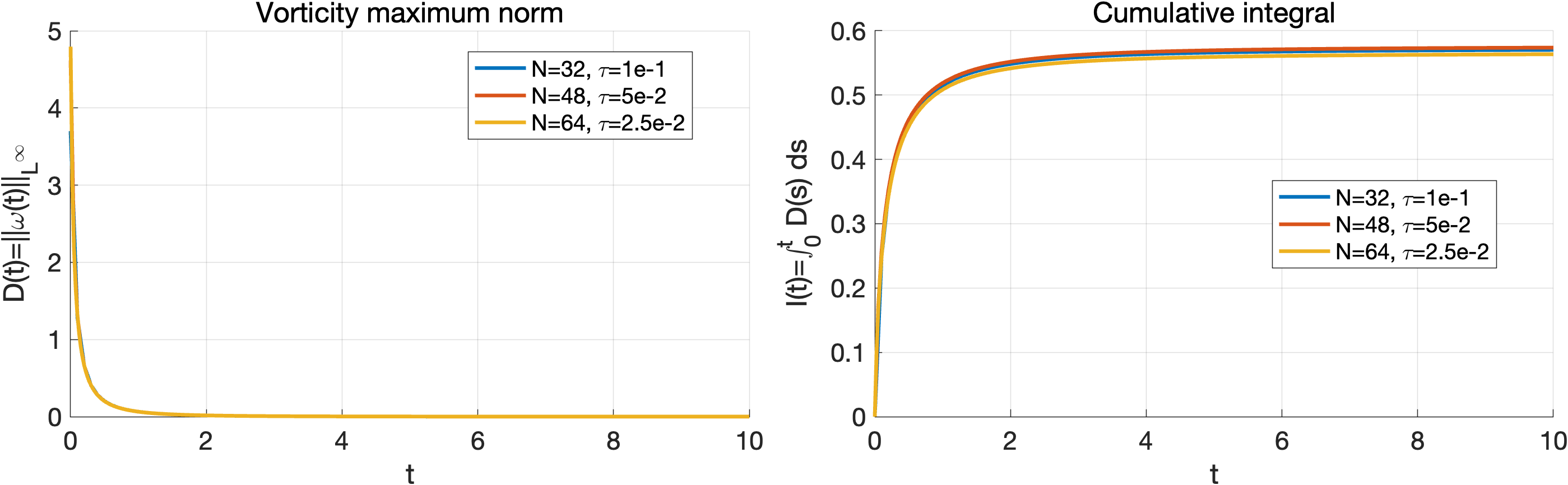}}
    \caption{Oscillatory algebraic data: long-time resolution check for
    \(D(t)=\|\vv w_N(t)\|_{L^\infty}\) and
    \(I(t)=\int_0^tD(s)\,ds\) up to \(T=10\).}
    \label{fig:main-algebraic-oscillatory-longtime}
\end{figure}

We also include a long-time resolution check for the same oscillatory data.  Its
role is not to estimate the large-box convergence rate, but to verify that the
vorticity maximum diagnostic remains stable under simultaneous refinement of
the Fourier grid and the time step.  Figure
\ref{fig:main-algebraic-oscillatory-longtime} reports this diagnostic up to
\(T=10\), using \(L=10\) and
\[
    (N,\tau)=(32,10^{-1}),\quad
    (48,5\times10^{-2}),\quad
    (64,2.5\times10^{-2}).
\]
The three curves for \(D(t)\) nearly overlap, and the accumulated quantity
\(I(t)\) grows gradually on the computed interval.  This indicates that the
long-time diagnostic is resolved on the displayed grids.

\subsubsection{\bf Algebraically decaying data with \({\beta = 3}\), \({\gamma = 2}\).}

The third example retains the vector-potential construction but removes the sine factor:
\[
    \vv A_0=(0,0,(1+r^2)^{-\alpha/2}),\qquad
    \vv u_0=\nabla\times \vv A_0,\qquad
    \alpha=2.51.
\]
The resulting velocity field is
\[
    \vv u_{0}(x,y,z)
    =
    -\alpha\,(1+r^2)^{-\alpha/2-1}\bigl(y,-x,0\bigr),
\]
so that \(|\vv u_0|=O(r^{-3.51})\) as \(r\to\infty\), the same leading decay as in the second numerical example.

The key difference is that, without the sine factor, each spatial derivative now improves the algebraic decay by one power. In particular, the vorticity satisfies \(|\vv w_0|=|\nabla\times\vv u_0|=O(r^{-4.51})\). In the notation of Theorem~\ref{thm:t2}, the admissible weighted exponents therefore satisfy
\[
    \gamma<3.51-\tfrac32=2.01,\qquad
    \beta<4.51-\tfrac32=3.01.
\]
This example corresponds to \(\gamma=2\) and \(\beta=3\), so the theorem predicts near-\(L^{-2}\) decay for the velocity \(L^2\)-error and near-\(L^{-3}\) decay for the vorticity \(H^1\)-error---one order faster than in the previous example.

\begin{figure}[h!]
    \centering
    \begin{minipage}{0.32\textwidth}
        \centering
        \includegraphics[width=0.98\linewidth,height=0.17\textheight,keepaspectratio]{\detokenize{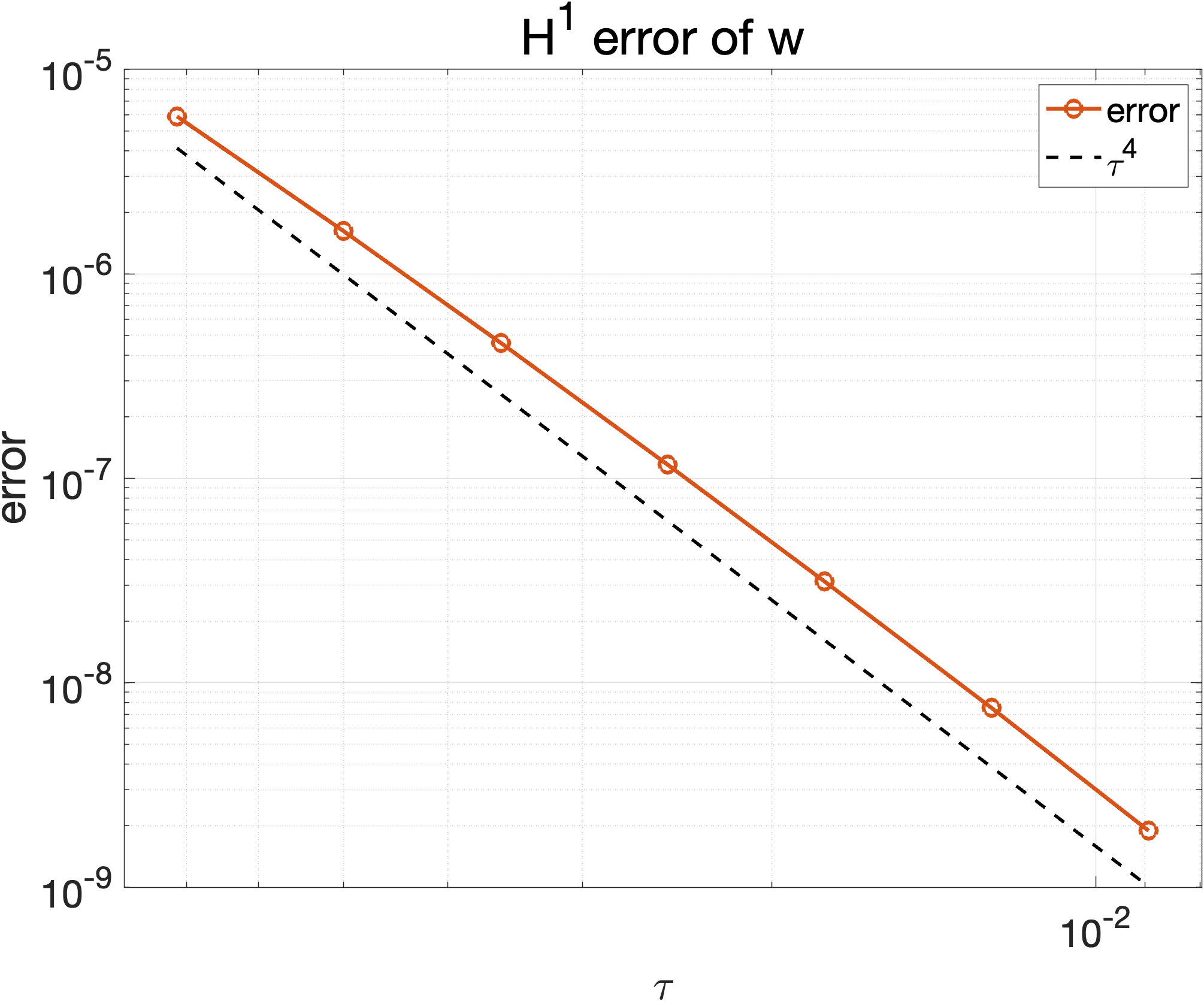}}
        
        {\small (a) temporal error  in \(H^1\) for \(\vv w\)}
    \end{minipage}     
    \begin{minipage}{0.32\textwidth}
        \centering
        \includegraphics[width=0.98\linewidth,height=0.17\textheight,keepaspectratio]{\detokenize{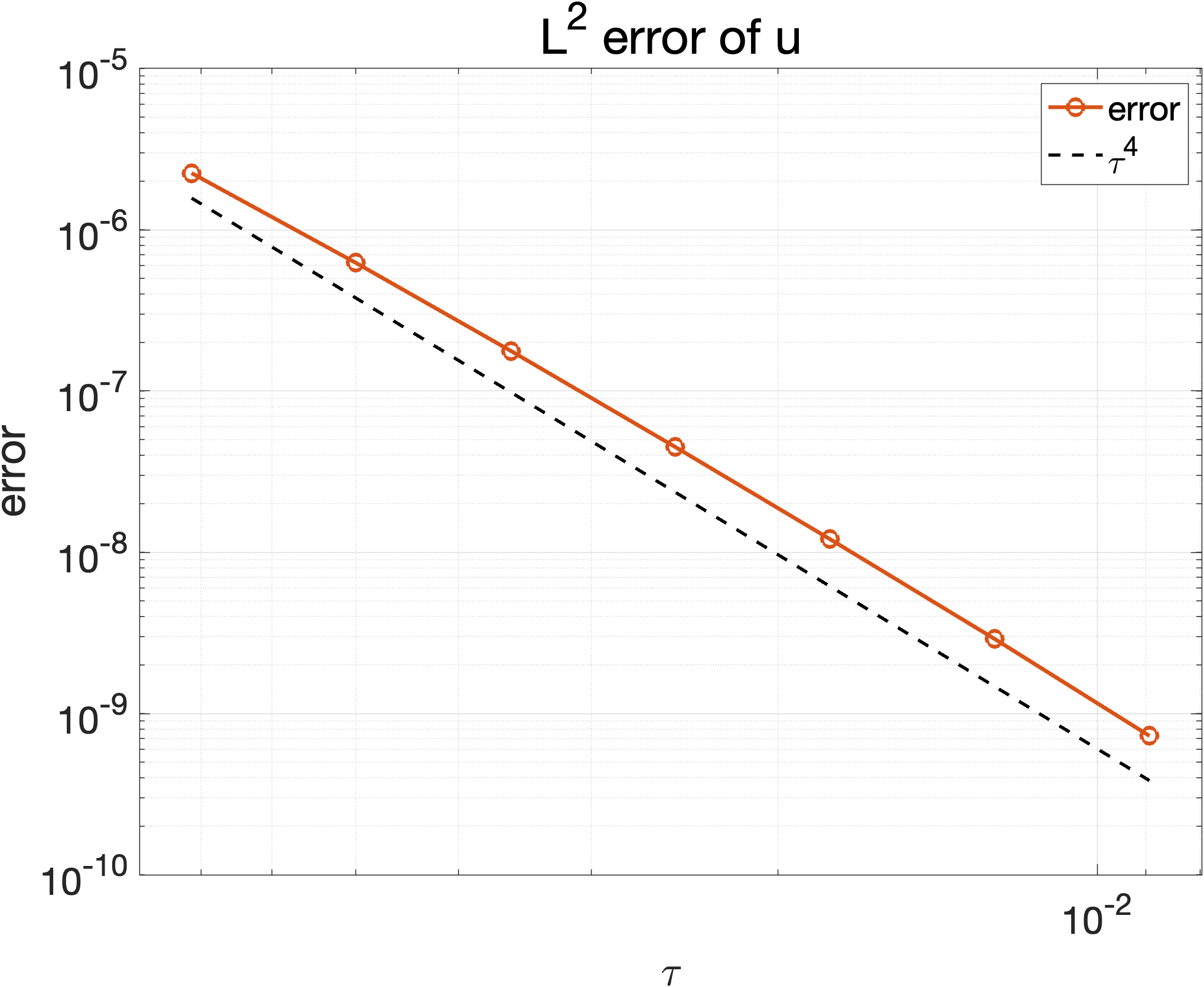}}
        
        {\small (b) temporal error in \(L^2\) for \(\vv u\)}
    \end{minipage}     
    \begin{minipage}{0.32\textwidth}
        \centering
        \includegraphics[width=0.98\linewidth,height=0.17\textheight,keepaspectratio]{\detokenize{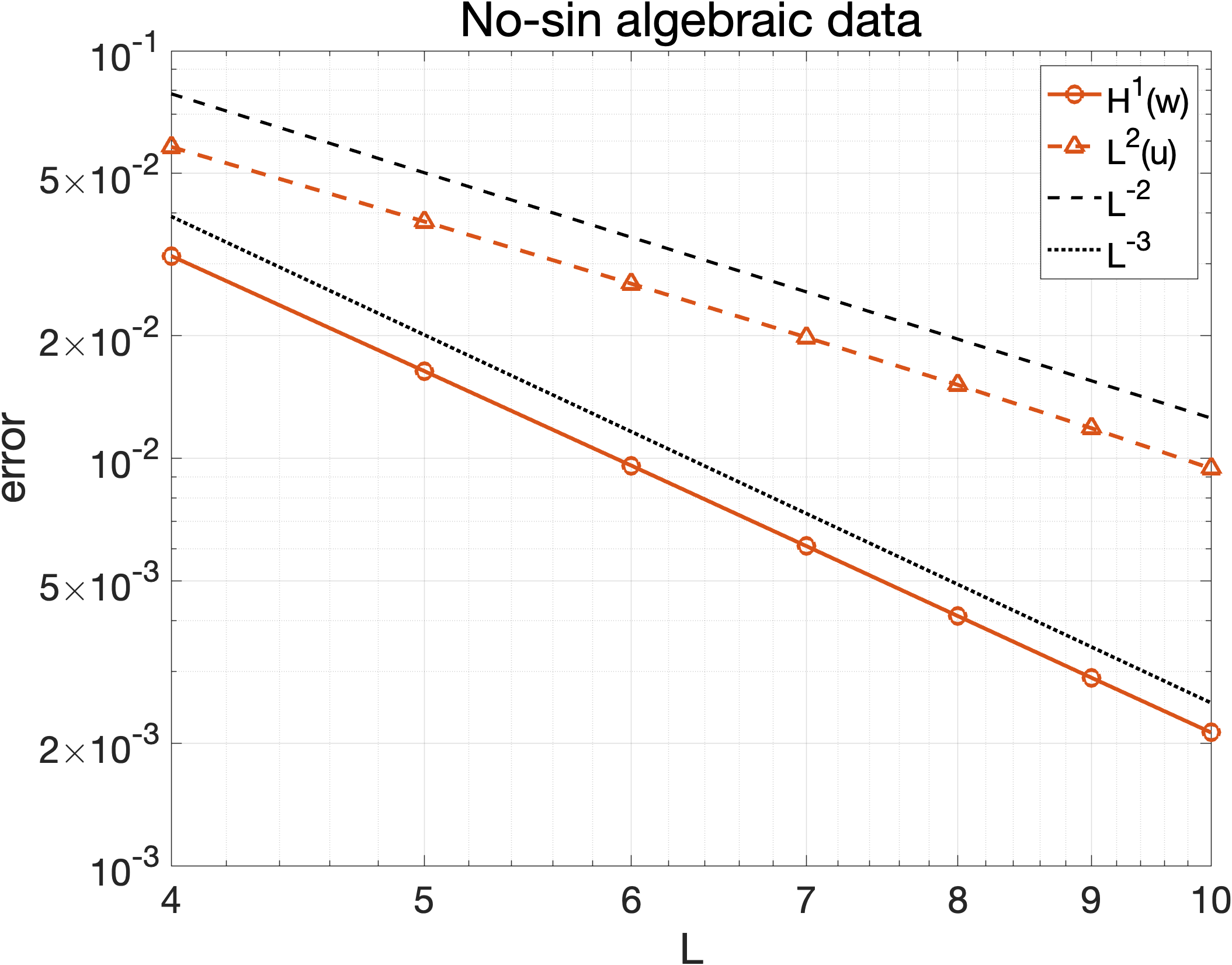}}
        
        {\small (c) large-box convergence}
    \end{minipage}
    \caption{Convergence tests for the non-oscillatory algebraically decaying
    data.  (a)--(b) Temporal convergence with \(L=6\), \(N=48\), and
    reference step \(\tau_{\rm ref}=6.25\times10^{-3}\).  (c) Large-box
    convergence with \(\tau=5\times10^{-2}\), \(N=10L\), and
    \(L_{\rm ref}=20\).}
    \label{fig:main-algebraic-nosin-summary}
\end{figure}

Figure~\ref{fig:main-algebraic-nosin-summary} summarizes both the time-step and
large-box convergence behavior for this non-oscillatory algebraic example.
Panels~(a)--(b) report the temporal convergence with \(L=6\) and \(N=48\)
fixed,
and the errors are
measured against a reference solution with
\(\tau_{\rm ref}=6.25\times10^{-3}\).  Both the vorticity \(H^1\)-error and the
velocity \(L^2\)-error follow the fourth-order reference line, confirming the
expected temporal accuracy of the ETDRK4 discretization for this smooth initial
datum.  Panel~(c) keeps the large-box convergence test with \(T=0.5\),
\(\tau=5\times10^{-2}\), \(N=10L\), and \(L_{\rm ref}=20\).  The velocity
\(L^2\)-error decays at approximately \(L^{-2}\), while the vorticity
\(H^1\)-error decays at approximately \(L^{-3}\), reflecting the improved tail
decay of \(\vv w_0\).
In particular, although the vorticity error gains one
additional order in this example, the velocity error remains at
the \(L^{-2}\) rate predicted by Theorem~\ref{thm:t2}.  This is consistent with
the one-order loss caused by the low-frequency part of the periodic
Biot--Savart recovery estimate.

\subsection{Error decomposition}
Theorem~\ref{thm:t2} controls the error introduced by replacing $\R^3$ with a
periodic box, but it does not by itself estimate the error of the fully discrete
Fourier--ExpRK scheme.  To make this distinction explicit, let
$(\vv u_{L,N,\tau},\vv w_{L,N,\tau})$ denote a numerical approximation of the
periodic solution $(\vv u_p,\vv w_p)$.  The triangle inequality gives
\[
\begin{aligned}
&\|\vv u-\vv u_{L,N,\tau}\|_{L^2(Q_{2L})}
 +\|\vv w-\vv w_{L,N,\tau}\|_{H^1(Q_{2L})}\\
&\quad\leq
\underbrace{\|\vv u-\vv u_p\|_{L^2(Q_{2L})}
 +\|\vv w-\vv w_p\|_{H^1(Q_{2L})}}_{\text{periodic-box error}}
+\underbrace{\|\vv u_p-\vv u_{L,N,\tau}\|_{L^2(Q_{2L})}
 +\|\vv w_p-\vv w_{L,N,\tau}\|_{H^1(Q_{2L})}}_{\text{discretization error}}.
\end{aligned}
\]
The first term is bounded in Theorem~\ref{thm:t2} by
$C_0^we^{C\cE_{0,T}}\cdot e^{C_0T}(L^{-\gamma}+L^{-\beta})$.  Establishing a bound for the second
term requires a separate stability and consistency analysis of the spatial and
temporal discretizations, including aliasing and the dependence of all constants on
$L$.  Under suitable regularity and stability assumptions, one expects contributions
of the form $\tau^p$ and $(N/L)^{-(\kk-2)}$, where $\tau$ is the time step, $N$ is the
number of Fourier modes per direction, and $\kk$ measures Sobolev regularity.  Such a
fully discrete estimate is not proved in this paper and is left for future work.

\section{Conclusion}
In this paper, we have developed a rigorous framework for the large-box limit of the three-dimensional incompressible Navier--Stokes equations. Our main results can be summarized as follows:
\begin{itemize}
\item {\bf Weighted energy propagation} (Theorem~\ref{thm:t1}): we establish weighted energy propagation for non-compactly supported data, which provides directly verifiable control of spatial tails and determines the box-size error bounds.
\item {\bf Large-box approximation} (Theorem~\ref{thm:t2}): the whole-space solution is approximated by the periodic solution on  $Q_{2L}$ with errors $L^{-\gamma}$ for the velocity in $L^2$ and $L^{-\beta}$ for the vorticity in $H^1$, up to a time-dependent factor.
\item {\bf Sharpness of the convergence rates} (Section \ref{sec:sharpness}):  these rates are uniformly sharp over a constructed family, with no uniform algebraic improvement possible.
\item {\bf Computational interpretation} (Section~\ref{sec:numerical}): The
large-box estimate rigorously controls the computational-domain component of the
error and provides a criterion for choosing $L$.  Fourier pseudospectral
discretization and exponential Runge--Kutta time stepping are presented as a
compatible numerical strategy; their discretization error is not analyzed here.
\end{itemize}

Several natural directions for future work emerge from this study. First, the exponential factor $e^{C_0T}$ stated in the estimates may be sharpened to $\exp(C_0(1+T)^{1/4})$ under the $(1+t)^{-3/4}$ decay rate of $L^2$ solutions, and could potentially be improved under additional assumptions on the solution (e.g., algebraic decay of higher moments). Second, the extension of the large-box limit to other boundary conditions (e.g., Dirichlet or mixed boundary conditions on the box) would be of practical importance for confined flow simulations. Third, a complete numerical analysis incorporating both the large-box error and the discretization errors with optimal convergence rates remains to be carried out.

\vspace{0.5cm}
			
\noindent {\bf Acknowledgments.} The work of B. Li was partially supported by the NSFC under grants 12525111. The work of L. Xu was partially supported by the National Natural Science Foundation of China (NSFC) under grants 12571229 and 12171019.

\end{document}